%% file: main.tex
\documentclass[reqno,11pt]{amsart}
\pdfoutput=1

\usepackage[utf8]{inputenc}
\usepackage[italian,english]{babel}
\usepackage{amsfonts}
\usepackage{amssymb}
\usepackage{tikz}
\usepackage{svg}
\usepackage[right=3cm,bottom=2.5cm,footskip=30pt]{geometry}
\usepackage[autostyle]{csquotes}
\usepackage{color}
\usepackage{mathrsfs}
\usepackage{mathtools}
\usepackage{enumitem}
\usepackage{mathrsfs}
\usepackage{nicefrac}
\usepackage{multirow}

\usepackage{resmes} 

\usetikzlibrary{svg.path,arrows,calc,decorations.pathreplacing}
\tikzset{>=latex'}

\usepackage[toc]{appendix}
\usepackage{etoolbox}
\cslet{blx@noerroretextools}\empty
\usepackage[maxbibnames=9,giveninits=true,style=ext-alphabetic,backend=biber]{biblatex}
\usepackage{bibsettings}
\usepackage{tcolorbox}

\usepackage[colorlinks, citecolor=citegreen, linkcolor=refred,urlcolor=blue, unicode,psdextra,hypertexnames=false]{hyperref}
\usepackage{cleveref}
\crefname{enumi}{}{}
\crefname{enumii}{}{}
\expandafter\def\csname ver@etex.sty\endcsname{3000/12/31}

\usepackage{headings}
\usepackage{accents}
\usepackage{autonum}
\usepackage{gasymbols}

\definecolor{citegreen}{rgb}{0,0.3,0}
\definecolor{refred}{rgb}{0.5,0,0}
\usepackage[equation=section]{theorems}

\author[G.~Gatti]{Giorgio Gatti\orcid{0009-0006-9006-3575}}
\address{G.~Gatti, Dipartimento di Matematica, Universit\`a di Padova, via Trieste 63, Padova, Italy}
\email{giorgio.gatti@math.unipd.it}

\title[DM fields, BV functions, and Anzellotti's pairing in \(\CS^0\)-Riemannian manifolds]{Divergence-measure fields, functions of bounded variation, and Anzellotti's pairing measure in continuous Riemannian manifolds}

\begin{document}

\begin{abstract}
We generalize the Euclidean theory of divergence-measure fields, functions of bounded variation (BV) and Anzellotti's pairing measure to the setting of smooth manifolds equipped with a continuous Riemannian metric, without completeness, compactness or curvature assumptions. The main motivation behind this work is to develop the tools needed to study the weak Inverse Mean Curvature Flow in continuous Riemannian manifolds, which we carry out in \cite{fgp}. Among these tools, there are De Giorgi's and, in part, Federer's structure theorems for sets of finite perimeter, Federer-Vol'pert theorem on the jump set of BV functions, the chain rule for BV functions and the Gauss-Green formula for BV functions and divergence-measure fields of Crasta and De Cicco. 
\end{abstract}  

\maketitle

\tableofcontents

\input{Intro}

\input{contRiemMan}

\input{DMfields}

\input{BVbasic}

\input{BVfine}

\input{AnzellottiPair}

\printbibliography

\end{document}

%% file: Intro.tex
\section{Introduction}

Functions of bounded variation in Euclidean space were extensively studied in the second half of the last century and are by now a classical subject in mathematical analysis, presented in detail in the monograph  \cite{ambrosiofuscopallara_BVfunctions_2000}.
Since the start of this century, there has been a continuous effort in extending the theory of functions of bounded variation (BV) to metric measure spaces \cite{ambrosio_mms_1, ambrosio_mms_2, miranda_BVfunctions_ongoodmetricspaces}, more recently with a focus on RCD spaces \cite{de_giorgi_RCD1, de_giorgi_RCD2, de_giorgi_RCD3, brena_gigli_BV_RCD, brena_gigli_vector_measures}.
By comparison, little has been published on BV functions in the intermediate framework of Riemannian manifolds, and often under restrictive assumptions on either the manifold or the metric. In fact, most papers on the subject require the metric to be smooth and, with the exception of the recent preprint \cite{BV_in_manifold_koltai}, assume either compactness for the manifold, completeness for the metric, or global curvature bounds (see \cite{bv_manifold_2, miranda_BVfunctions_onmanifolds_2007, bv_manifold_3, riesz_thm_pallara, bv_manifold_1}). Additionally, a complete theory of BV functions on Riemannian manifolds cannot be directly deduced from the metric measure space literature on the subject, because core parts of the Euclidean theory have only been derived in the setting of RCD spaces.
The situation is similar for divergence-measure fields and Anzellotti's pairing measure: they have been developed in Euclidean space \cite{Anzellotti_pairing_between_measures_and_bounded_functions, dm_conservation_laws_chen_frid}, and extended to metric measure spaces \cite{dm_mms_1, anzellotti_in_mms}, yet to our knowledge no dedicated treatment exists on Riemannian manifolds, where these tools are typically used in local coordinates, see e.g. \cite{chen_lien_imcf}.\\

In this context, the present work seeks to extend the known Euclidean theory for BV functions, DM fields and Anzellotti's pairing to continuous Riemannian manifolds \((M,g)\), i.e. smooth manifolds \(M\) equipped with a continuous Riemannian metric \(g\). This framework has the lowest regularity in which we expect that the Euclidean theory transfers (almost) unchanged,  while still providing challenges that shed light on what difficulties might arise when lowering the regularity even further, as we discuss at the end of the introduction.
The first of such challenges is to find the right definition of distributional differential, and thus of functions of bounded variation. 
Classically, one chooses a class of test vector fields \(\T(M)\) and defines the distributional differential of a function \(u \in L^1_{\loc}(M)\) as the linear operator given by
\begin{align}
    \ip{D^gu, X} = - \int_M u \div_g X d\mu_g \quad \forall X \in \T(M),
\end{align}
and says that \(u\) has locally bounded variation if \(D^gu\) extends continuously to the whole \(\Gamma^0_c(TM)\). In \(\R^n\), or in a smooth Riemannian manifold, one can take \(\T(M) = \Gamma_c^{\infty}(TM)\), the class of compactly supported smooth vector fields. However, when the background metric is only continuous, smooth vector fields cannot be used as test vector field, since their distributional divergence might not even be a measure. To overcome this, we take inspiration from \cite{dm_mms_1, brena_gigli_vector_measures} and use divergence-measure fields to define the class of test vector fields
\begin{align}
    \T(M) = \lbrace X \in \Gamma^0_c(TM) \, |\, \div_gX\text{ is a measure, \(\abs{\div_g X}\ll \mu_g\) and }  {\div_g X} \in L^{\infty}(M) \rbrace.
\end{align}
Using the framework introduced by \cite{riesz_thm_pallara}, see also \cite{BV_in_manifold_koltai}, we interpret the distributional differential \(D^g u\) of a function of bounded variation \(u\) as a covector measure: there exists a unique unit Borel \(1\)-form \(\nu^g_u\) such that for all \(X \in \Gamma^0_c(TM)\) we have
\begin{align}
    \ip{D^g u, X} = \int_M \nu^g_u(X) d\abs{D^gu},
\end{align}
where \(\abs{D^gu}\) is the total variation measure of \(u\). This representation for \(D^g u\) allows us to establish how \(D^g u\), \(\nu^g_u\), \(\abs{D^gu}\) transform when the background metric changes, and thus is crucial in connecting the continuous Riemannian manifolds setting and the Euclidean one.\\

The main motivation behind our choice to study continuous Riemannian manifolds is the recent surge of interest in the structure of non-smooth metrics, to name a few \cite{lee_lefloch, paula_C0_metrics_1, paula_C0_metrics_2, mondino_ryborz, antonelli_fogagnolo_nardulli_pozzetta_positivemass, mazurowski_yao_C0_mass}. In particular, functions of bounded variation, divergence-measure fields and Anzellotti's pairing measure all appear in the study of the Inverse Mean Curvature Flow (IMCF), which we use in \cite{fgp} to define scalar curvature lower bounds for continuous metrics. There, we adapt the notion of weak solutions studied in \cite{mazon_segura_dirichlet, mazon_segura_elliptic, cabezas_rivas_IMCF} for \(\R^n\) and say that a locally bounded BV function \(u\) is a weak solution to the IMCF in an open set \(U\) if there exists a divergence-measure field \(z\) with \(\norm{z}_{\infty}\leq 1\) such that 
\begin{align}
\label{formula: pairing IMCF}
    \div_g z = (z, D^gu) = \abs{D^gu} \quad \text{as measures in }U,
\end{align}
where \((z, D^g u)\) is Anzellotti's pairing measure for \(z\) and \(u\). As one might expect, many results from the theory of BV functions, divergence-measure fields and Anzellotti's pairing measure in Euclidean space are employed in \cite{mazon_segura_dirichlet, mazon_segura_elliptic, cabezas_rivas_IMCF} to study this weak formulation of the IMCF. Correspondingly, in \cite{fgp} we make extensive use of the results proved in this paper to study \eqref{formula: pairing IMCF} in continuous Riemannian manifolds.

\subsubsection*{Main results and structure of the paper}

The selection of results proven in this work is guided by two objectives: to provide an introduction to the topics of divergence-measure fields, functions of bounded variation, and Anzellotti's pairing in continuous Riemannian manifolds, and to develop all the tools required to study the measure equation \eqref{formula: pairing IMCF} in this setting.\\
We describe briefly the content of each section, with a focus on the main results that we recover.\\

\noindent \underline{Section 2: Preliminaries} Here we first recall how to endow a continuous Riemannian manifold with a metric space structure and its basic properties; then, we establish comparison estimates for distances, geodesic balls and measures associated to different continuous Riemannian metrics that we use throughout the article; lastly, we recall a few standard tools from Geometric Measure Theory that play a role in this work and list the properties that we need.\\

\noindent \underline{Section 3: Divergence-measure fields} Here we first define the distributional divergence of a vector field and divergence-measure fields, and establish change-of-variable formulas for them; then, we define the weak normal traces of a divergence-measure field on a \(\CS^1\)-boundary and later generalize it to any oriented countably rectifiable set, following the approach in Section 3 of \cite{Ambrosio_Crippa_Maniglia_Traces_and_fine_properties}. In particular, we recover that the weak normal trace can be represented by an \(L^{\infty}\) function; lastly, at the end of the section we define the distributional differential of an integrable function and prove properties of it that we need in later sections.\\

\noindent \underline{Section 4: Functions of bounded variation} Here we first define functions of bounded variation, establish the representation of the distributional differential as a covector measure, and prove change-of-variables formulas for the distributional differential; then, we introduce weak and strict convergence for BV functions and prove the standard BV compactness theorem in \Cref{Theorem: compactness for BV functions} and the strict approximation by smooth functions in \Cref{proposition: smooth approximation of BV functions}; lastly, we introduce sets of finite perimeter and recover the coarea formula for BV functions in \Cref{theorem: coarea formula} and De Giorgi's structure theorem for sets of finite perimeter in \Cref{theorem: De Giorgi theorem}.\\

\noindent \underline{Section 5: Fine properties of functions of bounded variation} Here we first recall the definition of approximate limit and introduce a definition of approximate jump points in the manifold setting, and prove the equivalence between our notion and the standard one; then, we recover Federer-Vol'pert theorem in \Cref{theorem: federer vol'pert in manifolds} and use it to define the inner and outer trace of a BV function on a countably rectifiable set; lastly, we introduce the precise representative of a BV function, improve the strict approximation of \Cref{proposition: smooth approximation of BV functions} and recover the chain rule formula for BV functions in \Cref{theorem: chainrule}. Moreover, we also partly recover Federer's structure theorem for the essential boundary of a set of finite perimeter. \\

\noindent \underline{Section 6: Anzellotti's pairing measure} Here we first define Anzellotti's pairing between a BV function and a divergence-measure field and prove that it is indeed a Radon measure; then, we recover results for the Anzellotti pairing established in \cite{Crasta_DeCicco_Anzellotti_pairing_theory_and_Gauss_Green}: the decomposition on a countably rectifiable set in \Cref{proposition: restriction of Anzellotti pairing to countably rectifiable sets} and \Cref{corollary: full restriction of Anzellotti pairing to countably rectifiable sets}, the coarea formula in \Cref{proposition: coarea formula for Anzellotti pairing}, and improves the chain rule in \Cref{proposition: chain rule for anzellotti pairing}; lastly, we recover the sharp Gauss-Green formula of \cite{Crasta_DeCicco_Anzellotti_pairing_theory_and_Gauss_Green} for BV functions and divergence-measure fields in \Cref{Theorem: Gauss-Green}.\\

\subsubsection*{Comparison with the existing literature}

The subject of BV functions in manifolds equipped with a smooth metric is studied in detail in \cite{BV_in_manifold_koltai}, where they also treat the distributional differential as a covector measure and prove the BV compactness theorem, strict approximation by smooth functions, and coarea formula. Moreover, they generalize the notion of reduced boundary of a set of finite perimeter through a differentiation theorem for covector measures, and use it to fully recover De Giorgi's and Federer's structure theorems. The overlaps between \cite{BV_in_manifold_koltai} and our work mainly concern the results of Section 4 and, partly, Federer's theorem in Section 5, due to the fact that \cite{BV_in_manifold_koltai} appeared when this article was already in preparation. In \cite{BV_in_manifold_koltai} the authors also prove boundary-trace and Gauss–Green theorems for BV functions, following a different approach from ours.\\

We review briefly the main results presented in this paper that have already been established in some form for the metric space setting, without any pretense to be exhaustive.\\

Divergence-measure fields in the context of metric measure spaces have been studied in \cite{dm_mms_1}, with an emphasis on their relation to BV functions and Gauss-Green formulas. There, the authors extend the definition of weak normal trace on regular boundaries to the metric space setting and recover the representation by an \(L^{\infty}\) function.
Most of the results that we cover in Section 4 are well established for metric measure spaces \cite{miranda_BVfunctions_ongoodmetricspaces}, often with underlying global assumptions. An exception to this is De Giorgi's structure theorem, which has been partly established in \cite{ambrosio_mms_1, ambrosio_mms_2} for metric measure spaces and fully for Heisenberg groups \cite{de_giorgi_heisenberg} and RCD spaces \cite{de_giorgi_RCD1, de_giorgi_RCD2, de_giorgi_RCD3}.
The study of fine properties of BV functions was initiated in \cite{ambrosio_mms_1, ambrosio_mms_2, ambrosio_miranda_pallara_fine_prop} under doubling and Poincaré assumptions, and carried out in the setting of RCD spaces in \cite{brena_gigli_BV_RCD}, recovering, among other results, the chain rule for BV functions. Anzellotti's pairing has been introduced in the metric space setting in \cite{anzellotti_in_mms}, where they use it to formulate and prove a Gauss-Green formula. Many other versions of the Gauss-Green formula exist for metric measure spaces or RCD spaces, see for example \cite{dm_mms_1, anzellotti_in_mms, anzellotti_in_mms1, de_giorgi_RCD2, de_giorgi_RCD3}, but as far as we are aware they all require more regularity on either the function or the vector field than what we assume in \Cref{Theorem: Gauss-Green}.

\subsubsection*{Further developments} 

A rough Riemannian metric is an almost everywhere defined metric with measurable coefficients that is locally close, in the sense of \Cref{definition: lambda-closeness}, to a smooth reference metric (see \cite{bandara_rough_metrics_0, bandara_rough_metrics}).
In view of the recent \cite{mondino_ryborz, ryborz_rough_metrics1}, an interesting question to consider is the following: how much of the theory developed here remains valid when we consider a rough Riemannian metric? Are there additional regularity assumptions on the metric that would ensure this?
A first obstacle to this extension is that our representation of the distributional differential of BV functions relies on continuous divergence-measure fields, which might not exist when the metric is rough: the construction of \Cref{corollary: existence of many DM fields} would yield discontinuous vector fields. To overcome this, one could try to implement the approach of either \cite{dm_mms_1} or \cite{brena_gigli_vector_measures} for the distributional differential in metric measure spaces, or that of \cite{amar_bellettini_discontinuous_metrics} for the total variation measure associated to discontinuous metrics on \(\R^n\). 
Another, more fundamental, issue is that the restriction of a rough metric to a hypersurface is not defined, so the change-of-variable formulas \eqref{formula: change of variables for haus n-1} and \eqref{formula: comparison for total variation measures}, which play a role in many of our proofs, would not be well posed.
Lastly, we mention that the continuity of the metric is also necessary for our proof of \Cref{proposition: smooth approximation of BV functions}, since it relies on Reshetnyak's continuity theorem.

\subsubsection*{Acknowledgments}

The author wishes to thank Giovanni Alberti and Camillo Brena for fruitful conversation with them on the topic, and Mattia Fogagnolo and Alessandra Pluda for their supervision in the preparation of this paper. The author is a member of GNAMPA-INdAM and is partially supported by the project \enquote{GIANTS} funded by INdAM and the project \enquote{ANGELS} funded by GNAMPA-INdAM.

\subsubsection*{Disclosure of AI use}

G.G. started to actively writing the paper in 2025, and it will be part of the PhD thesis of the author. During the final stages of manuscript preparation, tools of Artificial Intelligence (mostly the models Claude Opus 5.5 of Anthropic and ChatGPT Astra 6 of OpenAI) were used to assist with editing, checking some arguments, addressing minor technical details, and review the existing literature. On one occasion, the interaction with the models allowed us to improve a result: \Cref{proposition: chain rule for anzellotti pairing} is now stated for general Lipschitz functions, but originally it was only stated for increasing Lipschitz functions.

%% file: contRiemMan.tex
\section{Preliminaries}

\begin{tcolorbox}[
colframe=black!10!white,
colback=black!10!white]
In this article, 
\(M\) is a connected, smooth \(n\)-manifold without boundary and \(g\) a continuous Riemannian metric on \(M\).
We call the pair \((M,g)\) a continuous Riemannian manifold.
\end{tcolorbox}

In this section, we collect some fundamental results on continuous Riemannian manifolds that will be used throughout the remainder of the article. We concentrate first on establishing explicit comparison results for objects associated with the metric structures of two continuous Riemannian metrics that are close in a \(\CS^0\)-sense; then, we establish the validity of many classical tools from Geometric Measure Theory in our setting. To start, we recall how the standard metric measure space structure associated to \((M,g)\) is constructed.

\begin{definition}
\label{definition: lenght of a curve}
    Let \(\left(M,g\right)\) be a continuous Riemannian manifold and \(\gamma:[a,b] \rightarrow M\) a piecewise \(\CS^1\)-curve. We define the length of \(\gamma\) as the integral
    \begin{align}
        \label{formula: lenght of a curve}
        L_g(\gamma) = \int_a^b \abs{\gamma'}_g dt.
    \end{align}
\end{definition}

The metric-induced distance \(d_g: M \times M \to [0, +\infty]\) is then defined as 
\begin{align}
    d_g(x,y) = \inf\left\lbrace L_g(\gamma)  \ \lvert \ \gamma:[0,1]\to M \text{ piecewise \(\CS^1\) with }\gamma(0) =x, \, \gamma(1) = y \right \rbrace.
\end{align}
Since \(M\) is connected, for any two fixed points \(x, y \in M\) there always exists a smooth curve joining them and thus the distance \(d_g(x,y)\) is always finite. If \(g\) is smooth, it is a classical fact that the metric space topology of \((M,d_g)\) coincides with the original manifold topology. This remains true even when \(g\) is only continuous, as shown in Proposition 4.1 of \cite{burtscher_lenghtstructures_on_continuous_manifolds}. 

Through \(d_g\), we can define the induced length of a continuous curve \(\gamma:[0,1] \to M\) as 
\begin{align}
    L_{d_g}(\gamma) = \sup \left\lbrace  \sum_{i = 1}^N d_g(\gamma(t_{i-1}),\gamma( t_i)) \ \Bigg\rvert  \ N \in \N, \, 0=t_0 < t_1 <\dots <t_N = 1 \right \rbrace.
\end{align}
By Theorem 4.11 of \cite{burtscher_lenghtstructures_on_continuous_manifolds}, we have that  
\begin{align}
\label{formula: lenght invariance for regular curves}
    L_{d_g}(\gamma) = L_g(\gamma) \quad \text{ for all piecewise \(\CS^1\)-curves \(\gamma:[0,1] \to M\).}
\end{align}
From this identity, a classical argument shows that \((M, d_g)\) is a length space, i.e.\,that the distance 
\begin{align}
    d_{L_{d_g}}(x,y) = \inf\left\lbrace L_{d_g}(\gamma)  \ \lvert \ \gamma:[0,1]\to M \text{ continuous with }\gamma(0) =x, \, \gamma(1) = y \right \rbrace
\end{align} coincides with the original distance \(d_g\). \\

In the next lemma, which is a reformulation of Lemma 2.5 of \cite{antonelli_fogagnolo_nardulli_pozzetta_positivemass}, we see how the metric space structure of \((M,d_g)\) is also compatible with the smooth atlas structure of \(M\).  

\begin{lemma}
\label{lemma: existence of bilipschitz charts}
    For any point \(x \in M\) and any positive constant \(\lambda > 0\) there exists an open neighborhood \(U\) of x supporting a \((1+\lambda)\)-biLipschitz chart \(\varphi: \left(U,d_g\right) \rightarrow \left(V, d_{\delta} \right) \subset (\R^n, d_\delta)\).  
\end{lemma}

Recall that the diameter of a set \(E \subset M\) with respect to \(d_g\) is given by
\begin{align}
    \diam_g(E) = \left\lbrace\begin{aligned}
         \sup_{x, y\in E}d_g(x,y) \quad &\text{if }E\neq \emptyset, \\
         0 \quad &\text{if }E= \emptyset.
    \end{aligned} \right.
\end{align}

Through the diameter, we can define the family of Hausdorff measures of \((M,d_g)\).

\begin{definition}
    \label{definition: Hausdorff measures}
    Let \((M,g)\) be a continuous Riemannian manifold. For any \(m \in \N \) and \(\varepsilon >0\), the \(m\)-dimensional \(\varepsilon\)-Hausdorff measure is the outer measure defined for any \(E \subset M\) by
    \begin{align}
        \haus^m_{g,\varepsilon}(E) = \inf \left\lbrace \frac{w_m}{2^m}\sum_{i \in \N} \diam_g(E_i)^m \, \Bigg\lvert \, \lbrace E_i \rbrace_{i \in \N} \in \mathcal{F_{\varepsilon}}(E)  \right\rbrace, 
    \end{align}
    where \(\omega_m\) is the Lebesgue measure of the unit ball in \((\R^m, \delta)\) and 
    \begin{align}
        \mathcal{F_{\varepsilon}}(E) = \left\lbrace \lbrace E_i \rbrace_{i \in \N}\, \Bigg\lvert \, E_i \subset M,\, \diam_g(E_i) \leq \varepsilon  \text{ for all \(i \in \N\) and } E \subset \bigcup_{i \in \N} E_i \right \rbrace.
    \end{align}
    The \(m\)-dimensional Hausdorff measure is the outer measure defined for any \(E \subset M\) by
    \begin{align}
        \haus^m_g(E) 
        =
        \sup_{\varepsilon >0}\haus^m_{g, \varepsilon}(E)
        =
        \lim_{\varepsilon \to 0^+}\haus^m_{g, \varepsilon}(E).
    \end{align}
    
\end{definition} 
By construction, \(\haus^m_g\) is a metric outer measure for all \(m \in \N\) and thus also a Borel measure.
Since we are in a Riemannian manifold, we can also consider the Borel measure \(\mu_g\) induced by the metric, which is characterized as the only Borel measure on \(M\) with the following property: for all Borel sets \(B \subset M\) and all smooth charts \(\varphi:U \to V \subset \R^n \) it holds 
\begin{align}
    \mu_g(B \cap U) = \int_{\varphi(B \cap U)} \sqrt{\det g} d\mu_\delta,
\end{align}
where \(\det g := \det \varphi_*g\) and \(\mu_\delta\) is the Lebesgue measure of \(\R^n\). 

\begin{proposition}
   For all Borel sets \(B \subset M\) it holds \(\mu_g(B) = \haus^n_g(B)\).
\end{proposition}
\begin{proof}
    The statement follows from comparing \((M,g)\) locally with \((\R^n, \delta)\), where it is well known that \(\mu_\delta = \haus^n_\delta\). Fix \(\lambda > 0\) and let \(U \subset M\) be an open set which supports a \((1+\lambda)\)-biLipschitz chart \(\varphi:(U,d_g) \to (V,d_\delta)\). It follows easily from the definition of Hausdorff measure that for any Borel set \(B \subset \subset U\) we have the estimate  
    \begin{align}
       \frac{1}{ (1+\lambda)^{n}}\haus^n_\delta (\varphi(B)) 
        \leq
        \haus^n_g(B) 
        \leq
        (1+\lambda)^n\haus^n_\delta (\varphi(B)). 
    \end{align}
    On the other hand, we apply Lemma \ref{lemma: bilipschitz implies lambda close} to \(\varphi_*g\) and \(\delta\) to compute that
    \begin{align}
        \frac{1}{ (1+\lambda)^{2n}}
        \leq
        \det g
        \leq
        (1+\lambda)^{2n}.
    \end{align}
    We can combine these two estimates and \(\haus_\delta^n = \mu_\delta\) to obtain 
    \begin{align}
        \haus^n_g(B) 
        \leq
        (1+\lambda)^n\int_{\varphi(B)} d\mu_\delta 
        \leq 
        (1+\lambda)^{2n} \int_{\varphi(B)} \sqrt{\det g} d\mu_\delta 
        = 
        (1+\lambda)^{2n} \mu_g(B)
    \end{align}
    and also 
    \begin{align}
         \haus^n_g(B) 
        \geq
        \frac{1}{(1+\lambda)^n}\int_{\varphi(B)} d\mu_\delta 
        \geq 
        \frac{1}{(1+\lambda)^{2n}} \int_{\varphi(B)} \sqrt{\det g} d\mu_\delta 
        = 
        \frac{1}{(1+\lambda)^{2n}} \mu_g(B).
    \end{align}
    So, for any Borel set \(B \subset \subset U\) we have shown that
    \begin{align}
    \label{proof: hausdorff is standard measure}
        \frac{1}{(1+\lambda)^{2n}} \mu_g(B)
        \leq
        \haus^n_g(B)
        \leq 
        (1+\lambda)^{2n} \mu_g(B).
    \end{align}
    Now let \(B \subset M\) be any Borel set. Using Lemma \ref{lemma: existence of bilipschitz charts} we can find a family \(\lbrace B_i\rbrace_{i \in\N}\) of disjoint Borel sets such that \(\bigcup_{i \in \N} B_i = B \) and each \(B_i\) is compactly contained inside of the domain of a \((1+\lambda)\)-biLipschitz chart. Then, from \eqref{proof: hausdorff is standard measure} we get that 
    \begin{align}
        \frac{1}{(1+\lambda)^{2n}} \mu_g(B)
        \leq
        \haus^n_g(B)
        \leq 
        (1+\lambda)^{2n} \mu_g(B).
    \end{align}
    Since it is possible to repeat this process for all \(\lambda > 0\), we can conclude that \(\haus^n_g(B) = \mu_g(B)\).
\end{proof}

In what follows, every continuous Riemannian manifold will be endowed with its metric-induced distance \(d_g\), without explicit mention, and we will always identify \(\haus^n_g\) with \(\mu_g\).

\subsection{Comparison results for continuous metrics}

\begin{definition}
\label{definition: lambda-closeness}
    Let \(g, h\) be two continuous Riemannian metrics on \(M\). For a constant \( \lambda > 0\), we say that \(g, h\) are \(\lambda\)-close on an open set \(U \subset M\) if 
    \begin{align}
         \label{formula: lambda-closeness}
         \frac{1}{(1+\lambda)^2} \leq \frac{g(v,v)}{h(v,v)} \leq (1+\lambda)^2
         \quad \text{ for all \(v \in T_xM \setminus \lbrace0\rbrace\) and all \(x \in U\)}.
    \end{align}
\end{definition}

The property of being \(\lambda\)-close is clearly symmetric and it is equivalent to requiring \eqref{formula: lambda-closeness} to hold   for covectors. Notice that,  since \(g\) and \(h\) are continuous, for any \(W \subset \subset M\) there always exists a \(\lambda_W >0\) such that \(g,h\) are \(\lambda_W\)-close on \(W\). The following lemma provides a tool to check whether two metrics are \(\lambda\)-close on a generic open set.

\begin{lemma}
    \label{lemma: bilipschitz implies lambda close}
    Let \(g, h\) be two continuous Riemannian metrics on \(M\) and \(U\subset M\) an open set. If the identity map \(id:(U,g) \rightarrow (U,h)\) is \((1+\lambda)\)-biLipschitz for some \(\lambda >0\), then \(g\) and \(h\) are \(\lambda\)-close on \(U\).
\end{lemma}

\begin{proof}
    Fix a point \(x\in U\) and a vector \(v\in T_xM \setminus \lbrace 0\rbrace\). Since \(U\) is open, there exists a smooth curve \(\gamma:[-1,1]\rightarrow U\) satisfying \(\gamma(0) = x,\, \gamma'(0) = v\). After combining \eqref{formula: lenght invariance for regular curves} and our hypothesis, we obtain that
    \begin{align}
        \frac{1}{{(1+\lambda)}} L_{h}(\gamma) \leq L_{g}(\gamma) \leq ({1+\lambda}) L_{h}(\gamma), 
    \end{align}
    or equivalently 
    \begin{align}
        \frac{1}{(1+\lambda)} \int_{-1}^1 \abs{\gamma'}_{h}dt 
        \leq
        \int_{-1}^1 \abs{\gamma'}_{g}dt
        \leq
        (1+\lambda) \int_{-1}^1 \abs{\gamma'}_{h}dt.
    \end{align}
    For \(0 < s < 1\), let \(\gamma_s\) be the restriction of \(\gamma\) to the interval \([-s,s]\). Reasoning as above, we get the following inequality on the integral means of the velocities of \(\gamma_s\)
        \begin{align}
        \frac{1}{(1+\lambda)} \dashint_{-s}^s \abs{\gamma'}_h dt
        \leq 
        \dashint_{-s}^s \abs{\gamma'}_{g}dt 
        \leq
        (1+\lambda) \dashint_{-s}^s \abs{\gamma'}_h dt.
    \end{align}
    By continuity, as \(s\rightarrow0\) we obtain 
    \begin{align}
        \frac{1}{(1+\lambda)} \abs{\gamma'(0)}_{h} 
        \leq 
        \abs{\gamma'(0)}_{g}
        \leq 
        (1+\lambda) \abs{\gamma'(0)}_{h},
    \end{align}
    which can be rewritten into
    \begin{align}
       \frac{1}{(1 + \lambda)^2} \leq \frac{g(v,v)}{h(v,v)} \leq (1 + \lambda)^2.
    \end{align}
    The generality of \(x\) and \(v\) allows us to conclude that \eqref{formula: lambda-closeness} holds on \(U\).
\end{proof}

\begin{remark}
\label{remark: existence of close charts}
We will often use Lemma \ref{lemma: existence of bilipschitz charts} and Lemma \ref{lemma: bilipschitz implies lambda close} in conjunction to show that around any point \(x \in M\) we can find a local chart \(\varphi\) for which the pushforward metric \(\varphi_*g\) is as close as we want to the Euclidean metric on the image of \(\varphi\).    
\end{remark}

When \(U = M\), it is straightforward to check that the converse implication holds true as well: if two continuous metrics \(g,h\) are \(\lambda\)-close on \(M\), then \(id:(M,g) \to (M,h)\) is \((1+\lambda)\)-biLipschitz. On a generic open set \(U \subset M\), this holds locally. 

\begin{lemma}
    \label{lemma: lambda-close implies loc biLip}
    Let \(g, h\) be two continuous Riemannian metrics on \(M\) and \(U\subset M\) an open set. 
    If \(g\) and \(h\) are \(\lambda\)-close on \(U\) for some \(\lambda > 0\), then for any \(x \in U\) and \(\rho > 0\) such that \(B^g_{3\rho}(x) \cup B^h_{3\rho}(x) \subset U\) the identity map \(id: (B^g_\rho(x) \cap B^h_{\rho}(x),g) \to (B^g_\rho(x) \cap B^h_{\rho}(x),h)\) is \((1+\lambda)\)-biLipschitz.
\end{lemma}

\begin{proof}
    Fix a point \(x \in U\) and a radius \(\rho > 0\) such that \(B^g_{3\rho}(x) \cup B^h_{3\rho}(x) \subset U\), and choose two points \(y,z \in B^g_{\rho}(x) \cap B^h_{\rho}(x)\). For any \(\varepsilon >0\) let \(\gamma_{\varepsilon}:[0,1] \to M\) be a piecewise \(\CS^1\)-curve such that
    \begin{align}
        \gamma_{\varepsilon}(0) = y, \quad \gamma_\varepsilon(1) = z, \quad L_g(\gamma_\varepsilon) \leq d_g(y,z)+\varepsilon.
    \end{align}
    We know from the triangle inequality that \(d_g(y,z) < 2\rho\), so for all \(0 < \varepsilon < 2\rho - d_g(y,z)\) the image of \(\gamma_\varepsilon\) must be contained in \(B^g_{2\rho}(y)\) and thus in \(U\) since \(B^g_{2\rho}(y)\subset B^g_{3\rho}(x)\). Then, for these values of \(\varepsilon\) we can use the fact that \(g\) and \(h\) are \(\lambda\)-close on \(U\) to estimate
    \begin{align}
        d_h(y,z) 
        \leq
        L_h(\gamma_\varepsilon) 
        =
        \int_0^1 \abs{\gamma_\varepsilon'}_hdt 
        \leq
        (1+\lambda)\int_0^1 \abs{\gamma_\varepsilon'}_gdt 
        =
        (1+\lambda)L_g(\gamma_\varepsilon) 
        \leq
        (1+\lambda)\left( d_g(y,z) +\varepsilon\right).
    \end{align}
    In the \(\varepsilon \to 0^+\) limit, we obtain \(d_h(y,z) \leq (1+\lambda)d_g(y,z)\) and thus, from the generality of \(y,z\), that \(id: (B^g_\rho(x) \cap B^h_{\rho}(x),g) \to (B^g_\rho(x) \cap B^h_{\rho}(x),h)\) is \((1+\lambda)\)-Lipschitz.\\
    By exchanging the roles of \(g\) and \(h\), we can conclude that it is \((1+\lambda)\)-biLipschitz.
\end{proof}

In a similar fashion, we study the inclusions of metric balls associated to different metrics.

\begin{lemma}
    \label{lemma: inclusion of balls}
    Let \(g, h\) be two continuous Riemannian metrics on \(M\) and \(U\subset M\) an open set. 
    If \(g\) and \(h\) are \(\lambda\)-close on \(U\) for some \(\lambda > 0\), then for any \(x \in U\) and \(\rho > 0\) such that \(B^g_{\rho}(x) \subset U\) we have
    \begin{align}
        B^h_{\rho/(1+\lambda)}(x) \subset B^g_\rho(x) \subset B^h_{(1+\lambda)\rho}(x).
    \end{align}
    The same holds true if the roles of \(g\) and \(h\) are reversed.
\end{lemma}

\begin{proof}
    Fix a point \(x \in U\) and a radius \(\rho > 0\) such that \(B^g_{\rho}(x) \subset U\) and choose a point \(y\in B^g_{\rho}(x)\). For any \(\varepsilon >0\) let \(\gamma_{\varepsilon}:[0,1] \to M\) be a piecewise \(\CS^1\)-curve such that
    \begin{align}
        \gamma_{\varepsilon}(0) = x, \quad \gamma_\varepsilon(1) = y, \quad L_g(\gamma_\varepsilon) \leq d_g(x,y)+\varepsilon.
    \end{align}
    For all \(0 < \varepsilon < \rho - d_g(x,y)\) the image of \(\gamma_\varepsilon\) must be contained in \(B^g_{\rho}(x)\), so for these values of \(\varepsilon\) we can use the fact that \(g\) and \(h\) are \(\lambda\)-close on \(B^g_\rho (x) \subset U\) to estimate
    \begin{align}
        d_h(x,y) 
        \leq
        L_h(\gamma_\varepsilon) 
        =
        \int_0^1 \abs{\gamma_\varepsilon'}_hdt 
        \leq
        (1+\lambda)\int_0^1 \abs{\gamma_\varepsilon'}_gdt 
        =
        (1+\lambda)L_g(\gamma_\varepsilon) 
        \leq
        (1+\lambda)\left( d_g(x,y) +\varepsilon\right).
    \end{align}
    In the \(\varepsilon \to 0^+\) limit, we obtain \(d_h(x,y) \leq (1+\lambda)d_g(x,y)\) and thus that \(y \in B_{(1+\lambda)\rho}^h(x)\).

    Suppose now \(y \notin B^g_\rho(x)\) and for any \(\varepsilon >0\) let \(\gamma_{\varepsilon}:[0,1] \to M\) be a piecewise \(\CS^1\)-curve with
    \begin{align}
        \gamma_{\varepsilon}(0) = x, \quad \gamma_\varepsilon(1) = y, \quad L_h(\gamma_\varepsilon) \leq d_h(x,y)+\varepsilon.
    \end{align}
    For any \(\varepsilon > 0\) put \(t_\varepsilon:= \inf\lbrace t\in [0,1]\, \lvert\,\gamma_\varepsilon(t)\notin B^g_\rho(x) \rbrace\), notice that the set is nonempty since \(\gamma_\varepsilon(1) = y \notin B^g_\rho(x)\). We can use that \(g\) and \(h\) are \(\lambda\)-close on \(B^g_\rho (x) \subset U\) to estimate for all \(\varepsilon > 0\)
    \begin{align}
        d_h(x,y)+\varepsilon 
        \geq 
        L_h(\gamma_\varepsilon)  
        =
        \int_0^1 \abs{\gamma'_\varepsilon}_h dt
        \geq
        \int_0^{t_\varepsilon} \abs{\gamma'_\varepsilon}_h dt
        \geq 
        \frac{1}{(1+\lambda)} \int_0^{t_\varepsilon} \abs{\gamma'_\varepsilon}_g dt \geq 
        \frac{\rho}{(1+\lambda)}.
    \end{align}
    The last inequality follows from \(\gamma_\varepsilon(t_\varepsilon) \notin B^g_\rho(x)\). As \(\varepsilon \to 0^+\), we obtain that \(d_h(x,y) \geq \rho/(1+\lambda)\) and thus that \(y \notin B^h_{\rho/(1+\lambda)}(x)\). From this, we can derive that \(B^h_{\rho/(1+\lambda)}(x) \subset B^g_{\rho}(x)\).
\end{proof}

 We also compare the Hausdorff measures associated to different metrics. 

\begin{lemma}
    \label{lemma: hausdorff measure comparison}
    Let \(g, h\) be two continuous Riemannian metrics on \(M\) and \(U\subset M\) an open set. 
    If \(g\) and \(h\) are \(\lambda\)-close on \(U\) for some \(\lambda > 0\), then for all \(m \in \N\) it holds
    \begin{align}
    \label{formula: hausdorff measure comparison}
        \frac{1}{(1+\lambda)^m}\haus^m_h \resmes U
        \leq
        \haus^m_g \resmes U
        \leq
        (1+\lambda)^m \haus^m_h \resmes U.
    \end{align}
\end{lemma}

\begin{proof}
    For any point \(x \in U\) there exists a radius \(\rho > 0\) such that \(B^g_{3\rho}(x) \cup B^h_{3\rho}(x) \subset U\), so we can put \(V= B^g_{\rho}(x) \cap B^h_{\rho}(x)\) and apply Lemma \ref{lemma: lambda-close implies loc biLip} to see that the identity map \(id:(V,g) \to (V,h)\) is \((1+\lambda)\)-biLipschitz. Then, it follows from the definition of the Hausdorff measures that for all \(m \in \N\) it holds
    \begin{align}
    \label{proof: estimate for haus measures}
        \frac{1}{(1+\lambda)^m}\haus^m_h \resmes V
        \leq
        \haus^m_g \resmes V
        \leq
        (1+\lambda)^m \haus^m_h \resmes V.
    \end{align}
    Let \(\lbrace U_k\rbrace_{k \in \N}\) be an exhaustion of \(U\) in open sets with \(U_k \subset \subset U\). For each \(U_k\) we can find a finite family \(\lbrace(x_i, \rho_i)\rbrace_{i =1, \dots, N} \) of pairs of points \(x_i \in U\) and radii \(\rho_i > 0\) such that we have \(B^g_{3\rho_i}(x_i) \cup B^h_{3\rho_i}(x_i) \subset U\) and, put \(V_i= B^g_{\rho_i}(x_i) \cap B^h_{\rho_i}(x_i)\), also \(U_k \subset \bigcup_{i =1}^N V_i\). The estimate \eqref{proof: estimate for haus measures} is valid on each \(V_i\), so also on \(U_k\) and thus \eqref{formula: hausdorff measure comparison} holds on \(U = \bigcup_{k \in \N} U_k\).
\end{proof}

By combining Lemma \ref{lemma: inclusion of balls} and Lemma \ref{lemma: hausdorff measure comparison} with Remark \ref{remark: existence of close charts}, we can obtain the expected leading term in the asymptotic expansion for the volume of geodesic balls with small radii.

\begin{corollary}
    \label{corollary: volume expansion for geodesic balls}
     For all points \(x \in M\) it holds 
    \begin{align}
        \label{formula: volume expansion for geodesic balls}
        \lim_{\rho \to 0^+} \frac{\mu_g(B^g_\rho(x))}{\rho^n} = \omega_n.
    \end{align}
    
\end{corollary}

Another important consequence of Lemma \ref{lemma: hausdorff measure comparison} is that the measurability of a set with respect to a Hausdorff measure defined via a metric-induced distance is independent of the chosen metric.

\begin{corollary}
    \label{corollary: equivalence of measurability}
     Let \(g, h\) be two continuous Riemannian metrics on \(M\). For all \(m \in \N\), a set \(E \subset M\) is \(\haus^m_g\)-measurable if and only if it is \(\haus^m_h\)-measurable.
\end{corollary}
\begin{proof}
    Fix \(m \in \N\). Let \(\lbrace W_k\rbrace_{k \in \N}\) be an increasing exhaustion of \(M\) in open sets with \(W_k \subset \subset M\) and for any set \(E \subset M\) put \(E_k = E \cap W_k\).  Since \(\haus^m_g\) is a Borel measure, \(E\) is \(\haus^m_g\)-measurable if and only if \(E_k\) is \(\haus^m_g\)-measurable for all \(k \in \N\), the same is true for \(\haus^m_h\) as well. For each \(W_k\), there exists a \(\lambda_k > 0\) such that \(g\) and \(h\) are \(\lambda_k\)-close on \(W_k\), so we can apply Lemma \ref{lemma: hausdorff measure comparison} to see that
    \begin{align}
        \frac{1}{(1+\lambda_k)^m}\haus^m_h \resmes W_k
        \leq
        \haus^m_g \resmes W_k
        \leq
        (1+\lambda_k)^m \haus^m_h \resmes W_k.
    \end{align}
    Hence, the measures \(\haus^m_g\resmes W_k\) and \(\haus^m_h \resmes W_k\) are Borel regular and equivalent, which implies that they have the same measurable sets. Then, for all \(k \in \N\) the set \(E_k\) is \(\haus^m_g\)-measurable if and only if it is \(\haus^m_h\)-measurable and thus \(E\) is \(\haus^m_g\)-measurable if and only if it is \(\haus^m_h\)-measurable.
\end{proof}

In view of the preceding corollary, we will simply state that a set is \(\haus^m\)-measurable, without specifying the metric used to define the Hausdorff measures; moreover, when \(m = n\) we will only state that the set is measurable for brevity.

\subsection{Tools of Geometric Measure Theory}

We present the basic objects of Geometric Measure Theory which appear in the next sections.

 \subsubsection{Partitions of unity}

 In many proofs of this paper, we suppose at first that \(M = \R^n\) and later obtain the general case via a ``partition of unity argument''. Below, we give a precise definition of what we mean by partition of unity.
\begin{definition}
\label{definition: partition of unity}
    Let \(B \subset M\) be a Borel set and \(\lbrace U_i \rbrace_{i \in \N}\) a locally finite cover of \(B\) in open sets. A partition of unity for \(B\) subordinated to the covering \(\lbrace U_i \rbrace_{i \in \N}\) is a countable family \(\lbrace \eta_i \rbrace_{i \in \N}\) of functions \(\eta_i \in \CS^\infty(\bigcup_{i \in \N} U_i)\) satisfying \(\supp \eta_i \subset U_i\) and \( 0 \leq \eta_i\leq 1\) for all \(i \in \N\), and 
    \begin{align}
        \sum_{i \in \N} \eta_i(x) = 1 \quad \text{for all }x\in B.
    \end{align}
\end{definition}

It is a classical theorem of differential topology that partitions of unity always exist.

\subsubsection{Lipschitz functions}

We will frequently focus on how Lipschitz functions interact with the objects we introduce. To that end, we present here two fundamental tools which we later use to obtain additional properties: Rademacher's theorem and approximation by smooth functions.
Both results are derived from their Euclidean versions through a partition of unity argument.

\begin{theorem}
    \label{theorem: Rademacher's Theorem}
    Let \(U \subset M\) be an open set and \(f\) a locally Lipschitz function on \(U\). There exists a Borel \(1\)-form \(df:U \to T^*M\) such that \(\abs{df}_g \in L^{\infty}_{\loc}(U)\) and \(f\) is differentiable at \(\mu_g\)-almost every  \(x\in U\) with differential equal to \(df(x)\).
\end{theorem}

\begin{lemma}
    \label{lemma: approximation for Lip functions}
    Let \(U \subset M\) be an open set and \(f\) a locally Lipschitz function on \(U\). There exists a sequence of smooth functions \(f_k \in \CS^{\infty}(U)\) such that \(f_k \to f\) locally uniformly in \(U\), \(df_k \to df\) pointwise \(\mu_g\)-a.e. and for any \(W \subset \subset U\) there exists a constant \(C_W>0\) for which \(\abs{df_k}_g \leq C_W\) on \(W\) for all \(k \in \N\).
\end{lemma}

\subsubsection{Density points}

For our purposes, it is more convenient to consider measure-theoretic notions of interior, exterior and boundary of a set, rather than the topological ones, which can behave unpredictably when the set is not regular. 

\begin{definition}
    \label{definition: density points}
    Let \(E \subset M\) be an \(\haus^n\)-measurable set. For any \(t \in [0,1]\) we define the set \(E^t\) of points of density \(t\) for \(E\) as the set of all points \(x \in M\) for which 
    \begin{align}
        \lim_{\rho \to 0^+} \frac{\mu_g\left({E \cap B^g_\rho(x)}\right)}{\mu_g\left({B^g_\rho(x)}\right)} = t.
    \end{align}
    The sets \(E^1\) and \(E^0\) are called, respectively, the measure-theoretic interior and exterior of \(E\) and \(\partial^*E = M \setminus \left(E^0\cup E^1\right)\) is called the essential boundary of \(E\).
\end{definition}

The measure-theoretic interior and exterior of a set, along with its essential boundary, encode qualitative geometric information and because of this they do not depend on the chosen metric.

\begin{lemma}
    \label{lemma: independece from the metric for density points}
    Let \(g\) and \(h\) be two continuous Riemannian metrics on \(M\). For any \( t \in [0,1]\) and \(\haus^n\)-measurable set \(E \subset M\)  we define \(E^t_g\) and \( E^t_h\) as the sets of points of density \(t\) for \(E\) with respect to \(g\) and \(h\). It holds
    \begin{align}
        E^0_g= E^0_h \quad \text{and} \quad E^1_g = E^1_h.
    \end{align}
\end{lemma}

\begin{proof}
     Since points of density \(1\) for \(E\) are points of density \(0\) for \(M\setminus E\) and the roles of \(g\) and \(h\) are symmetric, it is sufficient to prove that \(E^0_h \subset E^0_g\).
     Fix a point \(x \in E^0_h\) and choose a neighborhood \(U\subset \subset M\) of \(x\). We can always find a constant  \(\lambda >0\) for which \(g,h\) are \(\lambda\)-close on \(U\), so it is possible to apply Lemma \ref{lemma: hausdorff measure comparison} to get 
     \begin{align}
         (1+\lambda)^{-n} d\mu_h \leq d\mu_g \leq (1+\lambda)^n d\mu_h \quad \text{as measures on }U,
    \end{align}
    and Lemma \ref{lemma: inclusion of balls} to find for all \(\rho >0\) small enough 
    \begin{align}
        B^h_{\rho/(1+\lambda)}(x) \subset B^g_\rho(x) \subset B^h_{(1+\lambda)\rho }(x).
    \end{align}
     Then, for all \(\rho >0\) small enough we can estimate
     \begin{align}
         \frac{\mu_g\left(E\cap B^g_\rho(x)\right)}{\mu_g\left(B^g_\rho(x)\right)} 
         \leq 
         (1+\lambda)^{2n}\frac{\mu_h\left(E\cap B^g_\rho(x)\right)}{\mu_h\left(B^g_\rho(x)\right)} 
         \leq 
         (1+\lambda)^{2n}\frac{\mu_h\left(E\cap B^h_{(1+\lambda)\rho}(x)\right)}{\mu_h\left(B^h_{\rho/(1+\lambda)}(x)\right)}. \label{proof: invariance of density points 1}
     \end{align}
     From Corollary \ref{corollary: volume expansion for geodesic balls} we deduce that
     \begin{align}
          \lim_{\rho \to 0^+}\frac{\mu_h\left(B^h_{(1+\lambda)\rho}(x)\right)}{\mu_h\left(B^h_{\rho/(1+\lambda)}(x)\right)}
         = 
         (1+\lambda)^{2n},
     \end{align}
     and we can combine this with \eqref{proof: invariance of density points 1} to conclude that \(x \in E^0_g\):
     \begin{align}
         \limsup_{\rho\to0^+}\frac{\mu_g\left(E\cap B^g_\rho(x)\right)}{\mu_g\left(B^g_\rho(x)\right)}
         \leq
         (1+\lambda)^{4n} 
         \lim_{\rho \to 0^+}
         \frac{\mu_h\left(E\cap B^h_{(1+\lambda)\rho}(x)\right)}{\mu_h\left(B^h_{(1+\lambda)\rho}(x)\right)}
         = 0.
     \end{align}
\end{proof}

As a consequence, by applying Lebesgue's differentiation theorem in local coordinates we can see that the essential boundary is always \(\mu_g\)-negligible.

\begin{corollary}
    \label{corollary: reduced boundary is negligible}
    For any measurable set \(E \subset M\) it holds \(\mu_g(\partial^*E) =0\).
\end{corollary}

\subsubsection{Riesz representation theorems}
We recall the basic properties of continuous linear functionals acting on continuous functions or continuous vector fields and prove a Riesz-type representation theorem for the latter case. This representation result plays a central role in our treatment of functions of bounded variation.\\

\noindent In order to avoid confusion, we clarify that the definitions of total variation of a measure and Radon measure that we follow in this work are those given in Definitions 1.4 and 1.40 of  \cite{ambrosiofuscopallara_BVfunctions_2000}. 

\begin{definition}
\label{definition: continuous linear operator}
    Let \(U \subset M\) be an open set. We say that a linear functional \(T: \CS_c^0(U) \to \R\) is continuous if for all open sets \(W \subset \subset U\) it holds
    \begin{align}
        \abs{T}(W) :=\sup\left\lbrace \abs{T(\psi)} \, \lvert \, \psi \in \CS^0_0(W) \text{ with }\norm{\psi}_{\infty}\leq 1 \right\rbrace < +\infty.
    \end{align}
    In other words, \(T\) is continuous if for all \(W \subset \subset U\) the restriction \(T_{\lvert W}: \CS^0_0(W) \to \R\) is a continuous linear functional on the Banach space \((\CS^0_0(W), \norm{\, \cdot \,}_\infty)\).
\end{definition}

\begin{remark}
    \label{remark: total variation of functional}    
    By Theorem 1.53 in \cite{ambrosiofuscopallara_BVfunctions_2000}, the set function \(\abs{T}\) extends to a Borel measure on \(U\) such that, for every open set \(V \subset U\), it holds that
    \begin{align}
    \label{formula: extended total variation measure}
        \abs{T}(V) =\sup\left\lbrace \abs{T(\psi)} \, \lvert \, \psi \in \CS^0_c(V) \text{ with }\norm{\psi}_{\infty}\leq 1 \right\rbrace.
    \end{align}
    In particular, \(T\) is continuous precisely when \(\abs{T}\) is a Radon measure.
\end{remark}

A standard approach to constructing continuous linear functionals on \(\CS^0_c(U)\) is to first define a linear functional on a dense subspace, such as \(\CS^{1}_c(U)\), then use a boundedness assumption to extend to the whole space with continuity. We state this precisely in the lemma below.

\begin{lemma}
    \label{lemma: extension lemma for linear operators}
     Let \(U \subset M\) be an open set and \(D\) a linear subspace of \(\CS^0_c(U)\) such that \(D \cap \CS^0_c(W)\) is dense in \((\CS^0_0(W), \norm{\, \cdot\, }_{\infty})\) for all open sets \(W \subset \subset U\). If \(T: D \to \R\) is a linear functional which satisfies for all open sets \(W \subset \subset U\)
     \begin{align}
     \label{formula: extension lemma for linear operators}
         \abs{T}_{(D)}(W) =\sup\left\lbrace \abs{T(\psi)} \, \lvert \, \psi \in D \cap \CS^0_c(W) \text{ with }\norm{\psi}_{\infty}\leq 1 \right\rbrace < +\infty,
     \end{align}
     then \(T\) extends uniquely to a continuous linear functional on \(\CS^0_c(U)\) with \(\abs{T}_{(D)} =  \abs{T}\).
\end{lemma}

Since \((U,d_g)\) is locally compact and separable, we can characterize continuous linear functionals on \(\CS_c^0(U)\) through Riesz's representation theorem, as stated in Corollary 1.55 of \cite{ambrosiofuscopallara_BVfunctions_2000}.

\begin{theorem}
    \label{theorem: standard riesz theorem}
    Let \(U \subset M\) be an open set and \(T: \CS^0_c(U) \to \R\) a continuous linear functional. There exists a unique Radon measure on \(U\), still denoted by \(T\), such that for all \(\psi \in \CS^0_c(U)\)
    \begin{align}
        T(\psi) = \int_U \psi dT. 
    \end{align}
    Moreover, the total variation of the measure \(T\) is the positive Radon measure \(\abs{T}\).
\end{theorem}

From Definition \ref{definition: continuous linear operator}, it is clear that we can derive a compactness theorem for continuous linear functionals on \(\CS^0_c(U)\) from Banach-Alaoglu's theorem and a diagonal argument.

\begin{proposition}
    \label{proposition: compactness for continuous linear functionals}
    Let \(U \subset M\) be an open set and \(T_k\) a sequence of continuous linear functionals \(T_k: \CS^0_c(U) \to \R\) such that \(\sup_k \abs{T_k}(W) < +\infty\) for all open sets \(W \subset \subset U\). Then, there exists a subsequence \(T_{k_l}\) and a continuous linear functional \(T: \CS^0_c(U) \to \R\) such that for all \(\psi \in \CS^0_c(U)\)
    \begin{align}
        \lim_{l \to \infty}T_{k_l}(\psi) = T(\psi). 
    \end{align}
    Moreover, for all open sets \(V \subset U\) we also have that \(\abs{T}(V) \leq \liminf_{l \to \infty}\abs{T_{k_l}}(V)\). 
\end{proposition}

Through the Riemannian structure of \((M,g)\), we can also give a notion of continuity for linear functionals defined on continuous vector fields, analogous to the one for continuous functions.

\begin{definition}
\label{definition: continuous linear operator on vector fields}
    Let \(U \subset M\) be an open set. We say that a linear functional \(T: \Gamma_c^0(TU) \to \R\) is continuous if for all open sets \(W \subset \subset U\) it holds
    \begin{align}
        \abs{T}(W) =\sup\left\lbrace \abs{T(X)} \, \big\lvert\, X \in \Gamma^0_0(TW) \text{ with }\norm{X}_{L^\infty(TW,g)}\leq 1 \right\rbrace < +\infty.
    \end{align}
    In other words, we say that \(T\) is continuous if for all \(W \subset \subset U\) the restriction \(T_{\lvert W}: \Gamma^0_0(TW) \to \R\) is a continuous linear functional on the Banach space \((\Gamma^0_0(TW), \norm{\, \cdot \,}_{L^\infty(TW,g)})\).
\end{definition}

The counterparts of Remark \ref{remark: total variation of functional}, Lemma \ref{lemma: extension lemma for linear operators} and Proposition \ref{proposition: compactness for continuous linear functionals} for continuous linear functionals on \(\Gamma^0_c(TU)\) also hold and their validity follows from the same arguments used in the case of continuous linear functionals on \(\CS^0_c(U)\). Additionally, a representation theorem similar to the one of Theorem \ref{theorem: standard riesz theorem} is also valid, as shown in Theorem 1 of \cite{riesz_thm_pallara}.

\begin{theorem}
    \label{theorem: vector riesz theorem}
    Let \(U\subset M\) be an open set and \(T: \Gamma^0_c(TU) \to \R\) a continuous linear functional. There exists a Borel \(1\)-form \(\nu:U \to T^*M\) with \(\abs{\nu}_g = 1\) at \(\abs{T}\)-a.e. point in \(U\), such that for all \(X \in \Gamma^0_c(TU)\) 
    \begin{align}
        T(X) = \int_U \nu(X)d\abs{T}. 
    \end{align}
    Moreover, this representation is unique in the following sense: if there exist a positive Radon measure \(\mu\) on \(U\) and a Borel 1-form \(\alpha:U \to T^*M\) with \(\abs{\alpha}_g = 1\) at \(\mu\)-a.e. point in \(U\), such that for all \(X \in \Gamma^0_c(TU)\) 
    \begin{align}
        T(X) = \int_U \alpha(X) d\mu, 
    \end{align}
    then \(\mu = \abs{T}\) and \(\alpha = \nu\) at \(\abs{T}\)-a.e. point in \(U\).
\end{theorem}

\subsubsection{Countably rectifiable sets}

We provide a short overview of \(\haus^{n-1}_g\)-countably rectifiable sets, as this notion of regularity appears in the study of sets of finite perimeter and in connection with the weak traces of functions of bounded variation and divergence-measure fields.

\begin{definition}
    \label{definition: rectifiable sets} 
    A set \(\Gamma \subset M\) is countably \(\haus_g^{n-1}\)-rectifiable if it is a Borel set and there exists a countable family of open sets \(A_i \subset \R^{n-1}\) and Lipschitz functions \(f_i: (A_i, \delta) \to (M,g)\) such that
    \begin{align}
        \haus_g^{n-1}\left( \Gamma \setminus \bigcup_{i \in \N} f_i\left(A_i\right)\right) = 0.
    \end{align}
\end{definition}

The following properties are straightforward consequences of the definition of rectifiability.

\begin{lemma}
    \label{lemma: basic properties of rectifiable sets}\hfill 
    \begin{enumerate}
        \item Let \(\lbrace \Gamma_i \rbrace_{i \in \N}\) be a countable family of countably \(\haus_g^{n-1}\)-rectifiable sets in \(M\), then their union \(\Gamma = \bigcup_{i \in \N} \Gamma_i\) is countably \(\haus_g^{n-1}\)-rectifiable.
        \item Let \(\Gamma \subset M\) be a countably \(\haus_g^{n-1}\)-rectifiable set and  \(B \subset M\) a Borel set. Then, the intersection \(\Gamma\cap B\) is countably \(\haus_g^{n-1}\)-rectifiable.
        \item Let \(\Gamma \subset M\) be a countably \(\haus_g^{n-1}\)-rectifiable set, \(U \subset M\) an open set and \(f:(U,g) \to (N,h)\) a Lipschitz homeomorphism, then \(f(\Gamma \cap U)\) is countably \(\haus^{n-1}_h\)-rectifiable.
    \end{enumerate}
\end{lemma}

Given another continuous Riemannian metric \(h\) on \(M\), the identity map \(id:(M,g) \to (M,h)\) is locally biLipschitz by Lemma \ref{lemma: lambda-close implies loc biLip}, so we can deduce from the previous lemma that
\begin{align}
    \Gamma  \text{ is countably \(\haus^{n-1}_g\)-rectifiable}
    \iff 
    \Gamma  \text{ is countably \(\haus^{n-1}_h\)-rectifiable}.
\end{align}
With this understanding, going forward we will simply say that a set is countably rectifiable, with no reference to the specific \((n-1)\)-dimensional Hausdorff measure used in the definition.\\

A fundamental result in rectifiability theory is that countably rectifiable sets can be written as a disjoint union of pieces of hypersurfaces, up to an \(\haus^{n-1}_g\)-negligible set.

\begin{lemma}
    \label{lemma: rectifiable sets are unions of hypersurfaces}
    A Borel set \(\Gamma\subset M\) is countably rectifiable if and only if there exist a countable family of embedded \(\CS^1\)-hypersurfaces \(\Sigma_i\subset M\) and disjoint Borel sets \(\Gamma_i \subset \Sigma_i \cap \Gamma\) such that 
    \begin{align}
        \haus_g^{n-1}\left(\Gamma \setminus \bigcup_{i \in \N} \Gamma_i\right) = 0.
    \end{align}
    In particular, any countably rectifiable set is \(\sigma\)-finite with respect to \(\haus^{n-1}_g\).
\end{lemma}
\begin{proof}
   We can use Lemma \ref{lemma: basic properties of rectifiable sets} \((c)\) to reduce our claim to the classical case \((M,g) = (\R^n, \delta)\), for which a proof can be found in Lemma 11.1 of \cite{gmt_lectures_simon}. The sets \(\Gamma_i \) are Borel because they are constructed using set operations that only involve the Borel sets \(\Gamma\) and \(\Sigma_i\). Moreover, each \(\Gamma_i\) is \(\sigma\)-finite with respect to \(\haus^{n-1}_g\) because it is a subset of an embedded submanifold, thus also \(\Gamma\) is \(\sigma\)-finite with respect to \(\haus^{n-1}_g\).
\end{proof}

Through  Lemma \ref{lemma: rectifiable sets are unions of hypersurfaces}, we can define a notion of orientation for countably rectifiable sets.

\begin{definition}
    \label{definition: orientation for a rectifiable set}
    Let \(\Gamma \subset M\) be a countably rectifiable set and \(\lbrace \Gamma_i\rbrace_{i \in \N}\) a family of disjoint Borel subsets of \(\Gamma\), each contained in  an embedded \(\CS^1\)-hypersurface \(\Sigma_i\) and satisfying 
    \begin{align}
        \haus^{n-1}_g\left(\Gamma \setminus \bigcup_{i \in \N} \Gamma_i\right) = 0.
    \end{align}
    An orientation for \(\Gamma\) is a Borel \(1\)-form \(\nu:\Gamma \to T^*M\) which satisfies 
    \begin{align}
        \nu(x)_{\lvert T_x\Sigma_i} = 0 \quad \text{and} \quad \abs{\nu(x)}_g=1 \quad \text{for \(\haus_g^{n-1}\)-a.e. }x\in \Gamma_i \text{ for all }i \in \N.
    \end{align}
    We say that two orientations \(\nu_1, \nu_2\) on \(\Gamma\) are equivalent if \(\nu_1 = \nu_2\) at \(\haus^{n-1}_g\)-a.e. point in \(\Gamma\).
\end{definition}

Since for any two embedded \(\CS^1\)-hypersurfaces \(\Sigma_1,\Sigma_2\) it holds \(T_x\Sigma_1 = T_x\Sigma_2\) at \(\haus^{n-1}_g\)-a.e. point in \(\Sigma_1 \cap \Sigma_2\), the definition of orientation for a countably rectifiable set \(\Gamma\) does not depend on the way we represent \(\Gamma\) as a union of pieces of hypersurfaces. In the case of embedded hypersurfaces, we also define a notion of orientability.

\begin{definition}
    \label{definition: orientability}
    Let \(\Sigma \subset M\) be an embedded \(\CS^1\)-hypersurface, we say that \(\Sigma\) is orientable if there exists a continuous \(1\)-form \(\nu: \Sigma \to T^*M\) that is an orientation for \(\Sigma\).
\end{definition}

\begin{remark}
\label{remark: on the definition of orientation} 
\hfill
    \begin{enumerate}
        \item If \(M\) is orientable, then an embedded \(\CS^1\)-hypersurface \(\Sigma\) is orientable in the sense of Definition \ref{definition: orientability} if and only if it is orientable as a manifold in the standard sense.
        \item If \(\Omega\) is an open set with \(\CS^1\)-boundary, it is straightforward to check that the boundary \(\partial \Omega\) is orientable. In this case, we call inner normal form of \(\partial \Omega\) the continuous orientation for \(\partial \Omega\) that is positive on the vectors in \(T^{\bot}\partial \Omega\) that are pointing towards \(\Omega\).    
        \item Any embedded \(\CS^1\)-hypersurface \(\Sigma\) is locally orientable, in the sense that any point \(x \in \Sigma\) has an open neighborhood \(U \subset \Sigma\) which is orientable. In particular, we can assume that the hypersurfaces given by Lemma \ref{lemma: rectifiable sets are unions of hypersurfaces} are orientable.
    \end{enumerate}
\end{remark}

As one might imagine, a countably rectifiable set always admits an orientation. 
In fact, if \(\Gamma\) is a countably rectifiable set, we can construct an orientation \(\nu\) for \(\Gamma\) by taking \(\Gamma_i\) and \(\Sigma_i\) as in Lemma \ref{lemma: rectifiable sets are unions of hypersurfaces}, with \(\Sigma_i\) orientable, choosing a continuous orientation \(\nu_i\) for each \(\Sigma_i\) and defining 
\begin{align}
    \nu = \sum_{i \in \N} \chi_{\Gamma_i }\nu_i.
\end{align}

\begin{remark}
    \label{remark: uniqueness of orientation for rectifiable sets}    
    Given two orientations \(\nu_1\) and \(\nu_2\) for a countably rectifiable set \(\Gamma\), the Borel function \(\sigma = g(\nu_1, \nu_2)\) has values in \(\lbrace-1, 1\rbrace\) at \(\haus_g^{n-1}\)-a.e. point in \(\Gamma\) and satisfies
    \begin{align}
        \nu_1(x) = \sigma(x) \nu_2(x) \quad \text{for \(\haus_g^{n-1}\)-a.e. }x\in \Gamma.
    \end{align}
\end{remark}

In the following lemmas we state the locality and metric-independence of orientations, both are direct consequences of the definition of orientation.

\begin{lemma}
    \label{lemma: locality of orientations}
     Let \(\Gamma_1\) and \(\Gamma_2\) be two countably rectifiable sets oriented by \(\nu_1\) and \(\nu_2\) respectively. Then, \(\nu_{1\lvert \Gamma_1\cap \Gamma_2}\) and \(\nu_{2\lvert \Gamma_1\cap \Gamma_2}\) are orientations for \(\Gamma_1 \cap \Gamma_2\).
\end{lemma}

\begin{lemma}
    \label{lemma: independence from the metric for orientations}  
         Let \(h\) be a continuous Riemannian metric on \(M\) and \(\Gamma\) a countably rectifiable set. If a Borel \(1\)-form \(\nu:\Gamma \to T^*M\) is an orientation for \(\Gamma\) with respect to \(h\), then \(\nu/\abs{\nu}_g\) is an orientation with respect to \(g\), where \(\nu/\abs{\nu}_g\) is arbitrarily set to \(0\) if \(\nu = 0\).
\end{lemma}

We end this section with a change-of-variables formula for the restriction to a countably rectifiable set of the \((n-1)\)-dimensional Hausdorff measures associated with two different metrics. This formula was proved for smooth metrics in Corollary 5.10 of \cite{BV_in_manifold_koltai}, and a review of their argument shows that it also holds for continuous metrics.

\begin{proposition}
    \label{proposition: change of variable for haus n-1}
    Let \(h\) be another continuous Riemannian metric on \(M\), \(\Gamma\) a countably rectifiable set and \(\nu_h\) an orientation for \(\Gamma\) with respect to \(h\). Put \(\theta = d\mu_g /d\mu_h\), it holds that
    \begin{align}
    \label{formula: change of variables for haus n-1}
        \haus^{n-1}_g \resmes \Gamma = \theta \abs{\nu_h}_g \haus^{n-1}_h \resmes \Gamma.
    \end{align}
\end{proposition}

%% file: DMfields.tex
\section{Divergence-measure fields}

\begin{definition}
\label{definition: distributional divergence}
    Let \(U \subset M \) be an open set. The distributional divergence of a vector field \(X \in L^{\infty}_{\loc}(TU)\) is the linear operator \(\div_gX : \CS^1_c(U) \to \R\) defined for any \(\psi\in \CS^1_c(U)\) by  
\begin{align}
    \ip{\div_g X, \psi } = - \int _{U} d\psi (X) d\mu_g.
\end{align}
\end{definition}

Our interest lies in those vector fields whose distributional divergence can be represented by a Radon measure or a locally integrable function.

\begin{definition}
\label{definition: divergence-measure fields}
    Let \(U \subset M\) be an open set.
    \begin{enumerate}
        \item We say that a vector field \(X \in L_{\loc}^{\infty}(TU)\) is a divergence-measure field on \(U\) if its distributional divergence \(\div_gX\) extends to a continuous linear operator on \(\CS^0_c(U)\).
        \item We say that a vector field \(X\in L^{\infty}(TU,g)\) is a bounded divergence-measure field on \(U\) if it is a divergence-measure field and \(\abs{\div_gX}\) is a finite Radon measure on \(U\).
        \item We denote by \(\dml(U,g)\) (resp.\,\(\dm(U,g)\)) the space of all (bounded) divergence-measure fields on \(U\).
        \item For \(p \in [1, \infty]\), we denote by \(\dm_{\loc}^{p}(U, g)\)  (resp.\,\(\dm^{p}(U, g)\)) the spaces of all (bounded) divergence-measure fields \(X\) on \(U\) whose divergence satisfies    
        \[
        \abs{\div_gX}\ll\mu_g 
        \quad \text{and} \quad 
        \div_gX\in L^p_{\loc}(U) \text{ (resp.\,\(L^p(U,g)\))}.
        \]
    \end{enumerate}
\end{definition}

Divergence-measure fields serve as a fundamental ingredient for many other distributional operators, either as a building block, like in the case of the distributional normal trace of Definition \ref{definition: weak normal trace} and Anzellotti’s pairing measure of Definition \ref{definition: Anzellotti pairing}, or as a class of test vector fields, like in the case of the distributional differential of Definition \ref{definition: distributional differential}. In addition, they are also a class of non-smooth vector fields that still admit a weak notion of normal trace across countably rectifiable sets, as we see later in this section.\\

Starting from the definition of distributional divergence, we can find a clear correspondence between the divergence-measure fields associated to two different metrics.

\begin{lemma}
\label{lemma: comparison of divergence measures for different metrics}
    Let \(U \subset M\) be an open set and \(h\) another continuous Riemannian metric on \(U\). Put \(\theta = d\mu_g/ d\mu_h\), for all \(X \in L_{\loc}^{\infty}(TU)\) and \(\psi\in \CS^1_c(U)\) we have 
    \begin{align}
        \label{equation: comparison of divergence measures for different metrics}
        \ip{\div_{g} X, \psi} = \ip{\div_{h} \theta X, \psi}. 
    \end{align}
    In particular, \(X \in \dml(U, g)\) if and only if \(\theta X \in \dml(U,h)\). For any \(p \in [1, \infty]\), the same correspondence holds for \(\dml^p(U, g)\) and \(\dml^p(U, h)\).
\end{lemma}

For convenience, we also state a change-of-variables formula for the distributional divergence.

\begin{lemma}
    \label{lemma: change of variable for distributional divergence}
    Let \(U \subset M\) be an open set, \(W\subset N\) an open subset of another manifold \(N\) and \(\varphi:U\to W\) a diffeomorphism. For all \(X \in L^{\infty}_{\loc}( TU)\) and \(\psi \in \CS^1_c(U)\) we have
    \begin{align}
    \label{formula: change of variable for distributional divergence}
        \ip{\div_g X, \psi} = \ip{\div_{\varphi_*g} \varphi_*X, \psi \circ \varphi^{-1}}.
    \end{align}
    In particular, \(X \in \dml(U, g)\) if and only if \(\varphi_*X \in \dml(W, \varphi_*g)\). For any \(p \in [1, \infty]\), the same correspondence holds for \(\dml^p(U, g)\) and \(\dml^p(W, \varphi_*g)\).
\end{lemma}

The previous two lemmas will often be used in conjunction, and without mention, when working in local coordinates. Additionally, Lemma \ref{lemma: comparison of divergence measures for different metrics} allows us to prove the existence of many divergence-measure fields by comparing \(g\) with a smooth metric. 

\begin{corollary}
    \label{corollary: existence of many DM fields}
    Let \(U \subset M\) be an open set and \(\tilde{g}\) a smooth Riemannian metric on \(U\). Put \(\theta = d\mu_{\tilde g}/d\mu_{g}\), for all vector fields \(X \in \Gamma_c^1(TU)\) it holds that \(\theta X \in \dm^{\infty}(U, g) \cap \Gamma^0_c(TU)\). Moreover, \(\dm^{\infty}(U, g) \cap \Gamma^0_0(TW)\) is dense in \(\big(\Gamma^0_0(TW), \norm{\,\cdot\, }_{L^\infty(TW,g)} \big)\) for all open sets \(W \subset \subset U\).
\end{corollary}
\begin{proof}
    Since \(\tilde{g}\) is smooth, the standard Gauss-Green formula tells us that any \(X \in \Gamma^1_c(TU)\) belongs to \(\dm^{\infty}(U, {\tilde g})\), so it follows from Lemma \ref{lemma: comparison of divergence measures for different metrics} that we have \(\theta X \in \dm^{\infty}(U, g) \cap \Gamma^0_c(TU)\).\\
   Now fix an open set \(W \subset \subset U\), to prove the density of \(\dm^{\infty}(U, g) \cap \Gamma_0^0(TW)\) in \(\Gamma^0_0(TW)\), fix a vector field \(Y \in \Gamma^0_0(TW)\) and a constant \(\varepsilon>0\). The function \(\theta\) is positive inside of \(U\), so \(\theta^{-1} \in \CS^0(U)\) and the vector field \(\theta^{-1} Y\) belongs to \( \Gamma_0^0(TW)\). Then, we can use the density of \(\Gamma^1_c(TW)\) in \(\big(\Gamma^0_0(TW), \norm{\,\cdot\, }_{L^\infty(TW,g)} \big)\) to find a vector field \(X_{\varepsilon} \in \Gamma^1_c(TW)\) such that
    \begin{align}
        \abs{\theta^{-1}Y -X_{\varepsilon}}_g 
        \leq \varepsilon/\max_{\overline{W}} \theta 
        \quad \text{in }U.
    \end{align}
   Then, the vector field \(\theta X_{\varepsilon} \in \dm^{\infty}(U,g)\cap \Gamma_0^0(TW)\) satisfies \(\abs{Y - \theta X_{\varepsilon}}_g  \leq \varepsilon \) in \(U\).
\end{proof}

    Despite their low regularity, divergence-measure fields admit a weak notion of normal trace across countably rectifiable sets. In order to define it, we retrace the construction carried out in Section 3 of \cite{Ambrosio_Crippa_Maniglia_Traces_and_fine_properties}: first we define the normal trace on \(\CS^1\)-boundaries, then we exploit its locality to extend the definition to 
     \(\CS^1\)-hypersurfaces, and finally we use Lemma \ref{lemma: rectifiable sets are unions of hypersurfaces} to 
    extend it once more to any countably rectifiable set.

\begin{definition}
\label{definition: weak normal trace}
    Let \(U \subset M\) be an open set and \(\Omega \subset \subset U\) an open set with \(\CS^1\)-boundary. The distributional normal trace  of a vector field \(X \in \dml(U,g)\) on \(\partial \Omega\) is the linear operator \(\tr_g(X, \partial \Omega): \CS^1_c(U) \to \R\) defined for any \(\psi \in \CS^1_c(U)\) by
    \begin{align}
        \label{formula: weak normal trace}
        \ip{\tr_g(X, \partial \Omega), \psi} 
        =
        -\int_\Omega d\psi(X) d\mu_g - \int_\Omega \psi d\div_g X.
    \end{align}
\end{definition}

Notice that if \(g\) is smooth and \(X \in \Gamma_c^1(TU)\), then the standard Gauss-Green formula gives us  
\begin{align}
    \ip{\tr_g(X, \partial \Omega), \psi} 
        =
        \int_{\partial \Omega} \nu_{ \partial \Omega}(X) \psi d\haus^{n-1}_g,
\end{align}
for all \(\psi \in \CS^1_c(U)\), where \(\nu_{ \partial \Omega}\) is the inner normal form to \(\partial \Omega\). In Proposition \ref{proposition: existence of weak normal trace}, we will show that even without assuming the additional regularity of \(g\) and \(X\), the distributional normal trace of \(X\) on \(\partial \Omega\) can still be represented by a function in \(L^{\infty}(\partial \Omega, \haus^{n-1}_g)\). Before doing so, it will be useful to have the analogues of Lemmas \ref{lemma: comparison of divergence measures for different metrics} and \ref{lemma: change of variable for distributional divergence} for the weak normal trace at our disposal, as these results will be needed for the proof of said proposition.

\begin{lemma}
    \label{lemma: comparison of normal trace for different metrics}
    Let \(U\subset M\) be an open set, \(h\) another continuous Riemannian metric on \(U\) and \(\Omega \subset \subset U\) an open set with \(\CS^1\)-boundary. Put \(\theta = d\mu_g/d\mu_h\), for all \(X \in \dml(U,g)\) and \(\psi \in \CS^1_c(U)\) we have
    \begin{align}
        \label{formula: comparison of normal trace for different metrics}
        \ip{\tr_g(X, \partial \Omega), \psi}
        = 
        \ip{\tr_h(\theta X, \partial \Omega), \psi}.
    \end{align}
\end{lemma}
\begin{proof}
    It follows immediately from the definition of distributional normal trace and \eqref{equation: comparison of divergence measures for different metrics}.
\end{proof}

\begin{lemma}
    \label{lemma: change of variable for normal trace}
    Let \(U \subset M\) be an open set, \(W \subset N\) an open subset of another manifold \(N\), \(\varphi:U \to W\) a diffeomorphism and  \(\Omega \subset \subset U\) an open set with \(\CS^1\)-boundary. Put \(\Omega' = \varphi(\Omega)\), for all \(X \in \dml(U,g)\) and \(\psi \in \CS^1_c(U)\) we have
    \begin{align}
    \label{formula: change of variable for normal trace}
    \ip{\tr_g(X, \partial \Omega), \psi}
        = 
    \ip{\tr_{\varphi_*g}(\varphi_*X, \partial \Omega'), \psi \circ \varphi^{-1}}.
    \end{align}
\end{lemma}
\begin{proof}
    It follows immediately from the definition of distributional normal trace and \eqref{formula: change of variable for distributional divergence}.
\end{proof}

\begin{proposition}
       \label{proposition: existence of weak normal trace}
     Let \(U \subset M\) be an open set and \(\Omega \subset \subset U\) an open set with \(\CS^1\)-boundary. For all \(X \in \dml(U,g)\), there exists a unique function \([X,\nu_{\partial\Omega}]_g \in L^{\infty}(\partial \Omega,\, \haus^{n-1}_g)\) such that for any \(\psi \in \CS^1_c(U)\) it holds
    \begin{align}
         \label{formula: representation of weak normal trace}
         \ip{\tr_g(X, \partial \Omega), \psi} 
         =
         \int_{\partial \Omega} \psi  [X,\nu_{\partial\Omega}]_g  d\haus^{n-1}_g.
    \end{align}
    Moreover, the function \([X,\nu_{\partial\Omega}]_g\) satisfies the estimate 
     \begin{align}
     \label{formula: L infinity estimate for the weak normal trace}
         \norm{[X,\nu_{\partial\Omega}]_g}_{L^{\infty}(\partial \Omega, \haus^{n-1}_g)} 
         \leq
         \norm{X}_{L^{\infty}(T\Omega,g)},
     \end{align}
   and is local in the following sense: let \(\Omega_1, \Omega_2 \subset\subset U\) be two open sets with \(\CS^1\)-boundary, then for any Borel set \(B \subset \partial \Omega_1 \cap \partial \Omega_2\) such that the inner normal forms \(\nu_{\partial \Omega_1}, \nu_{\partial \Omega_2}\) coincide on \(B\) it holds
     \begin{align}
         [X, \nu_{\partial \Omega_1}]_g 
         = 
         [X, \nu_{\partial \Omega_2}]_g \quad \text{\(\haus^{n-1}_g\)-a.e.  on  \(B\)}. 
     \end{align}
\end{proposition}

\begin{proof}
    To start, we observe that there can be at most one function \(f \in L^{\infty}(\partial \Omega, \haus^{n-1}_g)\) satisfying 
    \begin{align}
    \label{proof: representation of weak normal trace}
        \ip{\tr_g(X, \partial \Omega), \psi} 
         =
         \int_{\partial \Omega}   \psi f d\haus^{n-1}_g.
    \end{align}
    In fact, suppose that \(f_1, f_2 \in L^{\infty}(\partial \Omega, \haus^{n-1}_g) \) are two functions which satisfy \eqref{proof: representation of weak normal trace}. For any function \(\psi \in \CS^1(\partial \Omega)\), we can find an extension \(\overline{\psi} \in \CS^1_c(U)\), so it holds that
    \begin{align}
        \int_{\partial \Omega}  \psi f_1 d\haus^{n-1}_g
        = 
        \ip{\tr_g(X, \partial \Omega), \overline{\psi}} 
        =
        \int_{\partial \Omega}  \psi f_2  d\haus^{n-1}_g.
    \end{align}
    Since this holds for any \(\psi \in \CS^1(\partial \Omega)\), we can use the density of \(\CS^1(\partial \Omega)\) in \(L^1(\partial \Omega, \haus^{n-1}_g)\) to conclude that \(f_1\) and \(f_2\) are equal as functions in \(L^{\infty}(\partial \Omega, \haus^{n-1}_g)\).\\

    As a first step, we prove the proposition, with the exception of \eqref{formula: L infinity estimate for the weak normal trace},  when \(U \subset \R^n\) and \(g\) is a continuous Riemannian metric on \(U\) that is \(\lambda\)-close to the Euclidean metric, for some \(\lambda > 0\). Put \(\theta = d\mu_g/d\mu_\delta\), for any \(X \in \dml(U,g)\) Lemma \ref{lemma: comparison of divergence measures for different metrics} ensures that \(\theta X \in \dml(U, \delta)\), so we can apply Proposition 3.2 of \cite{Ambrosio_Crippa_Maniglia_Traces_and_fine_properties} to find a function \([\theta X,\nu_{\partial\Omega}]_\delta \in L^{\infty}(\partial \Omega, \haus^{n-1}_\delta)\) such that
    \begin{align}
        \ip{\tr_\delta(\theta X, \partial \Omega), \psi} 
         =
         \int_{\partial \Omega} \psi [\theta X,\nu_{\partial\Omega}]_\delta d\haus^{n-1}_\delta,
    \end{align}
    for all \(\psi \in \CS^1_c(U)\), together with the estimate 
    \begin{align}
    \label{proof: proof of existence of trace, euclidean estimate}
         \norm{[\theta X,\nu_{\partial\Omega}]_\delta}_{L^{\infty}(\partial \Omega, \haus^{n-1}_\delta)} 
         \leq
         \norm{\theta X}_{L^{\infty}(T\Omega,\delta)}.
    \end{align}
    Let \(\nu_g\) be the inner normal form to \(\partial \Omega\) with respect to \(g\), we can use \eqref{formula: comparison of normal trace for different metrics} and Proposition \ref{proposition: change of variable for haus n-1} to show that 
    \begin{align}
    \label{proof: existence of trace, change of variable formula}
        \ip{\tr_g(X, \partial \Omega), \psi} 
        =
        \int_{\partial \Omega}\psi   [\theta X,\nu_{\partial\Omega}]_\delta d\haus^{n-1}_\delta
        = 
        \int_{\partial \Omega} \psi  [\theta X,\nu_{\partial\Omega}]_\delta  \theta ^{-1} \abs{\nu_g}_\delta d\haus^{n-1}_g, 
    \end{align}
    which means that \eqref{formula: representation of weak normal trace} is satisfied by \([X,\nu_{\partial\Omega}]_g = \theta ^{-1} \abs{\nu_g}_\delta [\theta X,\nu_{\partial\Omega}]_\delta\). The locality of \([X,\nu_{\partial\Omega}]_g\) follows from the locality of \([\theta X,\nu_{\partial\Omega}]_\delta\), established in Proposition 3.2 of \cite{Ambrosio_Crippa_Maniglia_Traces_and_fine_properties} as well. Regarding the estimate \eqref{formula: L infinity estimate for the weak normal trace}, we can use the \(\lambda\)-closeness of \(g\) and \(\delta\), \eqref{formula: hausdorff measure comparison} and \eqref{proof: proof of existence of trace, euclidean estimate} to obtain
    \begin{align}
        \norm{[X,\nu_{\partial\Omega}]_g}_{L^{\infty}(\partial \Omega, \haus^{n-1}_g)} 
        & = 
        \norm{\theta^{-1} \abs{\nu_g}_\delta [\theta X,\nu_{\partial\Omega}]_\delta}_{L^{\infty}(\partial \Omega, \haus^{n-1}_\delta)}
        \leq 
        (1+\lambda)^{n+1}\norm{[\theta X,\nu_{\partial\Omega}]_\delta}_{L^{\infty}(\partial \Omega, \haus^{n-1}_\delta)}
        \\
        &\leq 
        (1+\lambda)^{n+1} \norm{\theta X}_{L^{\infty}(T\Omega, \delta)}
        \leq 
        (1+\lambda)^{2n+2} \norm{X}_{L^{\infty}(T\Omega, g)}. \label{proof: rough L infinity estimate for the weak normal trace}
    \end{align}
    Next, we address the general case. For any fixed \(\lambda > 0\), we can find two finite families of open sets \(\lbrace A_i\rbrace_{i= 1,\ldots, N}\) and \(\lbrace B_i \rbrace_{i= 1,\ldots, N}\) covering \(\overline{\Omega}\) such that \(B_i \subset \subset A_i \subset \subset U\) and each \(A_i\) supports a \((1+\lambda)\)-biLipschitz chart \(\varphi_i:A_i \to V_i\). Next, take a partition of unity \(\lbrace \eta_i \rbrace_{i =1, \ldots, N}\) for \(\Omega\) subordinated to the covering \(\lbrace B_i \rbrace_{i= 1,\ldots, N}\) with \(\eta_i \in \CS^{\infty}_c(B_i)\). For each \(i =1, \dots, N\), let \(\Omega_i \subset \subset A_i\) be an open set with \(\CS^1\)-boundary such that 
    \[
    \Omega \cap  \lbrace \eta_i > 0\rbrace \subset \Omega_i \subset  \Omega \cap A_i.
    \]
    Note that from this condition we also get \(\partial \Omega_i \cap \lbrace \eta_i > 0\rbrace = \partial \Omega \cap \lbrace \eta_i > 0\rbrace\). By construction, each \(\Omega_i\) is compactly contained in the domain of a \((1+\lambda)\)-biLipschitz chart, so Lemma \ref{lemma: change of variable for normal trace} can be combined with the first step of the proof to find functions \(f_i \in L^{\infty}(\partial \Omega_i, \haus^{n-1}_g)\) such that  
    \begin{align}
        \ip{\tr_g(X, \partial \Omega_i), \psi} 
         =
         \int_{\partial \Omega_i}  f_i \psi d\haus^{n-1}_g,
    \end{align}   
    for all \(\psi \in \CS^1_c(U)\). Moreover, each \(f_i\) satisfies the estimate 
    \begin{align}
        \norm{f_i}_{L^{\infty}(\partial \Omega_i, \haus^{n-1}_g)} \leq (1+\lambda)^{2n+2} \norm{X}_{L^{\infty}(T\Omega_i, g)}.
    \end{align}
    We claim that \([X, \nu_{\partial \Omega}]_g:= \sum_{i =1}^N \eta_i f_i\) satisfies \eqref{formula: representation of weak normal trace}. To see this, for any \(\psi \in \CS^1_c(U)\) define \(\overline{\psi} = \sum_{i =1}^N\eta_i \psi\) and observe that, since \(\overline{\psi}\) and \(\psi\) coincide on the open set \(\Omega\), we must have
    \begin{align}
        \ip{\tr_g(X, \partial \Omega), \psi} 
        &= 
        \ip{\tr_g(X, \partial \Omega), \overline{\psi}}.
    \end{align}
    Using the linearity of \(\tr_g(X, \partial\Omega)\), we can compute
    \begin{align}
        &\ip{\tr_g(X, \partial \Omega), \psi} 
        =
         \sum_{i = 1}^N \ip{\tr_g(X, \partial \Omega), \eta_i\psi} 
        =
        -\sum_{i = 1 }^N \left( \int_\Omega  d(\eta_i\psi)(X)d\mu_g +\int_{\Omega} \eta_i \psi d\div_g X\right)
        \\
        &=
        -\sum_{i = 1 }^N \left(\int_{\Omega_i}  d(\eta_i\psi)(X)d\mu_g +\int_{\Omega_i} \eta_i \psi d\div_g X \right)
        =
        \sum_{i = 1 }^N \ip{\tr_g(X, \partial \Omega_i), \eta_i\psi}
        =
        \sum_{i =1}^N \int_{\partial \Omega_i}   \eta_i \psi f_i d\haus^{n-1}_g.
    \end{align}
    Since \(\partial\Omega_i \cap \lbrace \eta_i > 0 \rbrace = \partial \Omega \cap \lbrace \eta_i > 0 \rbrace\), we can conclude 
    \begin{align}
        \ip{\tr_g(X, \partial \Omega), \psi} 
        =
        \sum_{i =1}^N \int_{\partial \Omega}  \psi \eta_i  f_i d\haus^{n-1}_g
        = 
        \int_{\partial \Omega}  [X, \nu_{\partial \Omega}]_g \psi d\haus^{n-1}_g.
    \end{align}
    From the construction of \([X, \nu_{\partial \Omega}]_g\), we also obtain the estimate 
    \begin{align}
        \norm{[X, \nu_{\partial \Omega}]_g}_{L^{\infty}(\partial \Omega, \haus^{n-1}_g)}
        &\leq 
        \max_{i =1,\dots,N} \norm{f_i}_{L^{\infty}(\partial \Omega_i, \haus^{n-1}_g)}
        \leq
        (1+\lambda)^{2n+2} \max_{i =1,\dots,N}  \norm{X}_{L^{\infty}(T\Omega_i, g)}
        \\
        &\leq 
        (1+\lambda)^{2n+2} \norm{X}_{L^{\infty}(T\Omega, g)}.
    \end{align}
    The procedure that we used to construct \([X, \nu_{\partial \Omega}]_g\) can be repeated for all \(\lambda >0\), always yielding the same function because of uniqueness, so \eqref{formula: L infinity estimate for the weak normal trace} follows from the above in the limit \(\lambda \to 0^+\).
    
    The locality of \([X, \nu_{\partial \Omega}]_g\) follows from the locality proven in the first step of the proof combined with a partition of unity argument analogous to the one we just employed.
    
    In fact, given two open sets \(\Omega_1, \Omega_2\subset \subset U\) with \(\CS^1\)-boundary, we can find two finite families of open sets \(\lbrace A_i\rbrace_{i= 1,\ldots, N}\) and \(\lbrace B_i \rbrace_{i= 1,\ldots, N}\) covering \(\overline{\Omega_1 \cup \Omega_2}\) such that \(B_i \subset \subset A_i \subset \subset U\) and each \(A_i\) supports a \((1+\lambda)\)-biLipschitz chart \(\varphi_i:A_i \to V_i\). Next, take a partition of unity \(\lbrace \eta_i \rbrace_{i =1, \ldots, N}\) for \(\overline{\Omega_1 \cup \Omega_2}\) subordinated to the covering \(\lbrace B_i \rbrace_{i= 1,\ldots, N}\) with \(\eta_i \in \CS^{\infty}_c(B_i)\). For each \(i =1, \dots, N\), let \(\Omega_{1,i}, \Omega_{2,i} \subset \subset A_i\) be open sets with \(\CS^1\)-boundary such that for \(j=1,2\) we have
    \[
    \Omega_j \cap  \lbrace \eta_i > 0 \rbrace \subset \Omega_{j,i} \subset \Omega_j \cap A_i.
    \]
    Note that from this condition we also get \(\partial \Omega_{j,i} \cap \lbrace \eta_i > 0 \rbrace = \partial \Omega_j \cap \lbrace \eta_i > 0 \rbrace\). We have already proven that for \(j=1,2\)
    \begin{align}
        [X, \nu_{\partial \Omega_j}]_g = \sum_{i =1}^N \eta_i[X, \nu_{\partial \Omega_{j,i}}]_g,
    \end{align}
    and we can use the locality obtained in the first step of the proof to see that if \(B \subset \partial \Omega_1 \cap \partial \Omega_2\) is a Borel set such that \(\nu_{\partial \Omega_1} = \nu_{\partial \Omega_2}\) on \(B\) then 
    \begin{align}
        [X, \nu_{\partial \Omega_{1,i}}]_g = [X, \nu_{\partial \Omega_{2,i}}]_g
        \quad \haus^{n-1}_g\text{-a.e. on }B\cap \lbrace \eta_i > 0\rbrace,
    \end{align}
    which allows us to conclude that 
    \begin{align}
        [X, \nu_{\partial \Omega_{1}}]_g = [X, \nu_{\partial \Omega_{2}}]_g
        \quad \haus^{n-1}_g\text{-a.e. on }B.
    \end{align}
\end{proof}

We observe that the definition of distributional normal trace only needs \(X \in \dm(\Omega,g)\) to be well posed, and under this hypothesis \eqref{formula: representation of weak normal trace} and \eqref{formula: L infinity estimate for the weak normal trace} are still valid. In fact, \(X \in \dm(\Omega,g)\) is sufficient to define \eqref{formula: weak normal trace} with \(U = M\), and if we exclude the locality statements, both the proof of Proposition \ref{proposition: existence of weak normal trace} and the proof of Proposition 3.2 in \cite{Ambrosio_Crippa_Maniglia_Traces_and_fine_properties} only use this assumption on \(X\). From this observation, we obtain the following extension result for divergence-measure fields.

\begin{corollary}
    \label{corollary: extension of DM fields}
    Let \(\Omega \subset \subset M\) be an open set with \(\CS^1\)-boundary. For all \(X \in \dm(\Omega,g)\), the extension vector field \(\tilde{X} \in L^{\infty}(TM,g)\) defined by 
    \begin{equation}
    \tilde X 
    =
    \left\lbrace 
        \begin{aligned}
           X \quad &\text{on }\Omega,\\
           0 \quad &\text{on } M \setminus \overline{\Omega},
        \end{aligned}
    \right.
    \end{equation}
    belongs to \(\dm(M,g)\).
\end{corollary}
\begin{proof}
    For any \(\psi \in \CS^1_c(M)\), we can use \eqref{formula: weak normal trace} to write
    \begin{align}
        \ip{\div_g  \tilde X , \psi} 
        =
        -\int_M d\psi ( \tilde X )d\mu_g 
        =
        -\int_\Omega d\psi(X)d\mu_g 
        = 
        \ip{\tr_g(X, \partial \Omega), \psi} + \int_\Omega \psi d\div_g X.
    \end{align}
    Then, it follows from \eqref{formula: representation of weak normal trace} and \eqref{formula: L infinity estimate for the weak normal trace} that for all \(\psi \in \CS^1_c(M)\) it holds
    \begin{align} 
        \abs{\ip{\div_g  \tilde X , \psi} }
        \leq 
         \norm{\psi}_\infty \left(\norm{X}_{L^{\infty}(T\Omega,g)} \haus^{n-1}_g(\partial \Omega) + \abs{\div_g X}(\Omega)\right),
    \end{align}
    and thus \(\tilde X \in \dm(M,g)\).
\end{proof}

We can now define the weak normal traces of a divergence-measure field on a hypersurface.

\begin{definition}
    \label{definition: weak normal trace on hypersurfaces}
    Let \(U \subset M\) be an open set, \(\Sigma \subset \subset U\) an embedded \(\CS^1\)-hypersurface that is orientable and \(\nu\) a continuous orientation for \(\Sigma\). The inner and outer weak normal traces of a vector field \(X \in \dml(U,g)\) on \((\Sigma, \nu)\) are the functions \([X, \nu]^+_g, [X, \nu]^-_g \in L^{\infty}(\Sigma, \haus^{n-1}_g)\) given by the following construction: let \(\lbrace \Omega^+_i\rbrace_{i \in \N}\) and \(\lbrace \Omega^-_i\rbrace_{i \in \N}\) be two families of open sets compactly contained in \(U\) and with \(\CS^1\)-boundary such that
    \begin{align}
        \Sigma \subset \left(\bigcup_{i \in \N} \partial \Omega^+_i\right)
        \cap \left(\bigcup_{i \in \N} \partial \Omega^-_i\right)
        \quad 
        \text{and}
        \quad 
        \nu_{\partial \Omega^{\pm}_i} = \pm \nu 
        \quad \haus^{n-1}_g\text{-a.e. on }\partial \Omega_i^{\pm} \cap \Sigma.
    \end{align}
    In the above \(\nu_{\partial \Omega_i ^\pm}\) is the inner normal form associated to \(\Omega^{\pm}_i\). Then, we define \([X, \nu]^+_g, [X, \nu]^-_g\) as the only functions in \(L^{\infty}(\Sigma, \haus^{n-1}_g)\) which satisfy
    \begin{align}
    \label{formula: weak normal traces on hypersurfaces}
        [X, \nu]^\pm_g = \pm [X, \nu_{\partial \Omega^\pm_i}]_g \quad \haus^{n-1}_g\text{-a.e. on }\partial \Omega_i^\pm \cap \Sigma. 
    \end{align}
\end{definition}

Using the notation of the previous definition, the locality statement of Proposition \ref{proposition: existence of weak normal trace} ensures 
\begin{align}
    [X, \nu_{\partial \Omega^\pm_i}]_g = [X, \nu_{\partial \Omega^\pm_j}]_g \quad \haus^{n-1}_g\text{-a.e. on }\partial \Omega_i^\pm \cap \partial \Omega^\pm_j \cap \Sigma, 
\end{align}
so the weak normal traces \([X, \nu]^\pm_g\) are well defined at \(\haus_g^{n-1}\)-a.e. point in \(\Sigma\). Moreover, this also shows that the weak normal traces do not depend on the particular families of open sets chosen for their construction. To check that \([X, \nu]^\pm_g\) actually belong to \(L^{\infty}(\Sigma, \haus^{n-1}_g)\), we can choose an open set \(W \subset \subset U\) with \(\Sigma \subset \subset W\) and \(\lbrace \Omega^+_i\rbrace_{i \in \N}\) and \(\lbrace \Omega^-_i\rbrace_{i \in \N}\) that are contained in \(W\), then obtain through \eqref{formula: L infinity estimate for the weak normal trace} that
\begin{align}
\label{formula: L infinity estimate for the weak normal trace on hypersurfaces}
   \norm{ [X, \nu]^\pm_g }_{ L^{\infty}(\Sigma, \haus^{n-1}_g)} \leq \norm{X}_{L^{\infty}(TW, g)}.
\end{align}
Moreover, it follows from their definition that the weak normal traces on an oriented hypersurface are local in the following sense: if \((\Sigma_1, \nu_1)\) and \((\Sigma_2, \nu_2)\) are two oriented hypersurfaces as in Definition \ref{definition: weak normal trace on hypersurfaces}, then the weak normal traces of a vector field \(X \in \dml(U,g)\) on \((\Sigma_1 \cap \Sigma_2, \nu_{1|\Sigma_1 \cap \Sigma_2})\) and on \((\Sigma_1 \cap \Sigma_2, \nu_{2|\Sigma_1 \cap \Sigma_2})\) satisfy
\begin{equation}
\label{formula: locality of traces on hypersurfaces}
    \left\lbrace
    \begin{aligned}
         [X, \nu_{1|\Sigma_1 \cap \Sigma_2}]_g ^{\pm} &= [X, \nu_{2|\Sigma_1 \cap \Sigma_2}]_g ^{\pm} \quad \haus^{n-1}_g\text{-a.e. on } \lbrace \nu_1 = \nu_2\rbrace, \\
         [X, \nu_{1|\Sigma_1 \cap \Sigma_2}]_g ^{\pm} &= - [X, \nu_{2|\Sigma_1 \cap \Sigma_2}]_g ^{\mp} \quad \haus^{n-1}_g\text{-a.e. on } \lbrace\nu_1 = -\nu_2\rbrace.
    \end{aligned}
    \right.
\end{equation}
In light of Remark \ref{remark: uniqueness of orientation for rectifiable sets}, the above describes the relation between the different weak normal traces at \(\haus^{n-1}_g\)-a.e. point in the intersection \(\Sigma_1\cap \Sigma_2\).\\

In the next proposition, which is a transposition to our setting of Proposition 3.4 of \cite{Ambrosio_Crippa_Maniglia_Traces_and_fine_properties}, we show that the Radon measure \(\div_g X\) associated to a vector field \(X \in \dml(U,g)\) is absolutely continuous with respect to \(\haus^{n-1}_g\) and that this regularity is optimal, as \(\div_g X\) might concentrate on a hypersurface. 

\begin{proposition}
    \label{proposition: structure of div measure}
    Let \(U\subset M\) be an open set and \(X \in \dml(U,g)\) a vector field. Then, it holds that \(\abs{\div_g X}\ll \haus^{n-1}_g\) and for all embedded and orientable \(\CS^1\)-hypersurfaces \(\Sigma\subset \subset U\) the restriction of \(\div_gX\) to \(\Sigma\) satisfies 
    \begin{align}
    \label{formula: decomposition of divergence across an hypersurface}
        \div_gX \resmes \Sigma = \left( [X, \nu]^+_g -[X, \nu]^-_g \right) \haus_g^{n-1} \resmes \Sigma,
    \end{align}
    where \(\nu\) is any continuous orientation for \(\Sigma\).
\end{proposition}
\begin{proof}
    Since \(\abs{\div_g X}\ll \haus^{n-1}_g\) is a local property, it can be proved by combining Lemma \ref{lemma: comparison of divergence measures for different metrics} and Lemma \ref{lemma: change of variable for distributional divergence}  with Lemma \ref{lemma: hausdorff measure comparison} and Proposition 3.4 \((i)\) of \cite{Ambrosio_Crippa_Maniglia_Traces_and_fine_properties}, which is the Euclidean version of this claim. To obtain \eqref{formula: decomposition of divergence across an hypersurface}, we can repeat the proof of Proposition 3.4 \((ii)\) in \cite{Ambrosio_Crippa_Maniglia_Traces_and_fine_properties}, which applies in our setting as well, without modifications.
\end{proof}

Lastly, we extend the definition of weak normal traces to countably rectifiable sets.

\begin{definition}
    \label{definition: weak normal trace on countably rectifiable sets}
    Let \(U \subset M\) be an open set, \(\Gamma \subset \subset U\) a countably rectifiable set and \(\nu\) an orientation for \(\Gamma\). The inner and outer weak normal traces of a vector field \(X \in \dml(U,g)\) on \((\Gamma, \nu)\) are the functions \([X, \nu]^+_g, [X, \nu]^-_g \in L^{\infty}(\Gamma, \haus^{n-1}_g)\) given by the following construction: let \(\lbrace \Gamma_i\rbrace_{i \in \N}\) be a family of disjoint Borel subsets of \(\Gamma\), each contained in an embedded and orientable \(\CS^1\)-hypersurface \(\Sigma_i \subset \subset U\) and satisfying 
    \begin{align}
        \haus^{n-1}_g\left(\Gamma \setminus \bigcup_{i \in \N} \Gamma_i\right) = 0.
    \end{align} 
    For each \(i \in \N\), let \(\nu_i\) be a continuous \(1\)-form that is an orientation for \(\Sigma_i\). Then, we define \([X, \nu]^+_g, [X, \nu]^-_g\) as the only functions in \(L^{\infty}(\Gamma, \haus^{n-1}_g)\) which satisfy
    \begin{equation}
        \label{formula: weak normal traces on rectifiable sets}
        [X, \nu]^\pm_g = 
        \left\lbrace
        \begin{aligned}
            &[X, \nu_i]^{\pm}_g \quad \haus^{n-1}_g\text{-a.e. on }\Gamma_i \cap \lbrace \nu = \nu_i\rbrace,\\
            -&[X, \nu_i]^{\mp}_g \quad \haus^{n-1}_g\text{-a.e. on }\Gamma_i \cap \lbrace \nu = -\nu_i\rbrace.
        \end{aligned}
        \right.
    \end{equation}
\end{definition}

In the notation of the previous definition, Remark \ref{remark: uniqueness of orientation for rectifiable sets} tells us that at \(\haus^{n-1}_g\)-a.e. point in \(\Gamma_i\) it holds either \(\nu = \nu_i\) or \(\nu = -\nu_i\), thus \eqref{formula: weak normal traces on rectifiable sets} prescribes uniquely the values of the weak normal traces at \(\haus^{n-1}_g\)-a.e. point in \(\Gamma\), from which it follows that they are well defined and unique. Using the locality property of weak normal traces on oriented hypersurfaces, we can deduce both that the weak normal traces on \((\Gamma, \nu)\) are independent of the particular family \(\lbrace \Gamma_i\rbrace_{i \in \N}\) used to define them, and that traces on countably rectifiable sets enjoy a locality property analogous to \eqref{formula: locality of traces on hypersurfaces}.

\begin{remark}
    \label{remark: extending weak normal trace on countably rectifiable sets}
    Using the locality property of the weak normal traces, we extend Definition \ref{definition: weak normal trace on countably rectifiable sets} to oriented countably rectifiable sets \((\Gamma, \nu)\) with \(\Gamma \subset U\). In fact, we can take an increasing exhaustion \(\lbrace W_k\rbrace_{k \in \N}\) of \(U\) in open sets \(W_k \subset \subset U\), then define the inner and outer weak normal traces of \(X \in \dml(U,g)\) on \((\Gamma, \nu)\) as the functions \([X, \nu]_g^+, [X, \nu]_g^- :\Gamma \to \R\) uniquely defined, up to \(\haus^{n-1}_g\)-a.e. equivalence on \(\Gamma\), by the conditions 
    \begin{align}
        [X,\nu]^{\pm}_g
        =
        [X, \nu_{\lvert \Gamma \cap W_k}]^{\pm}_g
        \quad \haus^{n-1}_g \text{-a.e. in \(\Gamma \cap W_k\) for all }k \in \N.
    \end{align}
    Here \([X, \nu_{\lvert \Gamma \cap W_k}]^{\pm}_g\) are the inner/outer weak normal traces of \(X\) on \((\Gamma \cap W_k, \nu_{\lvert \Gamma \cap W_k})\). The locality and uniqueness of \([X, \nu_{\lvert \Gamma \cap W_k}]^{\pm}_g\) ensure that \([X, \nu]^\pm_g\) are well defined and unique, they do not depend on the chosen exhaustion, and they satisfy a locality property analogous to \eqref{formula: locality of traces on hypersurfaces}.
\end{remark}

To close this subsection, we observe that, in view of Definition \ref{definition: weak normal trace on countably rectifiable sets}, both the bound \eqref{formula: L infinity estimate for the weak normal trace on hypersurfaces} and the divergence-measure decomposition \eqref{formula: decomposition of divergence across an hypersurface} extend to weak normal traces on countably rectifiable sets. We record this fact below for future reference.

\begin{corollary}
    \label{corollary: decomposition of divergence across rectifiable set}
    Let \(U\subset M\) be an open set, \(\Gamma \subset U\) a countably rectifiable set and \(\nu\) an orientation for \(\Gamma\). For all vector fields \(X \in \dml(U,g)\), the restriction of \(\div_g X\) to \(\Gamma\) satisfies 
    \begin{align}
    \label{formula: decomposition of divergence across rectifiable set}
        \div_gX \resmes \Gamma= \left( [X, \nu]^+_g -[X, \nu]^-_g \right) \haus_g^{n-1} \resmes \Gamma.
    \end{align}
    Moreover, for any pair of open sets \(V \subset \subset W \subset \subset U\) we have the estimate
    \begin{align}
    \label{formula: L infinity estimate for the weak normal trace on rectifiable sets}
    \norm{ [X, \nu]^\pm_g }_{ L^{\infty}(\Gamma \cap V, \haus^{n-1}_g)} \leq \norm{X}_{L^{\infty}(TW, g)}.
\end{align}
\end{corollary}

\subsection{The distributional differential}

 On a continuous Riemannian manifold \((M,g)\), the set of test vector fields \(\T(U ,g) := \dm^{\infty}(U, g) \cap \Gamma^0_c(TU)\) should replace \(\Gamma_c^{\infty}(TU)\) as the class on which we define first order distributional operators on vector fields. This is motivated by the fact that \(\T(U,g)\) is dense in \(\Gamma^0_c(TU)\), in the sense of Corollary \ref{corollary: existence of many DM fields}, and that vector fields \(X \in \T(U,g)\), unlike those in \(\Gamma_c^{\infty}(TU)\), have a nice integration-by-parts formula:
 \begin{align}
     \int_U d\psi (X) d\mu_g = -\int_U \psi \div_g X d\mu_g \quad \text{for all }\psi \in \CS^1_c(U).
 \end{align}
 In this work, we use test vector fields to define the distributional differential and the total variation measure of a function as one would do in Euclidean space.
 
\begin{definition}
    \label{definition: distributional differential}
    Let \(U \subset M\) be an open set. The distributional differential of a function \(u \in L^1_{\loc}(U)\) is the linear operator \(D^{g}u:\T(U,g) \to \R\) defined for any \(X \in\T(U,g)\) by
    \begin{align}
        \ip{D^{g}u, X} = - \int_U u \div_g X d\mu_g.  
    \end{align}
    The total variation measure of \(u\) in \(U\) is the function \(\abs{D^gu}\) defined on open sets \(W \subset \subset U\) by
    \begin{align}
    \label{formula: definition of total variation}
        \abs{D^gu}(W) = \sup \left\lbrace \abs{\ip{D^gu, X}} \, \lvert \, X \in \T(U,g) \cap \Gamma^0_c(TW) \text{ with }\norm{X}_{L^{\infty}(TW, g)}\leq 1 \right\rbrace.
    \end{align}
    Through Theorem 1.53 of \cite{ambrosiofuscopallara_BVfunctions_2000}, one can check that \(\abs{D^gu}\) extends to a Borel measure on \(U\).
\end{definition} 

 The distributional differential plays a pivotal role in our approach to functions of bounded variation on continuous Riemannian manifolds, which is developed in the next section. One could also use the distributional differential to define first order Sobolev spaces in this setting, but that is beyond the scope of our work.\\
 
 In this subsection we prove properties of the distributional differential and the total variation measure that we will need in the following, starting with the analogues of Lemmas \ref{lemma: comparison of divergence measures for different metrics} and \ref{lemma: change of variable for distributional divergence} for the distributional differential.

\begin{lemma}
\label{lemma: comparison of distributional differential for different metrics}
    Let \(U\subset M\) be an open set and \(h\) another continuous Riemannian metric on \(U\). Put \(\theta = d\mu_g/ d\mu_h\), for all \(u \in L_{\loc}^{1}(U)\) and \(X \in \T(U,g)\) we have 
    \begin{align}
        \label{equation: comparison of distributional differential for different metrics}
        \ip{D^{g}u, X} = \ip{D^{h}u, \theta X}.
    \end{align}
\end{lemma}
\begin{proof}
    For \(X \in \T(U, g)\), by Lemma \ref{lemma: comparison of divergence measures for different metrics} we have \(\theta X \in \T(U, h)\), so \(\ip{D^h u, \theta X}\) is well defined. The statement then follows from applying \eqref{equation: comparison of divergence measures for different metrics} to 
    \begin{align}
        \ip{D^{g} u, X} = -\int_U  u \div_{g} X d\mu_g = -\int_U u \div_{h }(\theta X) d\mu_h = \ip{D^{h}u, \theta X}.
    \end{align}
\end{proof}

\begin{lemma}
    \label{lemma: change of variable for the distributional differential}
    Let \(U \subset M\) be an open set, \(W\subset N\) an open subset of another manifold \(N\) and \(\varphi:U\to W\) a diffeomorphism. For all \(u \in L^1_{\loc}(U)\) and \(X \in \T(U,g)\) we have
    \begin{align}
    \label{formula: change of variable for distributional differential 1}
        \ip{D^{g}u, X} = \ip{D^{\varphi_*g} (u \circ \varphi^{-1}), \varphi_*X}.
    \end{align}
\end{lemma}
\begin{proof}
    From Lemma \ref{lemma: change of variable for distributional divergence}, we know that \(X \in \T(U, g)\) if and only if \(\varphi_*X\in \T(W, \varphi_*g) \), so \(\ip{D^{\varphi_*g}( u \circ \varphi^{-1}), \varphi_*X}\) is well defined. Then, we can use \eqref{formula: change of variable for distributional divergence} to obtain
    \begin{align}
        \ip{D^{g}u, X} 
        =
        -\int_U u \div_{g} X d\mu_g
        =
        -\int_W (u \circ \varphi^{-1}) \div_{\varphi_*g}( \varphi_*X)   d(\mu_{\varphi_*g})
        =
         \ip{D^{\varphi_*g} (u \circ \varphi^{-1}), \varphi_*X}.
    \end{align}
\end{proof}

The distributional differential of a locally Lipschitz function coincides with the action by integration of its differential, whose existence is guaranteed by Theorem \ref{theorem: Rademacher's Theorem}.

\begin{proposition}
    \label{proposition: distributional differential of Lipschitz functions}
    Let \(U \subset M\) be an open set and \(f\in  \Lip_{\loc}(U)\). For all \(X \in \T(U, g)\) we have
    \begin{align}
    \label{formula: distributional differential of Lipschitz functions}
        \ip{D^gf, X} = \int_U df(X) d\mu_g.
    \end{align}
\end{proposition}
\begin{proof}
    Fix \(X \in \T(U, g)\) and choose an open set \(W \subset \subset U\)  which contains the support of \(X\). If \(f \in \CS^1_c(U)\), the definitions of distributional differential and distributional divergence give us  
    \begin{align}
        \ip{D^g f, X} 
        =
        -\int _U f \div_g X d\mu_g 
        =
        - \ip{\div_{g}X, f} 
        = 
        \int_U df(X) d\mu_g.
    \end{align}
    If \(f\in \Lip_{\loc}(U)\), we can apply Lemma \ref{lemma: approximation for Lip functions} to find a sequence of functions \(f_k \in \CS^{\infty}(U)\) such that \(f_k \to f\) uniformly on \(W\), \(df_k \to df\) pointwise a.e. on \(W\) and \(\abs{df_k} \leq C\) on \(W\) for all \(k\in\N\). Up to multiplying by a smooth cutoff function we can suppose that \(f_k \in \CS^{\infty}_c(U)\), and then for all \(k \in \N\) it holds that
    \begin{align}
         -\int _W f_k \div_g X d\mu_g 
         = 
        \int_W df_k(X)d\mu_g.
    \end{align}
    On the left hand side, the local uniform convergence of \(f_k\) to \(f\) ensures that 
    \begin{align}
        \int _W f_k \div_g X d\mu_g  \to \int _W f \div_g X d\mu_g, 
    \end{align}
    and we can apply the dominated convergence theorem on the right hand side to get
    \begin{align}
        \int_W df_k(X) d\mu_g \to \int_W df(X)d\mu_g,
    \end{align}
    so we can conclude that
    \begin{align}
        \ip{D^gf, X}
        =
        -\int_W f \div_g X d\mu_g 
        = 
        \int_W df(X) d\mu_g.
    \end{align}
\end{proof}

Next, we give a Leibniz-type rule for the product of Lipschitz functions and test vector fields.

\begin{corollary}
    \label{corollary: Leibniz for Lip + test fields}
    Let \(U \subset M\) be an open set, \(f \in \Lip_{\loc}(U)\) and \(X \in \T(U, g)\). Then, the product \(fX\) belongs to \(\T(U, g)\) and we have the identity 
    \begin{align}
    \label{formula: Leibniz for Lip + test fields}
        \div_{g}(fX) = f \div_{g} X + df(X).
    \end{align}
\end{corollary}
\begin{proof}
    Clearly \(fX \in \Gamma_c^0(TU)\), so we only need to check that \(fX \in \dm^{\infty}(U, g)\). By definition, for any \(\psi \in \CS^{1}_c(U)\) we have
    \begin{align}
        \ip{\div_{g}(fX), \psi} 
        =
        -\int_U d\psi (fX) d\mu_g.
    \end{align}
    Through the pointwise Leibniz rule for the differential we can see that
    \begin{align}
        \int_U d\psi (fX) d\mu_g
        = 
        \int_U d(f\psi) (X) d\mu_g - \int_U \psi df(X) d\mu_g,
    \end{align}
    so we can apply Proposition \ref{proposition: distributional differential of Lipschitz functions} to the Lipschitz function \(f\psi\) to show
    \begin{align}
        \int_U d(f\psi)(X) d\mu_g = \ip{D^g(f\psi), X} = -\int_U f\psi \div_gX d\mu_g.
    \end{align}
    After combining the two identities above, we obtain \eqref{formula: Leibniz for Lip + test fields}:
    \begin{align}
        \ip{\div_{g}(fX), \psi} = \int_U \left(f \div_{g}X  +  df(X)\right) \psi d\mu_g. 
    \end{align}
    The regularity of \(f\) and \(X\) ensures that \(f \div_{g}X  +  df(X) \in L^{\infty}(U)\), therefore \(fX \in \T(U, g)\).
\end{proof}

Lastly, we list some basic properties of the total variation measure.

\begin{lemma}
    \label{lemma: basic properties of total variation}
    Let \(U \subset M\) be an open set and \(u \in L^1_{\loc}(U)\) a function.
    \begin{enumerate}
        \item Let \(v \in L^1_{\loc}(U)\), if \(v = u\) \(\mu_g\)-a.e. in an open set \(W \subset U\), then \(\abs{D^g u}\resmes W = \abs{D^g v} \resmes W\).
        
        \item Let \(u_k\) be a sequence of functions in \(L^1_{\loc}(U)\) which converges to \(u\) in \(L^1_{\loc}(U)\), then for all open sets \(W \subset U\) it holds \(\abs{D^gu}(W) \leq \liminf_{k \to \infty} \abs{D^gu_k}(W)\).

        \item Let \(v \in L^1_{\loc}(U)\) and \(t \in \R\), then for any \(W \subset \subset U\) it holds
        \begin{align}
            \abs{D^g(u+v)}(W) \leq \abs{D^g u}(W) +\abs{D^gv}(W)
            \quad \text{and} \quad
            \abs{D^g tu}(W) = \abs{t}\abs{D^gu}(W).
        \end{align}
        \item \(\abs{D^gu} = 0\) in \(U\) if and only if \(u\) is locally constant in \(U\).
    \end{enumerate}
\end{lemma}
\begin{proof}
    Items \((a)\), \((b)\) and \((c)\) follow immediately from the definition of total variation measure, while item \((d)\) can be deduced from its Euclidean version through Lemmas \ref{lemma: comparison of distributional differential for different metrics} and \ref{lemma: change of variable for the distributional differential}.
\end{proof}

%% file: BVbasic.tex
\section{Functions of bounded variation} \label{section: BV FUNCTIONS}

\begin{definition}
    \label{definition: BV functions via differential}
    Let \(U \subset M\) be an open set, we say that a function \(u \in L^1_{\loc}(U)\) has locally bounded variation in \(U\) if \(\abs{D^g u}\) is a Radon measure on \(U\). Moreover, if \(u \in L^1(U)\) and \(\abs{D^g u}\) is a finite Radon measure on \(U\) we say that \(u\) has bounded variation in \(U\). We denote by \(\BV(U,g)\) (resp. \(\BV_{\loc}(U,g)\)) the space of functions of (locally) bounded variation on \(U\).
\end{definition}
 
By combining Remark \ref{remark: total variation of functional} and Lemma \ref{lemma: extension lemma for linear operators}, we can see that \(\abs{D^gu}\) is a Radon measure on \(U\) if and only if \(D^g u\) extends to a continuous linear functional on \(\Gamma_c^0(TU)\). Then, we can use Theorem \ref{theorem: vector riesz theorem} to find a canonical representation for \(D^gu\) when \(u\) has locally bounded variation. 

\begin{proposition}
    \label{proposition: representation for Du}
    Let \(U \subset M\) be an open set and \(u \in \BV_{\loc}(U,g)\). There exists a Borel \(1\)-form \(\nu^g_u:U \to T^*M\) with \(\abs{\nu^g_u}_g = 1\) at \(\abs{D^gu}\)-a.e. point in \(U\), unique up to a set of \(\abs{D^gu}\)-measure zero, such that for all \(X \in \Gamma_c^0(TU)\) it holds
    \begin{align}
        \label{formula: representation for Du}
        \ip{D^gu, X} = \int_U \nu^g_u(X) d\abs{D^gu}.
    \end{align}
\end{proposition}

Next, we gather some basic, yet always useful, facts about BV functions. Among them, the “change of variables” identities \eqref{formula: comparison for total variation measures} and \eqref{formula: change of variables for total variation measures} are of particular importance because they allow us to carry over results proved for functions of bounded variation in Euclidean space or for smooth metrics to our framework.

\begin{lemma}
\label{lemma: basic properties of BV functions}
    Let \(U \subset M\) be an open set. 
    \begin{enumerate}
        
        \item If \(f \in \Lip_{\loc}(U)\), then \(f \in \BV_{\loc}(U,g)\) and 
        \[
        \label{formula: total variation of Lip function}
            \abs{D^gf} = \abs{df}_gd\mu_g, \quad \quad \nu^g_f = \frac{df}{\abs{df}_g}.
        \]

        \item If \(f \in \Lip_{\loc}(U)\) and \(u \in \BV_{\loc}(U,g)\), then the product \(fu\) belongs to \(\BV_{\loc}(U,g)\) and its distributional differential satisfies
        \begin{align}
        \label{formula: distributional differential of Lip times BV}
            D^g(fu) = f D^gu + u df \mu_g.
        \end{align}

        \item Let \(h\) be another continuous Riemannian metric on \(U\). Then, a function \(u \in L^1_{\loc}(U)\) belongs to \(\BV_{\loc}(U,g)\) if and only if it belongs to \(\BV_{\loc}(U,h)\). If that is the case, put \(\theta = d\mu_g / d \mu_h\), for all \(X \in \Gamma^0_c(TU)\) it holds
        \begin{align}
        \label{formula: change of variable for distributional differential 2}
        \ip{D^g u, X} = \ip{D^h u, \theta X},
        \end{align}
        and we have the identities
        \begin{align}
        \label{formula: comparison for total variation measures}
            \abs{D^gu} = \theta \abs{\nu_u^h}_g \abs{D^hu}, \quad \quad \nu^g_u = \frac{\nu^h_u}{\abs{\nu^h_u}_g} \quad \abs{D^gu}\text{-a.e. in }U.
        \end{align}
        \item Let \(W \subset N\) be an open subset of another manifold \(N\) and \(\varphi:U\to W\) a diffeomorphism. Then, a function \(u \in L^1_{\loc}(U)\) belongs to \(\BV_{\loc}(U,g)\) if and only if \(u \circ \varphi^{-1}\) belongs to \(\BV_{\loc}(W,\varphi_*g)\). If that is the case, for all \(X \in \Gamma^0_c(TU)\) it holds
        \begin{align}
        \label{formula: real change of variable for distributional differential}
            \ip{D^g u, X} = \ip{D^{\varphi_*g}( u \circ \varphi^{-1}), \varphi_*X},
        \end{align}
        and we have the identities
        \begin{align}
        \label{formula: change of variables for total variation measures}
          \varphi_*\abs{D^gu} = \abs{D^{\varphi_*g}(u \circ \varphi^{-1})},
          \quad 
          \nu_u^g \circ d\varphi^{-1}= \nu_{u \circ \varphi^{-1}}^{\varphi_*g} \quad \text{\(\abs{D^{\varphi_*g}(u \circ \varphi^{-1})}\)-a.e. in }W.
      \end{align}
    \end{enumerate}
\end{lemma}

\begin{proof}
    Item \((a)\) follows immediately from combining Theorem \ref{theorem: Rademacher's Theorem}, the uniqueness part of Theorem \ref{theorem: vector riesz theorem} and Proposition \ref{proposition: distributional differential of Lipschitz functions}. To prove \((b)\), we can take \(f \in \Lip_{\loc}(U)\) and \(u \in \BV_{\loc}(U,g)\), then evaluate \(D^g(fu)\) at any \(X \in \T(U,g)\) using the Leibniz rule \eqref{formula: Leibniz for Lip + test fields}:
    \begin{align}
        \ip{D^g(fu), X} 
        =
        -\int_U fu\div_{g} X d\mu_g 
        = 
        -\int_U u \left(\div_{g}(fX) - df(X)\right) d\mu_g.
    \end{align}
    Since \(fX \in \T(U,g)\), we can use that \(u \in \BV_{\loc}(U,g)\) to write
    \begin{align}
        -\int_U u \div_{g}(fX)d\mu_g 
        =
        \ip{D^gu, fX} 
        =
        \int_U \nu^g_u(X) f d\abs{D^gu}
        = 
        \ip{fD^gu, X},
    \end{align}
    and obtain the equality \(D^g(fu) = fD^gu + udf\mu_g\) of linear operators on \(\T(U,g)\). Since both \(f D^gu\) and \(u df\mu_g\) extend continuously to \(\Gamma_c^0(TU)\), then \(D^g(fu)\) does as well and \(fu \in \BV_{\loc}(U,g)\).\\
            
    Regarding \((c)\), we can use Lemma \ref{lemma: comparison of divergence measures for different metrics} and Lemma \ref{lemma: comparison of distributional differential for different metrics} to compare the distributional differentials of a function \(u \in L_{\loc}^1(U)\) associated to the two different metrics: for any \(X \in \T(U,g)\) we have \(\theta X \in \T(U, h)\) and
    \begin{align}
        \ip{D^gu, X} 
        =
        \ip{D^hu, \theta X}.
    \end{align}
    Suppose now that \(u \in \BV_{\loc}(U, h)\), then let \(W \subset \subset U\) be an open set and \(\lambda > 0\) be a constant for which \(g\) and \(h\) are \(\lambda\)-close on \(W\). For all \(X \in \T(U,g) \cap \Gamma^0_0(TW)\) we can estimate
    \begin{align}
        \abs{\ip{D^g u, X}} 
        = 
        \abs{\ip{D^h u, \theta X}} 
        \leq 
        \abs{D^hu}(W)\norm{\theta X}_{L^{\infty}(TU,h)}
        \leq
        (1+\lambda)^{n+1} \abs{D^hu}(W)\norm{X}_{L^{\infty}(TU, g)},
    \end{align}
    and this implies \(u \in \BV(W, g)\), and, from the generality of \(W\), also \(u \in \BV_{\loc}(U,g)\). Exchanging the roles of \(g\) and \(h\), we get the opposite inclusion as well.\\
    If \(u \in \BV_{\loc}(U)\), \eqref{formula: change of variable for distributional differential 2} follows from \eqref{equation: comparison of distributional differential for different metrics} thanks to the continuity of both \(D^gu\) and \(D^hu\). Then, \eqref{formula: comparison for total variation measures} follows from \eqref{formula: change of variable for distributional differential 2} and the uniqueness part of Theorem \ref{theorem: vector riesz theorem}.\\

    Lastly, we prove \((d)\). Put \(v = u \circ \varphi^{-1}\), we can combine Lemma \ref{lemma: change of variable for distributional divergence} and Lemma \ref{lemma: change of variable for the distributional differential} to show that if \(X \in \T(U,g)\), then \(\varphi_*X \in \T(W, \varphi_*g)\) and we have
    \begin{align}
        \ip{D^g u, X} = \ip{D^{\varphi_*g} v, \varphi_*X}.
    \end{align}
    Suppose now that \(v \in \BV_{\loc}(W, \varphi_*g)\) and let \(V \subset \subset U\) be an open set. For all vector fields \(X \in \T(U,g) \cap \Gamma^0_0(TV)\) we can estimate
    \begin{align}
        \abs{ \ip{D^gu, X}}
        = 
        \abs{\ip{D^{\varphi_*g}v, \varphi_*X}}
        \leq 
        \abs{D^{\varphi_*g}v}(\varphi(V)) \norm{\varphi_* X}_{L^{\infty}(TW, \varphi_*g)}
        = 
        \abs{D^{\varphi_*g}v}(\varphi(V)) \norm{X}_{L^{\infty}(TU, g)},
    \end{align}
    which implies that \(u \in \BV(V, g)\), and, from the generality of \(V\), also \(u \in \BV_{\loc}(U,g)\). Exchanging the roles of \(U\) and \(W\), we get the opposite inclusion as well.\\
    If \(u \in \BV_{\loc}(U)\), then \eqref{formula: real change of variable for distributional differential} follows from \eqref{formula: change of variable for distributional differential 1} thanks to the continuity of \(D^gu\) and \(D^{\varphi_*g} v\).
    Since for any vector field \(Y \in \Gamma^0_c(TW)\) there exists a vector field \(X \in \Gamma_c^0(TU)\) such that \(Y = \varphi_*X\), we can use \eqref{formula: real change of variable for distributional differential} to compute
    \begin{align}
        &\int_W (\nu_v^{\varphi_*g})(Y) d\abs{D^{\varphi_*g}v}
        = 
        \ip{D^{\varphi_*g}v, Y}
        =
        \ip{D^{g}u, X}
        =
        \int_U (\nu^g_u)(X)d\abs{D^gu} 
        \\
        =&
        \int_U \left(\nu^g_u \circ d\varphi^{-1}\right) (d\varphi(X))d\abs{D^gu} 
        =
        \int_U \left(\nu^g_u\circ d\varphi^{-1}\right) (Y\circ \varphi)d\abs{D^gu}
        \\
        =&
        \int_W \left(\nu^g_u\circ d\varphi^{-1}\right) (Y)d\varphi_*\abs{D^gu}.
    \end{align}
    Then \eqref{formula: change of variables for total variation measures} follows from the uniqueness part of Theorem \ref{theorem: vector riesz theorem}. 
    \end{proof}

\begin{remark}
\label{remark: independence of BV loc}
    It follows from Lemma \ref{lemma: basic properties of BV functions} \((c)\) that the set \(\BV_{\loc}(U,g)\) does not depend on the chosen Riemannian metric \(g\), so going forward we will always write \(\BV_{\loc}(U)\), even when we consider more than one metric. Moreover, from the proof of Lemma \ref{lemma: basic properties of BV functions} it also follows that if \(g\) is \(\lambda\)-close on \(U\) to a continuous Riemannian metric \(h\), then \(\BV(U,g) = \BV(U,h)\).
\end{remark}

There are two natural notions of convergence associated to BV functions: weak convergence and strict convergence. We present both, then establish compactness and approximation results.

\begin{definition}
    \label{definition: weak and strict convergence in BV}
    Let \(U \subset M\) be an open set and \( u_k\) a sequence of functions in \(\BV(U,g)\). 
    \begin{enumerate}
         \item  We say that \(u_k\) converges weakly to a function \(u \in \BV(U,g)\) if \(u_k \to u\) in \(L^1(U,g)\) and \(D^gu_k \to D^gu\) in duality with \(\Gamma_c^0(TU)\). 
        \item  We say that \(u_k\) converges strictly to a function \(u \in \BV(U,g)\) if it converges weakly to \(u\) and \(\abs{D^gu_k}(U) \to \abs{D^gu}(U)\).
    \end{enumerate}
\end{definition}

The following are some key properties associated to these notions of convergence. 

\begin{lemma}
    \label{lemma: properties of weak and strict convergence}
    Let \(U \subset M\) be an open set and \(u_k\) a sequence of functions in \(\BV(U,g)\).
    \begin{enumerate}
        \item If \(u_k\) converges in \(L^1(U)\) to a function \(u \in L^1(U)\) and \(\sup_{k \in \N}\abs{D^gu_k}(U)<+\infty\), then \(u \in \BV(U,g)\) and \(u_k \to u\) weakly in \(\BV(U,g)\). 
        \item If \(u_k\) converges strictly to \(u \in \BV(U,g)\), then \(\abs{D^gu_k} \to \abs{D^gu}\) in duality with \(\CS^0_c(U)\).
        \item Let \(h\) be another continuous Riemannian metric on \(U\) that is \(\lambda\)-close to \(g\) on \(U\) for some \(\lambda >0\) and \(u \in L^1(U)\) an integrable function. The sequence \(u_k\) converges weakly to \(u\) in \(\BV(U,g)\) if and only if it converges weakly to \(u\) in \(\BV(U,h)\). 
    \end{enumerate}
\end{lemma}

\begin{proof}
    We start with item \((a)\). Since \(u_k \in \BV(U,g)\) for all \(k \in \N\), the \(D^gu_k\) are continuous linear functionals on \(\Gamma^0_c(TU)\) and we can apply the version of Proposition \ref{proposition: compactness for continuous linear functionals} for functionals on \(\Gamma^0_c(TU)\) to find a subsequence \(u_{k_l}\) and a continuous linear functional \(T:\Gamma^0_c(TU) \to \R\) such that for all \(X \in \Gamma_c^0(TU)\)
    \begin{align}
        \ip{D^g u_{k_l}, X} \to T(X).
    \end{align}
    To show \(T = D^gu\), we can use the \(L^1\)-convergence of \(u_k\) to \(u\) to get that for all \(X \in \T(U,g)\)
    \begin{align}
        \ip{D^gu_k, X} = - \int_U u_k \div_g X d\mu_g \to -\int_U u\div_g X d\mu_g = \ip{D^gu, X}.
    \end{align}
    Then, \(D^gu\) coincides with \(T\) on \(\T(U,g)\) and Lemma \ref{lemma: extension lemma for linear operators} tells us that \(T\) is the only continuous extension of \(D^gu\) to \(\Gamma^0_c(TU)\). Moreover, by Proposition \ref{proposition: compactness for continuous linear functionals} we also obtain that
    \begin{align}
        \abs{D^gu}(U)
        \leq 
        \liminf_{l \to \infty} \abs{D^g u_{k_l}}(U)
        \leq 
        \sup_{k \in \N} \abs{D^g u_k}(U) < +\infty, 
    \end{align}
    from which it follows that \(\abs{D^gu}\) is a finite Radon measure on \(U\), and thus \(u \in \BV(U,g)\). Lastly, the full sequence \(D^gu_k\) converges to \(D^gu\) because for any subsequence \(D^gu_{k_m}\) we can repeat the above steps and find a subsubsequence converging to \(D^gu\), so we can conclude that the full sequence \(u_k\) converges weakly to \(u\) in \(\BV(U,g)\).\\

    Item \((b)\) follows from Proposition 1.80 in \cite{ambrosiofuscopallara_BVfunctions_2000}, which we can use due to Lemma \ref{lemma: basic properties of total variation} \((b)\).\\
    To prove \((c)\), observe that, since \(g\) and \(h\) are \(\lambda\)-close on \(U\), both densities \(\theta = d\mu_g/d\mu_h\) and \(\theta^{-1} = d\mu_h/d\mu_g\) are bounded on \(U\), so \(u_k\) converges to \(u\) in \(L^1(U, g)\) if and only if it converges to \(u\) in \(L^1(U,h)\). Additionally,
    for any \(X \in \Gamma_c^0(TU)\) both \(\theta X\) and \(\theta^{-1}X\) belong to \(\Gamma^0_c(TU)\), so we can use the identity \eqref{formula: change of variable for distributional differential 2} to find that for all \(X \in \Gamma_c^0(TU)\) it holds
    \begin{align}
        \ip{D^g u_k, X} = \ip{D^hu_k, \theta X}, \quad \quad \ip{D^h u_k, X} = \ip{D^g u_k, \theta^{-1} X},
    \end{align}
    which allows us to conclude that if the sequence \(D^gu_k\) converges to \(D^gu\) in duality with \(\Gamma^0_c(TU)\) then the sequence \(D^hu_k\) does as well, and vice versa.
\end{proof}

It is well known that the main advantage of using BV functions, instead of \((1,1)\)-Sobolev functions, is the availability of a compactness theorem. Here we give a version for our setting.

\begin{theorem}
    \label{Theorem: compactness for BV functions}
    Let \(U \subset M\) be an open set and \(u_k\) a sequence of functions in \(\BV_{\loc}(U)\) satisfying
    \begin{align}
        \sup_k \left\lbrace\norm{u_k}_{L^1(W,g)} + \abs{D^gu_k}(W)\right\rbrace <+\infty 
        \quad 
        \text{for all open sets \(W \subset \subset U\)}.
    \end{align}
    Then, there exists a subsequence \(u_{k_l}\) and a function \(u \in \BV_{\loc}(U)\) such that \(u_{k_l}\) converges to \(u\) weakly in \(\BV(W,g)\) for all \(W \subset \subset U\). 
\end{theorem}

\begin{proof}    
    By comparing \(g\) with a smooth metric, we can deduce the theorem from its counterpart for smooth metrics, proven in Corollary 3.14 of \cite{BV_in_manifold_koltai}. Let \(\tilde{g}\) be a smooth metric on \(U\) and fix an open set \(W \subset \subset U\) and a constant \(\lambda > 0\) for which \(g\) and \(\tilde{g}\) are \(\lambda\)-close on \(W\). We can use \eqref{formula: hausdorff measure comparison} to obtain the uniform estimate
    \begin{align}
       \sup_{k \in \N}\int_W \abs{u_k} d\mu_{\tilde{g}}
       \leq
        (1+\lambda)^{n} \sup_{k \in \N} \int_W \abs{u_k} d\mu_g    
       < +\infty.
    \end{align}
    Put \(\theta = d\mu_{\tilde{g}}/d\mu_{g}\), we can use \eqref{formula: change of variable for distributional differential 2} and \eqref{formula: hausdorff measure comparison} to estimate for all \(X \in \Gamma^0_c(TW)\)
    \begin{align}
        \abs{\ip{D^{\tilde{g}} u_k, X}} 
        =
        \abs{\ip{D^g u_k, \theta X}}
        \leq 
        \norm{\theta X}_{L^\infty(TW , g)}\abs{D^g u_k}(W) 
        \leq 
        (1 + \lambda)^{n+1}\norm{X}_{L^\infty(TW ,\tilde{g})} \abs{D^gu_k}(W), 
    \end{align}
    which implies the uniform estimate  
    \begin{align}
        \sup_{k \in \N} \abs{D^{\tilde{g}}u_k}(W)
        \leq 
       (1 + \lambda)^{n+1} \sup_{k \in \N}  \abs{D^gu_k}(W)
        < +\infty.
    \end{align}
    From the generality of \(W\), we have obtained that for all \(W \subset \subset U\) it holds
    \begin{align}
        \sup_k \left\lbrace\norm{u_k}_{L^1(W,\tilde{g})} + \abs{D^{\tilde{g}}u_k}(W)\right\rbrace < +\infty.
    \end{align}
    Then, we can apply Corollary 3.14 of \cite{BV_in_manifold_koltai} to find a function \(u \in L^1_{\loc}(U)\) and a subsequence \(u_{k_l}\) which converges weakly to \(u\) in \(\BV(W, \tilde{g})\) for all \(W \subset \subset U\), and thus also in \(\BV(W, g)\) by Lemma \ref{lemma: properties of weak and strict convergence} \((c)\), which concludes the proof.
\end{proof}

Exploiting the continuity of the metric, we show that every function of bounded variation can be approximated by smooth functions in strict convergence even in our setting.

\begin{proposition}
    \label{proposition: smooth approximation of BV functions}
    Let \(U \subset M\) be an open set. For any function \(u \in \BV(U,g)\) there exists a sequence of smooth functions \(\psi_k \in \CS^{\infty}(U)\) such that \(\psi_k \to u\) strictly in \(\BV(U,g)\).
\end{proposition}
\begin{proof}
    First, we prove the statement when \(U \subset \R^n\) and \(g\) is a continuous Riemannian metric on \(U\) that is \(\lambda\)-close to the Euclidean metric, for some \(\lambda > 0\).
    As seen in Remark \ref{remark: independence of BV loc}, it follows from the closeness of \(g\) and \(\delta\) that \(u \in \BV(U, \delta)\), so we can apply Theorem 3.9 in \cite{ambrosiofuscopallara_BVfunctions_2000} to find a sequence of functions \(\psi_k \in \CS^{\infty}(U)\) which converge strictly to \(u\) in \(\BV(U, \delta)\). Put \(\theta = d\mu_g/d\mu_\delta\), we define \(\phi: U \times S^{n-1} \to \R\) by assigning
    \begin{align}
        \phi(x, \nu) = \theta(x) \abs{\nu}_{g(x)}.
    \end{align}
    The function \(\phi\) is continuous, so we can apply Reshetnyak's continuity theorem, as stated in Theorem 2.39 of \cite{ambrosiofuscopallara_BVfunctions_2000}, and \eqref{formula: comparison for total variation measures} to show that 
    \begin{align}
        \int_U d\abs{D^g\psi_k}
        =
        \int_U \phi(x,\nu_{\psi_k}^\delta(x)) d\abs{D^{\delta} \psi_k} 
        \to  
        \int_U \phi(x, \nu_u^\delta(x)) d\abs{D^{\delta}u}
        =
        \int_Ud\abs{D^gu}.
    \end{align}
    Then, we can use Lemma \ref{lemma: properties of weak and strict convergence} \((c)\) to see that the \(\psi_k\) converge strictly to \(u\) in \(\BV(U,g)\) as well.\\
    To prove the proposition in the general case, we can choose a locally finite family of open sets \(\lbrace U_i \rbrace_{i \in \N}\) covering \(U\) such that each \(U_i \subset \subset U\) and supports a biLipschitz chart \(\varphi_i:U_i \to V_i\), then take a partition of unity \(\lbrace \eta_i\rbrace_{i \in \N}\) subordinated to the covering. By the first step of this proof, on each \(U_i\) there exists a sequence of smooth functions \(\psi_{k,i} \in \CS^{\infty}(U_i)\) converging strictly to \(u\) in \(\BV(U_i,g)\) as \(k \to \infty\). Observe that by Lemma \ref{lemma: properties of weak and strict convergence} \((b)\) we also have that
    \begin{align}
       \lim_{k \to \infty} \int_{U_i} \eta_i d\abs{D^g \psi_{k,i}} 
       =
       \int_{U_i} \eta_i d\abs{D^gu}. 
    \end{align}
    Then, up to taking subsequences, we can suppose that
    \begin{align}
        \int_{U_i}\abs{\psi_{k,i} -u} d\mu_g \leq \frac{2^{-i-k}}{1+\norm{d\eta_i}_{L^\infty(T^*U,g)}}
        \quad \text{and} \quad
        \int_{U_i}\eta_i d \abs{D^g \psi_{k,i}} \leq \int_{U_i} \eta_i d\abs{D^gu} + 2^{-i-k}.
    \end{align}
    Put \(\psi_k = \sum_{i \in \N} \eta_i \psi_{k,i} \in \CS^{\infty}(U)\), we clearly have \(\psi_k \in L^1(U)\) and \(\psi_k \to u\) in \(L^1(U)\). To prove their weak convergence, we can take \(X \in \T(U,g)\) and use Lemma \ref{lemma: basic properties of BV functions} \((b)\) and \(\sum_{i \in \N} d\eta_i = 0\) to compute
    \begin{align}
        \ip{D^g\psi_k, X}
        &= 
        \sum_{i \in \N}\left( \ip{D^g \psi_{k,i}, \eta_i X} + \int_U \psi_{k,i}d\eta_i(X)d\mu_g\right)\\
        &=
        \sum_{i \in \N}\left( \ip{D^g \psi_{k,i}, \eta_i X} + \int_U (\psi_{k,i}-u)d\eta_i(X)d\mu_g\right). \label{proof: strict convergence 1}
    \end{align}
   The equalities above are justified because, in the sums, only finitely many terms are nonzero, as \(X\) has compact support in \(U\) and \(\lbrace U_i\rbrace_{i \in \N}\) is locally finite. By Corollary \ref{corollary: Leibniz for Lip + test fields} \(\eta_i X \in \T(U_i,g)\), so we can use the weak convergence of \(\psi_{k,i}\) to \(u\) in \(\BV(U_i,g)\) to conclude that for all \(X \in \T(U,g)\):
    \begin{align}
    \label{proof: strict approx proof}
        \lim_{k \to \infty} \ip{D^g\psi_k, X}
        = 
        \sum_{i \in \N} \ip{D^g u, \eta_i X} 
        =
        \ip{D^g u, X}.
    \end{align}
    Lastly, we already know from the lower semicontinuity of the total variation that
    \begin{align}
        \abs{D^g u}(U) \leq \liminf_{k \to \infty} \abs{D^g \psi_k}(U),
    \end{align}
    so by proving the opposite inequality we obtain both that \(\lim_{k \to \infty}\abs{D^g\psi_k}(U) = \abs{D^gu}(U)\) and that \eqref{proof: strict approx proof} is valid for all \(X \in \Gamma^0_c(TU)\) through Proposition \ref{proposition: compactness for continuous linear functionals}, hence strict convergence. As a consequence of \eqref{proof: strict convergence 1}, we obtain that for all \(X \in \T(U,g)\) with \(\abs{X}_g \leq 1\) it holds
    \begin{align}
        \ip{D^g \psi_k, X} 
        &\leq
        \sum_{i \in \N} \left( \int_{U_i} \eta_id\abs{D^g\psi_{k,i}} + \norm{d\eta_i}_{L^\infty(T^*U,g)} \int_{U_i}\abs{\psi_{k,i} -u} d\mu_g\right)
        \\
        & \leq \sum_{i \in \N} \left( \int_{U_i} \eta_i d\abs{D^gu} + 2^{-i-k} + \frac{2^{-i-k}\norm{d\eta_i}_{L^\infty(T^*U,g)}}{1+\norm{d\eta_i}_{L^\infty(T^*U,g)}} \right)
        \leq 
        \abs{D^gu}(U) + 2^{2-k}.
    \end{align}    
    Then, we can conclude that 
    \begin{align}
        \limsup_{k \to \infty}\abs{D^g \psi_k}(U) 
        \leq 
        \abs{D^gu}(U),
    \end{align}
    and thus that the \(\psi_k\) converge strictly to \(u\) in \(\BV(U,g)\).
\end{proof}

\begin{remark}
    \label{remark: strict approximation for non integrable functions}
    For \(u \in\BV_{\loc}(U)\), the partition of unity argument used to prove Proposition \ref{proposition: smooth approximation of BV functions} gives a sequence of smooth functions \(\psi_k \in \CS^{\infty}(U)\) satisfying
    \begin{align}
        \psi_k \to u \text{ in }L^1_{\loc}(U)
        \quad \text{and} \quad
        \lim_{k \to \infty} \abs{D^g \psi_k}(U) = \abs{D^g u}(U).
    \end{align}
\end{remark}

In a metric measure space, the standard approach towards defining the total variation of a function, and thus also functions of bounded variation, is through relaxation, see for example \cite{miranda_BVfunctions_ongoodmetricspaces} and \cite{BV_mms_ambrosio_diMarino}. With the tools that we developed, we can show that in our setting it is equivalent to define the total variation via relaxation or the distributional differential. A similar result was proved in Proposition 1.46 of \cite{brena_gigli_vector_measures} in the full generality of metric measure spaces.

\begin{proposition}
    \label{proposition: total variation via relaxation is equal to distributional total variation}
    Let \(U \subset M\) be an open set. For any \(u \in L^1_{\loc}(U)\) we have the equality
    \begin{align}
    \label{formula: total variation via relaxation is equal to distributional total variation}
        \abs{D^gu} (U) = \inf \left\lbrace \liminf_{k \rightarrow \infty} \int_U \abs{df_k}_g d\mu_g \,\bigg\lvert \, f_k \in \Lip_{\loc}(U) \text{ and } f_k \rightarrow u \text{ in } L^1_{\loc}(U) \right \rbrace. 
    \end{align}
\end{proposition}
\begin{proof}
    Fix a function \(u \in L^1_{\loc}(U)\) and put
    \begin{align}
        L = \inf \left\lbrace \liminf_{k \rightarrow \infty} \int_U \abs{df_k}_g d\mu_g \,\bigg\lvert \, f_k \in \Lip_{\loc}(U) \text{ and } f_k \rightarrow u \text{ in } L^1_{\loc}(U) \right \rbrace. 
    \end{align}
    For any vector field \(X \in \T(U,g)\) with \(\abs{X}_g \leq 1\) and any sequence of functions \(f_k \in\Lip_{\loc}(U)\) converging to \(u\) in \(L^1_{\loc}(U)\) we can estimate
    \begin{align}
        \ip{D^gu, X}
        =
        &-\int_U u \div_{g} X d\mu_g 
        = 
        -\lim_{k \rightarrow \infty}  \int_U f_k \div_{g} X d\mu_g 
        =
        \lim_{k \to \infty} \ip{D^g f_k,X}
        \\
        \stackrel{\eqref{formula: distributional differential of Lipschitz functions}}{=}
        &\lim_{k \rightarrow \infty}  \int_U  df_k(X) d\mu_g 
        \leq 
        \liminf_{k\rightarrow \infty} \int_U \abs{df_k}_g d\mu_g. 
    \end{align}
     Then, it follows from \eqref{formula: definition of total variation} that \(\abs{D^gu}(U)\leq L\). If \(\abs{D^gu}(U) = + \infty\) the inequality \(\abs{D^gu}(U) \geq L\) is trivial, so suppose this is not the case. We can use Remark \ref{remark: strict approximation for non integrable functions} to find a sequence of functions \(\psi_k \in \CS^{\infty}(U)\) for which 
    \begin{align}
        \psi_k \rightarrow u 
        \quad
        \text{in }  L_{\loc}^1(U) 
        \quad \text{and} \quad 
        \lim_{k \to \infty} \int_U \abs{d\psi_k}_g d\mu_g 
        = 
        \abs{D^gu}(U), 
    \end{align}
    which allows us to conclude \(\abs{D^gu}(U) \geq L\).
\end{proof}

\subsection{Sets of finite perimeter}

\begin{definition}
\label{definition of perimeter}
    Let \(E \subset M\) be a measurable set. The perimeter of \(E\) with respect to \(g\) is the Borel measure \(\Per_g(E, \, \cdot\, )\) on \(M\) defined on open sets \(U \subset M\) by
    \begin{align}
    \label{definition: perimeter of a set}
        \Per_g(E, U) = \abs{D^g\chi_E} (U).
    \end{align}
    We say that \(E\) has (locally) finite perimeter in \(U\) if \(\Per_g(E,\, \cdot\, )\resmes U\)
    is a finite Radon measure (resp. Radon measure) on \(U\). When \(U = M\), we only say that \(E\) has (locally) finite perimeter and write \(\Per_g(E) := \Per_g(E,M)\) for simplicity.
\end{definition}

The characteristic functions of sets of finite perimeter form an important class in variational problems because of their compactness, which follows as a corollary of Theorem \ref{Theorem: compactness for BV functions}.

\begin{theorem}
    \label{Theorem: compactness for finite perimeter}
    Let \(U \subset M\) be an open set and \(E_k\subset M\) a sequence of sets with locally finite perimeter in \(U\) satisfying
    \begin{align}
        \sup_{k} \Per_g(E_k,W)  < +\infty  \quad \text{for all open sets } W \subset \subset U.
    \end{align}
    Then, there exists a subsequence \(E_{k_l}\) and a set \(E\) with locally finite perimeter in \(U\) such that \(\chi_{E_{k_l}} \to \chi_E\) weakly in \(\BV(W,g)\) for all \(W \subset \subset U\). If \(\mu_g(U) < + \infty\), they converge also in \(L^1(U)\).
\end{theorem}

The coarea formula constitutes a fundamental analytical tool in the study of functions of bounded variation. It sheds light on the relationship between general BV functions and sets of finite perimeter, showing that level sets of BV functions are geometric objects with well understood regularity.

\begin{theorem}
    \label{theorem: coarea formula}
    Let \(U \subset M\) be an open set. For any function \(u \in L^1_{\loc}(U)\) we have
    \begin{align}
    \label{formula: coarea formula}
        \abs{D^gu}(U) 
        =
        \int_{- \infty}^{+\infty} \Per_g\left(\lbrace u > t\rbrace, U\right)dt.
    \end{align}
    In particular, when \(\abs{D^gu}(U) <+\infty\) the set \(\lbrace u > t \rbrace\) has finite perimeter in \(U\) for almost every \(t\in \R\) and the following identity holds for any Borel set \(B \subset U\) and any function \(f\in L^1(U, \abs{D^gu})\)
    \begin{align}
        \label{formula: general coarea formula}
        \int_B f d\abs{D^gu}
        =
        \int^{+\infty}_{-\infty} \int_B f d \Per_g\left(\lbrace u > t\rbrace, \,\cdot\,\right) dt.
    \end{align}
\end{theorem} 
\begin{proof}
    Our claim is a specialization of Proposition 4.2 and Remark 4.3 of \cite{miranda_BVfunctions_ongoodmetricspaces}. These results were proven in metric measure spaces for functions of bounded variation defined via relaxation  and are applicable to our setting because of Proposition \ref{proposition: total variation via relaxation is equal to distributional total variation}.
\end{proof}

Another important result in the theory of BV functions is De Giorgi’s theorem, which describes the regularity and structural properties of sets with finite perimeter. We note that Theorem \ref{theorem: De Giorgi theorem} was first established for smooth metrics in Theorems 5.15 and 5.19  of \cite{BV_in_manifold_koltai}, while \eqref{formula: De Giorgi theorem} already appeared in Remark 2.10 of   \cite{antonelli_fogagnolo_nardulli_pozzetta_positivemass}.

\begin{theorem}
    \label{theorem: De Giorgi theorem}
    Let \(E \subset M\) be a set with finite perimeter in an open set \(U\subset M\). Then  \(\partial^*E\cap U\) is countably rectifiable, \(\nu^g_{\partial^*E}:=\nu^g_{\chi_{E}\lvert U}\) is an orientation for \(\partial^*E\cap U\) and 
    \[
    \label{formula: De Giorgi theorem}
    \abs{D^g \chi_E} \resmes U = \haus_g^{n-1}\resmes \partial^*E \cap U.
    \]
\end{theorem}

\begin{proof}
     First, we prove the statement when \(E,U \subset \R^n\) and \(g\) is a continuous Riemannian metric on \(U\) that is \(\lambda\)-close to the Euclidean metric, for some \(\lambda > 0\).  
     From Remark \ref{remark: independence of BV loc} we know that \(E\) has locally finite perimeter in \(U\) with respect to the metric \(\delta\), so we can apply Theorem 3.59 and Theorem 3.61 of \cite{ambrosiofuscopallara_BVfunctions_2000} to find that \(\partial^*E\cap U\) is countably rectifiable and 
     \[
     \abs{D^{\delta}\chi_E} \resmes U= \haus^{n-1}_{\delta}\resmes \partial^*E \cap U.
     \]
     Moreover, the combination of Theorem 3.59 \((b)\) in \cite{ambrosiofuscopallara_BVfunctions_2000} and Remark 11.7 in \cite{gmt_lectures_simon} also shows that 
     \(\nu^{\delta}_{\partial^*E} = \nu^{\delta}_{\chi_E \lvert U}\) is an orientation for \(\partial^*E\cap U\). Put \(\theta = d\mu_g/d\mu_\delta\), from \eqref{formula: comparison for total variation measures} we get 
     \begin{align}
         \nu^g_{\partial^*E} = \frac{\nu^\delta_{\partial^*E}}{\abs{\nu^\delta_{\partial^*E}}_g}\quad 
         \text{and}
         \quad \abs{D^g\chi_E} \resmes U = \theta \abs{\nu^{\delta}_{\partial^* E}}_g \haus_{\delta}^{n-1} \resmes\partial^*E \cap U, 
     \end{align}
     so Lemma \ref{lemma: independence from the metric for orientations} tells us that \(\nu^g_{\partial^*E}\) is an orientation for \(\partial^*E\cap U\) with respect to \(g\) and we can apply Proposition \ref{proposition: change of variable for haus n-1} to conclude that 
     \begin{align}
         \abs{D^g\chi_E} \resmes U
         =
         \theta \abs{\nu^{\delta}_{\partial^*E}}_g \haus_{\delta}^{n-1} \resmes\partial^*E \cap U 
         = 
         \haus_{g}^{n-1} \resmes\partial^*E \cap U.
     \end{align}
     For the general case, we can cover \(U\) with a countable family \(\lbrace U_i\rbrace_{i\in \N}\) of open sets contained inside \(U\) that support biLipschitz charts \(\varphi_i: U_i \to V_i\). Since \(E\) has finite perimeter in each \(U_i\), we can use the first step of this proof to show that \(\partial^*E \cap U_i\) is countably rectifiable, \(\nu^g_{\chi_E\lvert U_i}\) is an orientation for \(\partial^*E\cap U_i\) and \(\abs{D^g\chi_E} \resmes U_i = \haus^{n-1}_g \resmes \partial^*E\cap U_i\). Then, we have that
     \begin{align}
         \abs{D^g \chi_E} \resmes U = \haus^{n-1}_g \resmes \partial^*E \cap U,
     \end{align}
     since they agree on each element of a covering of \(U\), and we can apply Lemma \ref{lemma: basic properties of rectifiable sets} \((a)\) to show that \(\partial^*E \cap U\) is countably rectifiable. Lastly, since \(E\) has finite perimeter in \(U\) we can use the uniqueness part of Theorem \ref{theorem: vector riesz theorem} to show that \(\nu^g_{\chi_E\lvert U_i}(x) = \nu^g_{\chi_E\lvert U}(x) \) for \(\abs{D^g\chi_E}\)-a.e. \(x \in U_i\), which is \(\haus_g^{n-1}\)-a.e. point in \(\partial^*E \cap U_i\) by \eqref{formula: De Giorgi theorem}. It is clear from the definition of orientation that a \(1\)-form \(\nu\) is an orientation for \(\partial^*E\cap U\) if and only if \(\nu_{\lvert U_i}\) is an orientation for \(\partial^*E \cap U_i\) for all \(i \in \N\), so we can conclude that \(\nu_{\partial^*E}^g\) is an orientation for \(\partial^*E \cap U\).
\end{proof}

To conclude this section, we observe that by combining the coarea formula of Theorem \ref{theorem: coarea formula} and Theorem \ref{theorem: De Giorgi theorem} we can establish a sharp lower bound on the dimension of the total variation measure of a function of bounded variation.

\begin{corollary}
    \label{corollary: total variation << haus n-1}
    Let \(U \subset M\) be an open set. If \(u \in \BV_{\loc}(U)\), then \(\abs{D^gu} \ll \haus_g^{n-1}\). 
\end{corollary}

%% file: BVfine.tex
\section{Fine properties of functions of bounded variation}

In this section we recover structural results on functions of bounded variation that allow us to study their local behavior: the Federer-Vol'pert theorem, existence of traces on countably rectifiable sets, approximation by smooth functions at \(\haus_g^{n-1}\)-a.e. point and the chain rule for the total variation measure.
To start, we introduce the notions of approximate limits and approximate jump points for a locally integrable function. Throughout this section, \(U \subset M\) is an open set.

\begin{definition}
    \label{definition: approximate limit point}
    A function \(u \in L^1_{\loc}(U)\) has an approximate limit \(z \in \R\) at the point \(x \in U\) if
    \begin{align}
        \lim_{\rho \rightarrow 0^+}\, \dashint_{B^g_{\rho}(x)} \abs{u - z}d\mu_g = 0.
    \end{align}
\end{definition}

When it exists, the approximate limit of \(u\) at a point \(x\) is unique, and we denote it by \(\overline{u}(x)\). The set \(S_u\) of points where \(u\) does not have an approximate limit is called the approximate discontinuity set of \(u\), on it we arbitrarily define \(\overline{u} = 0\), so that \(\overline{u}\) is a function defined on all points of \(U\). This extended function is called the approximately continuous representative of \(u\), by definition it depends only on the equivalence class of \(u\) in \(L^1_{\loc}(U)\) and, as we will show in Proposition \ref{proposition: basic properties of approximate limit points}, \(\overline{u}\) is, in fact, a representative of the equivalence class of \(u\) in \(L^1_{\loc}(U)\).\\
When \(u = \chi_E\) for some measurable set \(E \subset M\), approximate limits are closely related to the notion of density points, introduced in Definition \ref{definition: density points}. In fact, the approximate discontinuity set of \(\chi_E\) is  \(\partial^*E\) and 
\begin{align}
    \overline{\chi}_E(x) = \left\lbrace\begin{aligned}
        1 \quad \text{if }x\in E^1,\\
        0 \quad \text{if }x\in E^0.\\
    \end{aligned} \right.
\end{align}
By definition, \(\chi_E\) has an approximate limit \(z\in \R\) at \(x \in M\) if and only if
\begin{align}
   \abs{1-z} \lim_{\rho \to 0^+}  \frac{\mu_g(E\cap B^g_{\rho}(x))}{\mu_g(B^g_{\rho}(x))} = 0 
   \quad \text{and} \quad
   \abs{z} \lim_{\rho \to 0^+}  \frac{\mu_g( B^g_{\rho}(x) \setminus E)}{\mu_g(B^g_{\rho}(x))} = 0,
\end{align}
which are only satisfied if
\begin{align}
    z=1 \text{ and } \lim_{\rho \to 0^+}  \frac{\mu_g( B^g_{\rho}(x) \setminus E)}{\mu_g(B^g_{\rho}(x))} =0
    \quad
    \text{or}
    \quad 
    z= 0
    \text{ and }
    \lim_{\rho \to 0^+}  \frac{\mu_g(E\cap B^g_{\rho}(x))}{\mu_g(B^g_{\rho}(x))} = 0.
\end{align}
In the first case we have \(\overline{\chi}_E(x) = 1\) and \(x \in E^1\), while in the second one \(\overline\chi_E(x) = 0\) and \(x \in E^0\).\\

We already know from Corollary \ref{corollary: reduced boundary is negligible} that the approximate discontinuity set of a characteristic function is negligible, however the same holds true for any locally integrable function. In the next proposition, we prove this claim and other properties of approximate limit points and approximate discontinuity sets.

\begin{proposition}
\label{proposition: basic properties of approximate limit points}
Let \(u \in L^1_{\loc}(U)\).
    \begin{enumerate}
        \item \(S_u\) is a Borel set, \(\mu_g(S_u) = 0\), \(\overline{u}\) is Borel and \(u(x) = \overline u(x)\) for \(\mu_g\)-a.e. \(x \in U \setminus S_u\).
        
        \item For any Lipschitz function \(f: \R \to \R\) put \(w = f \circ u \in L^1_{\loc}(U)\). It holds that \(S_w \subset S_u\) and \(\overline w(x) = f(\overline{u}(x))\) for all \(x \in U \setminus S_u\).

        \item Let \(V \subset U\) be an open set and \(W \) an open subset of another continuous Riemannian manifold \((N,h)\). For any diffeomorphism \(\varphi:(V,g) \to (W,h)\) put \(v = u \circ \varphi^{-1} \in L^1_{\loc}(W)\). It holds that \(S_v = \varphi 
        (S_u\cap V)\) and \(\overline v(y) = \overline u(\varphi^{-1}(y))\) for any \(y \in W \setminus S_v\).
    \end{enumerate}
\end{proposition}

\begin{proof}
    To prove \((a)\), it is enough to apply item \((c)\) when \((N,h) = (\R^n, \delta)\) and \(\varphi:V \to W\) is a biLipschitz chart, then use  Proposition 3.64 \((a)\) of \cite{ambrosiofuscopallara_BVfunctions_2000}.
        
    Item \((b)\) follows easily from the definition of approximate limit point. In fact, for any \(x \in U \setminus S_u\) we can compute
    \begin{align}
         \lim_{\rho \to 0^+} \dashint_{B^g_{\rho}(x)} \abs{f(u) - f(\overline{u}(x))}d\mu_g
         \leq 
         \Lip(f)  \lim_{\rho \to 0^+} \dashint_{B^g_{\rho}(x)} \abs{u - \overline{u}(x)}d\mu_g
         =0.
    \end{align}
    Since \((c)\) is local, it is enough to prove it when \(M = N\), \(g\) and \(h\) are two \(\lambda\)-close continuous Riemannian metrics on \(V\), for some \(\lambda >0\), and \(\varphi = id_V\) is the identity map of \(V\).\\
    For fixed \(x \in V\) and \(z \in \R\), we need to compare the integrals that appear in the definition of approximate limit points with respect to the metrics \(g\) and \(h\). Note that, to simplify the notation, we will not explicitly write the center of the balls in the following computation, since it will always be \(x\). As a first step, we use \eqref{formula: hausdorff measure comparison} to change the integration measures
    \begin{align}
        (1+\lambda)^{-n}\int_{B^g_{\rho}} \abs{u - z} d\mu_h
        \leq
        \int_{B_{\rho}^{g}} \abs{u - z} d\mu_g 
        \leq
        (1+\lambda)^{n}\int_{B^g_{\rho}} \abs{u - z} d\mu_h.
    \end{align}
    Next, we want to change the domain of integration from \(d_g\)-balls to \(d_h\)-balls. To do so, observe that by Lemma \ref{lemma: inclusion of balls} for all \(\rho > 0\) small enough it holds
    \begin{align}
        B^h_{\rho/(1+\lambda)} \subset B^g_\rho \subset B^h_{(1+\lambda)\rho},
    \end{align}
    and we can use these inclusions to estimate 
    \begin{align}
       \int_{B^h_{\rho/(1+\lambda)}} \abs{u - z} d\mu_h
        \leq
        \int_{B^g_{\rho}} \abs{u - z} d\mu_h
        \leq
        \int_{B^h_{(1+\lambda)\rho}} \abs{u - z} d\mu_h.
    \end{align}
    Then, we can combine our two estimates to obtain
    \begin{align}
       \frac{\mu_h\left(B^h_{\rho/(1+\lambda)}\right)}{(1+\lambda)^{n}\mu_g\left(B^g_\rho\right)} \dashint_{B^h_{\rho/(1+\lambda)}} \abs{u - z} d\mu_h
        \leq
        \dashint_{B^g_{\rho}} \abs{u - z} d\mu_g
        \leq
        \frac{(1+\lambda)^{n}\mu_h\left(B^h_{(1+\lambda)\rho}\right)}{\mu_g\left(B^g_\rho\right)} \dashint_{B^h_{(1+\lambda)\rho}} \abs{u - z} d\mu_h. 
    \end{align}
    We can refine this further by using the following inequalities,  
    \begin{align}
        \frac{\mu_h\left(B^h_{(1+\lambda)\rho}\right)}{\mu_g\left(B^g_\rho\right)} 
        \leq
        (1+\lambda)^{n} \frac{\mu_h\left(B^h_{(1+\lambda)\rho}\right)}{\mu_h\left(B^h_{\rho/(1+\lambda)}\right)}
        \quad \text{and} \quad
        \frac{\mu_h\left(B^h_{\rho/(1+\lambda)}\right)}{\mu_g\left(B^g_\rho\right)} 
        \geq 
        (1+\lambda)^{-n} \frac{\mu_h\left(B^h_{\rho/(1+\lambda)}\right)}{\mu_h\left(B^h_{(1+\lambda)\rho}\right)},
    \end{align}
    which follow from \eqref{formula: hausdorff measure comparison} and Lemma \ref{lemma: inclusion of balls}, and finally conclude using \eqref{formula: volume expansion for geodesic balls} that
    \begin{align}
        \dashint_{B^h_{\rho/(1+\lambda)}} \abs{u - z} d\mu_h
        \lesssim
        \dashint_{B_{\rho}^{g}} \abs{u - z} d\mu_g
        \lesssim
        \dashint_{B^h_{(1+\lambda)\rho}} \abs{u - z} d\mu_h.
    \end{align}
    This ensures that \(z\) is an approximate limit for \(u\) at \(x\) with respect to \(g\) if and only if it is with respect to \(h\), and thus concludes the proof.
\end{proof}

At approximate discontinuity points, it might still be possible to describe precisely the local behavior of the function. For example, if \(u = \chi_\Omega\) for some open set \(\Omega\) with \(\CS^1\)-boundary then \(\partial \Omega = S_u\), but at any point \(x \in \partial \Omega\) it trivially holds
\begin{align}
   \lim_{\rho \to 0^+} \dashint_{B^g_\rho(x) \cap \Omega} \abs{u -1} d\mu_g = 0
   \quad \text{and} \quad 
   \lim_{\rho \to 0^+} \dashint_{B^g_\rho(x) \setminus \Omega} \abs{u} d\mu_g = 0.
\end{align}
Intuitively, one could say that \(u\) wants to have two different approximate limits at \(x\), or that the function “jumps” across \(\partial \Omega\). This type of jumping behavior appears even when considering more general functions, and in \((\R^n, \delta)\) is defined rigorously as follows: a function \(u \in L^1_{\loc}(\R^n)\) has an approximate jump point at \(x\in \R^n\) if there exist \(z^+, z^-\in \R\), with \(z^+\neq z^-\), and a unit vector \(v \in \R^n\) such that
\begin{align}
     \lim_{\rho \to 0^+} \dashint_{B^{\delta,+}_\rho(x,v)} \abs{u - z^+}d\mu_{\delta} = 0
   \quad \text{and} \quad 
   \lim_{\rho \to 0^+} \dashint_{B^{\delta,-}_\rho(x,v)} \abs{u - z^-}d\mu_{\delta} = 0, 
\end{align}
where \(B_\rho^{\delta, \pm}(x, v)\) are the half balls centered at \(x\) and defined by
\begin{align}
    B^{\delta,+}_\rho(x, v) = \lbrace y \in B^{\delta}_{\rho}(x) \, |\, \delta(y-x, v) >0\rbrace,
    \quad B^{\delta,-}_\rho(x, v) = \lbrace y \in B^\delta_{\rho}(x) \, |\, \delta(y-x, v) <0\rbrace.
\end{align}
The triple \((z^+, z^-, v)\) is called the jump triple for \(u\) at \(x\), and it is unique up to replacing \(v\) with \(-v\) while interchanging \(z^+\) and \(z^-\). A similar version of this definition of approximate jump point could be used on a manifold equipped with a smooth Riemannian metric, since one can construct half-balls around a point by taking the image via the exponential map of half-balls in its tangent space. In our setting, however, the metric is only continuous, so the exponential map is not available and we must adopt a different way to define an approximate jump point.\\

Going back to our previous example, if  \(\Omega \subset \R^n\) is an open set with \(\CS^1\)-boundary and inner normal vector \(n(x)\), then it is easy to check that any point \(x \in \partial \Omega\) is an approximate jump point for \(\chi_\Omega\) with \(z^+=1, z^-= 0\) and \(v = n(x)\). More generally, Remark 3.85 of \cite{ambrosiofuscopallara_BVfunctions_2000} shows that a function \(u \in L^1_{\loc}(\R^n)\) has an approximate jump point at \(x \in \R^n\) with jump triple \((z^+, z^-, v)\) if and only if for any open set \(\Omega \subset \R^n\) such that \(x \in \partial \Omega\), \(\partial \Omega\) is \(\CS^1\) around \(x\) and \(v\) is its inner normal vector at \(x\) it holds 
\begin{align}
    \lim_{\rho \to 0^+} \dashint_{B^\delta_\rho(x) \cap \Omega} \abs{u -z^+}d\mu_{\delta} = 0
   \quad \text{and} \quad 
   \lim_{\rho \to 0^+} \dashint_{B^\delta_\rho(x) \setminus \Omega} \abs{u-z^-}d\mu_{\delta} = 0.
\end{align}
Our definition of approximate jump points is based on this equivalence, with the only difference that instead of a vector we use a covector to denote the jump direction. We make this choice in order to be consistent with our definition of orientation.

\begin{definition}
\label{definition: approximate jump points} 
    A function \(u \in L^1_{\loc}(U)\) has an approximate jump point at \(x \in U\) if there exist \(z^+, z^- \in \R\), with \(z^+ \neq z^-\), and a unit covector \(\nu\in T^*_xM \) for which the following is true: for any open set \(\Omega \subset U\) such that \(x \in \partial \Omega\), \(\partial \Omega\) is \(\CS^1\) around \(x\) and \(\nu\) coincides with the inner  normal form to \(\partial \Omega\) at \(x\) we have
     \begin{align}
     \label{formula: approximate jump point}
      \lim_{\rho \to 0^+} \dashint_{B^g_\rho(x) \cap \Omega} \abs{u -z^+}d\mu_g = 0
       \quad \text{and} \quad 
     \lim_{\rho \to 0^+} \dashint_{B^g_\rho(x) \setminus \Omega} \abs{u-z^-}d\mu_g = 0.
    \end{align}
\end{definition}

The set \(J_u\) of approximate jump points of \(u\) is called the jump set of \(u\), note that it follows immediately from its definition that \(J_u \subset S_u\). For all  \(x \in J_u\) we identify the jump triples
\[
\left(z^+,\, z^-,\, \nu\right) \sim \left(z^-,\, z^+,\,- \nu\right),
\] 
because they represent traversing the same interface in two opposite directions. In the next proposition, we prove that under this convention the jump triple in a point is unique, together with other properties of approximate jump points and jump triples.

\begin{proposition}
    \label{proposition: basic properties of approximate jump points}
    Let \(u \in L^1_{\loc}(U)\).
    \begin{enumerate}
        \item \(J_u\) is a Borel set and at any point \(x \in J_u\) there exists a unique jump triple \((z^+, z^-, \nu)\).
        \item For any Lipschitz function \(f: \R \to \R \) put \(w = f \circ u\). For any point \(x \in J_u\), with jump triple \((z^+, z^-, \nu)\) for \(u\), it holds that \(x\) belongs to \(U \setminus (S_w \setminus J_w)\) and \(x \in J_w\) if and only if \(f(z^+)\neq f(z^-)\), in which case the jump triple for \(w\) at \(x\) is
        \(  \left(f(z^+),\, f(z^-),\,  \nu\right).\)
           
        \item Let \(V \subset U\) be an open set and \(W\) an open subset of another continuous Riemannian manifold \((N,h)\). For any diffeomorphism \(\varphi:(V,g) \to (W, h)\) put \(v = u \circ \varphi^{-1} \in L^1_{\loc}(W)\). It holds that \(J_v = \varphi(J_u \cap V) \) and for any \(x \in J_u\cap V\), with jump triple \((z^+,z^-, \nu)\) for \(u\), the jump triple for \(v\) at \(y = \varphi(x)\) is \( \left(z^+, z^-, \nu\circ d\varphi_x^{-1}/\abs{\nu\circ d\varphi_x^{-1}}_h \right).\)
    \end{enumerate}
\end{proposition}

\begin{proof}
    To prove \((a)\), it is enough to apply \((c)\) when \((N,h) = (\R^n, \delta)\) and \(\varphi:V \to W\) is a biLipschitz chart, then use the equivalence between our definition of approximate jump points and the Euclidean one. The Borel regularity is established in Proposition 3.69 \((a)\) of \cite{ambrosiofuscopallara_BVfunctions_2000}.\\
    For claim \((b)\), let \(x \in J_u\) be a jump point for \(u\) with jump triple \((z^+, z^-, \nu)\) and \(\Omega \subset U\) an open set as in the definition of approximate jump point. For any Lipschitz function \(f:\R \to \R\) we can estimate 
    \begin{align}
        &\lim_{\rho \to 0^+} \dashint_{B_\rho^g(x) \cap \Omega} \abs{f(u) -f(z^+)}d\mu_g
        \leq 
        \Lip(f) \lim_{\rho \to 0^+} \dashint_{B_\rho^g(x) \cap \Omega} \abs{u -z^+}d\mu_g 
        = 0,
      \\
     &\lim_{\rho \to 0^+} \dashint_{B_\rho^g(x) \setminus \Omega} \abs{f(u)-f(z^-)}d\mu_g
     \leq 
     \Lip(f) \lim_{\rho \to 0^+} \dashint_{B_\rho^g(x) \setminus \Omega} \abs{u-z^-}d\mu_g
     = 0.
    \end{align}
    Then,  \(x \in J_{w}\) if and only if \(f(z^+)\neq f(z^-)\) and in that case the jump triple is \((f(z^+), f(z^-), \nu)\). If \(f(z^+) = f(z^-)\), it is straightforward to check that we have \(x \in U \setminus S_w\).\\
    Now we prove item \((c)\). Put \(\tilde{g} = \varphi_*g\), for any \(x \in V\), any \(z^+,z^- \in \R\), any open set \(\Omega \subset U\) with \( x \in \partial \Omega\) and any \(\rho > 0\) for which \(B^g_{\rho}(x) \subset V\) it holds 
    \begin{align}
         &\dashint_{B^g_{\rho}(x)\cap \Omega} \abs{u - z^+}d\mu_g 
        = 
        \dashint_{B^{\tilde{g}}_{\rho}(\varphi(x)) \cap \varphi(\Omega\cap V)} \abs{v - z^+} d\mu_{\tilde{g}},\\
        &\dashint_{B^g_{\rho}(x)\setminus\Omega} \abs{u - z^-}d\mu_g 
        = 
        \dashint_{B^{\tilde{g}}_{\rho}(\varphi(x)) \setminus \varphi(\Omega\cap V)} \abs{v - z^-} d\mu_{\tilde{g}}.
    \end{align}
    Put \(\tilde{\Omega} = \varphi(\Omega\cap V)\), if \(\partial \Omega\) is \(\CS^1\) around \(x\) and its inner normal form is \(\nu\) at \(x\), then \(\partial \tilde{\Omega}\) is \(\CS^1\) around \(\varphi(x)\) and its inner normal form at \(\varphi(x)\) coincides with \(\nu\circ d\varphi_x^{-1}\).
    As a consequence, we obtain that a point \(x \in V\) is an approximate jump point for \(u\) with jump triple \((z^+, z^-, \nu)\) if and only if \(\varphi(x)\) is an approximate jump point for \(v\) with jump triple \((z^+, z^-, \nu \circ d\varphi_x^{-1})\) in \((W, \tilde{g})\).\\

    To conclude the proof of \((c)\), we need to show that the property of being an approximate jump point does not depend on the chosen metric, nor does the jump triple, up to a renormalization of the covector. Let \(g\) and  \(h\) be two continuous Riemannian metrics on \(V\) that are \(\lambda\)-close, for some \(\lambda > 0\) and fix a point \(x\in V\), two real numbers \(z^+, z^-\) and a unit covector \(\nu \in T_x^*M\). For any open set \(\Omega \subset V\) as in Definition \ref{definition: approximate jump points}, we can use \eqref{proof: boundary points have density 1/2}, whose proof does not use the claim we are trying to prove, to repeat the estimates used to prove item \((c)\) of Proposition \ref{proposition: basic properties of approximate limit points} and obtain that for all \(\rho > 0\) small enough it holds
    \begin{align}
        \dashint_{B^h_{\rho/(1+\lambda)}(x) \cap \Omega} \abs{u - z^+} d\mu_h
        \lesssim
        \dashint_{B^g_{\rho}(x) \cap \Omega} \abs{u - z^+} d\mu_g
        \lesssim
        \dashint_{B^h_{(1+\lambda)\rho}(x) \cap \Omega} \abs{u - z^+} d\mu_h,
    \end{align}
    and thus
    \begin{align}
        \lim_{\rho \to 0^+} \dashint_{B^g_\rho(x) \cap\Omega} \abs{u -z^+}d\mu_{g} = 0 
        \quad \iff \quad 
        \lim_{\rho \to 0^+} \dashint_{B^h_\rho(x) \cap\Omega} \abs{u -z^+}d\mu_h = 0.
    \end{align}
    Through the same estimates, we can also obtain 
    \begin{align}
         \lim_{\rho \to 0^+} \dashint_{B^g_\rho(x) \setminus\Omega} \abs{u -z^-}d\mu_{g} = 0 
        \quad \iff \quad 
        \lim_{\rho \to 0^+} \dashint_{B^h_\rho(x) \setminus\Omega} \abs{u -z^-}d\mu_h = 0,
    \end{align}
    so we have proven that \(x\) is an approximate jump point for \(u\) in \((V,g)\) if and only if it is an approximate jump point for \(u\) in \((V,h)\).
    Since the inner  normal form to a set \(\Omega\) does not depend on the chosen background metric, up to a renormalization, we can also conclude that the jump triple does not depend on the chosen metric, up to a renormalization of the covector.
    \end{proof}

\begin{remark}
    \label{remark: remark on the definition of jump points}
    In the definition of approximate jump point, it is equivalent to require that \eqref{formula: approximate jump point} holds for at least one set \(\Omega\) as in the definition. In fact, this is true in \((\R^n, \delta)\) as a consequence of Remark 3.85 of \cite{ambrosiofuscopallara_BVfunctions_2000} and we can use Proposition \ref{proposition: basic properties of approximate jump points} \((c)\) and local coordinates to show that this extends to any continuous Riemannian manifold \((M,g)\).
\end{remark}

 As it was the case for approximate limits, the approximate jump points of a characteristic function are related to density points.
 
 \begin{proposition}
     \label{proposition: jump points are points of density 1/2}
    \hfill 
     \begin{enumerate}
         \item Let \(\Omega \subset M\) be an open set with \(\CS^1\)-boundary. Then, \(J_{\chi_ \Omega}=\partial \Omega = \Omega^{1/2}\) and at any \(x \in \partial \Omega\) the jump triple at \(x\) is \((1,0,\nu_{\partial\Omega}(x))\), where \(\nu_{\partial \Omega}\) is the inner normal form to \(\partial \Omega\).
         \item  Let \(E \subset M\) be a measurable set, then \(J_{\chi_E} \subset E^{1/2}\) and at any point \(x \in J_{\chi_E}\) the jump values \(z^+,z^-\) satisfy \(\lbrace z^+,z^-\rbrace = \lbrace0,1\rbrace\). 
     \end{enumerate}
 \end{proposition}
\begin{proof}
    For \((a)\), we start by showing that \(\partial \Omega = \Omega^{1/2}\). Since we already know that \(\partial^* \Omega \subset \partial\Omega\), it is sufficient to  prove the inclusion \(\partial \Omega \subset \Omega^{1/2}\). Fix a point \(x \in \partial\Omega\), up to taking local coordinates we can suppose that \(\Omega \subset \R^n\), \(x\) is the origin point \(o\in \R^n\) and \(g(o) = \delta\). Since \(\partial \Omega\) is \(\CS^1\), we can also suppose that \(\Omega \cap U = \lbrace x_n < 0\rbrace \cap U\) in some open neighborhood \(U\) of \(o\) up to making another \(\CS^1\)-change of coordinates. Exploiting the continuity of \(g\), for any \(\lambda > 0\) we can find an open neighborhood \(V_\lambda \subset U\) of \(o\) on which \(g\) and \(\delta\) are \(\lambda\)-close. 
    Then, for all \(\lambda > 0\) there exists a \(\rho_{\lambda} > 0\) such that for all \(0<\rho \leq \rho_{\lambda}\) we can use \eqref{formula: hausdorff measure comparison} and Lemma \ref{lemma: inclusion of balls} on \(V_{\lambda}\) to obtain
    \begin{align}
        (1+\lambda)^{-2n} \frac{\mu_\delta({B^\delta_{\rho/(1+\lambda)}(o) \cap \Omega)}}{\mu_{\delta}(B^\delta_{(1+\lambda)\rho}(o))}
        \leq 
        \frac{\mu_g({B^g_{\rho}(x) \cap \Omega)}}{\mu_g(B^g_{\rho}(x))}
        \leq
        (1+\lambda)^{2n} \frac{\mu_\delta({B^\delta_{(1+\lambda)\rho}(o) \cap \Omega)}}{\mu_{\delta}(B^\delta_{\rho/(1+\lambda)}(o))}.
    \end{align}
    Since \(\Omega \cap U = \lbrace x_n <0\rbrace\cap U\), this simply means that for all \(0 < \rho \leq \rho_{\lambda}\) we have
    \begin{align}
         \frac{(1+\lambda)^{-4n}}{2} 
        \leq 
        \frac{\mu_g({B^g_{\rho}(x) \cap \Omega)}}{\mu_g(B^g_{\rho}(x))}
        \leq
        \frac{(1+\lambda)^{4n}}{2},
    \end{align}
    from which we can conclude that
    \begin{align}
    \label{proof: boundary points have density 1/2}
        \lim_{\rho \to 0^+}\frac{\mu_g({B^g_{\rho}(x) \cap \Omega)}}{\mu_g(B^g_{\rho}(x))} = \frac{1}{2}.
    \end{align}
    The triple \((1, 0, \nu_{\partial\Omega}(x))\) satisfies \eqref{formula: approximate jump point} for \(\Omega\) trivially and because of Remark \ref{remark: remark on the definition of jump points} this is sufficient to conclude that it is a jump triple for \(\chi_{\Omega}\) at \(x\), so \(\partial \Omega = J_{\chi_{\Omega}}\).\\

    Now we move on to \((b)\). Suppose that \(x \in M\) is a jump point for \(\chi_E\) with jump triple \((z^+,z^-,\nu)\) and let \(\Omega\) be a set as in Definition \ref{definition: approximate jump points}. Then, from \eqref{formula: approximate jump point} we know that 
    \begin{align}
        &0 =
        \lim_{\rho \to 0^+} \dashint_{B^g_\rho (x) \cap \Omega} \abs{\chi_E - z^+}d\mu_g 
        \\
        &= 
        \abs{1-z^+}\limsup_{\rho \to 0^+} \frac{\mu_g(B_\rho^g(x) \cap \Omega \cap E)}{\mu_g(B_\rho^g(x)\cap \Omega)}
        +
        \abs{z^+}\limsup_{\rho \to 0^+} \frac{\mu_g((B_\rho^g(x)\cap \Omega) \setminus E)}{\mu_g(B_\rho^g(x)\cap \Omega)} =:\abs{1-z^+}l_1 + \abs{z^+}l_2,
    \end{align}
    which can only be possible if
    \begin{align}
        z^+ = 1 \text{ and } l_2=0
        \quad \text{or} \quad
        z^+=0 \text{ and } l_1=0.
    \end{align}
    Since we must have \(l_1 + l_2 \geq 1\), we only have to consider two cases
    \begin{align}
        z^+ = 1, \,l_1=1,\, l_2=0
        \quad \text{or} \quad
        z^+=0,\, l_1=0,\, l_2=1.
    \end{align}
   By symmetry, if we call 
    \begin{align}
        l_3 = \limsup_{\rho \to 0^+} \frac{\mu_g((B_\rho^g(x) \setminus \Omega) \cap E)}{\mu_g(B_\rho^g(x) \setminus\Omega)}, 
        \quad 
        l_4 = \limsup_{\rho \to 0^+} \frac{\mu_g((B_\rho^g(x) \setminus \Omega) \setminus E)}{\mu_g(B_\rho^g(x) \setminus\Omega)}, 
    \end{align}
    we only have to consider two cases as well
    \begin{align}
          z^- = 1, \,l_3=1,\, l_4=0
        \quad \text{or} \quad
        z^-=0,\, l_3=0,\, l_4=1.
    \end{align}
    We must have \(z^+\neq z^-\) because \(x\) is an approximate jump point, so there are only two possibilities: \((z^+,z^-) = (1,0)\) or \((z^+,z^-)= (0,1)\), as we claimed. Lastly, to see that \(x \in E^{1/2}\) notice that in both cases \(l_1\) and \(l_2\) must be limits and not just superior limits because one of them is equal to \(0\), and the same also holds true for \(l_3\) and \(l_4\) as well. Then, if \((z^+,z^-) = (1,0)\) we can use \(x \in \Omega^{1/2}\) to compute
    \begin{align}
         \lim_{\rho \to 0^+} \frac{\mu_g(B_\rho^g(x) \cap E)}{\mu_g(B_\rho^g(x))} 
         &= 
            \lim_{\rho \to 0^+} \frac{\mu_g(B_\rho^g(x) \cap E \cap \Omega ) + \mu_g((B_\rho^g(x) \cap E) \setminus \Omega )}{\mu_g(B_\rho^g(x)\cap \Omega)} \frac{\mu_g(B_\rho^g(x) \cap \Omega )}{\mu_g(B_\rho^g(x))} 
        \\
        &= \frac{l_1 + l_3}{2} = \frac{1}{2}.
    \end{align}
    The case of \((z^+,z^-) = (0,1)\) is treated similarly. This concludes the proof.
    
\end{proof}

 The Federer-Vol'pert theorem allows one to completely characterize the local behavior of functions of bounded variation in \((\R^n, \delta)\) by showing that \(\haus_\delta^{n-1}\)-a.e.\,discontinuity point is actually an approximate jump point. This result remains valid in our setting, as well as the rest of the Federer-Vol'pert theorem.

\begin{theorem}
    \label{theorem: federer vol'pert in manifolds}
        For any \(u \in \BV_{\loc}(U)\), the sets \(S_u\) and \(J_u\) are countably rectifiable and we have \(\haus_g^{n-1}(S_u \setminus J_u) = 0\). Moreover, there exists a Borel \(1\)-form \(\nu^g_u: U \to T^*M\) for which \(D^gu= \nu^g_u\abs{D^gu}\) and two Borel functions \(u^+, u^-: J_u \to \R\), with \(u^+ > u^-\), such that:
        \begin{enumerate}
            \item  \(\nu^g_{u\lvert J_u}\) is an orientation for \(J_u\),
            \item \((u^+(x), u^-(x), \nu^g_u(x))\) is a jump triple for all \(x \in J_u\),
            \item \(D^gu \resmes J_u = \nu^g_u \abs{u^+ - u^-} \haus_g^{n-1}\resmes J_u \).
        \end{enumerate}
\end{theorem}

\begin{proof}
   As a first step, we prove the statement when \(U \subset \R^n\), \(g\) is a continuous Riemannian metric on \(U\) that is \(\lambda\)-close to the Euclidean metric, for some \(\lambda >0\), and \(u \in \BV(U, g)\).
   During this proof, it will be useful to keep in mind that Proposition \ref{proposition: basic properties of approximate limit points} \((c)\) and Proposition \ref{proposition: basic properties of approximate jump points} \((c)\) ensure that approximate discontinuity points and approximate jump points do not depend on the chosen metric, and that the jump triples only differ in the renormalization of the covector.\\
   By Remark \ref{remark: independence of BV loc} we know \(u \in \BV(U, \delta)\), so we can apply Theorem 3.78 of \cite{ambrosiofuscopallara_BVfunctions_2000} to find that \(S_u\) is countably rectifiable and \(\haus^{n-1}_{\delta}(S_u \setminus J_u)=0\), so \(J_u\) is countably rectifiable as well. The measures \(\haus^{n-1}_g\) and \(\haus^{n-1}_{\delta}\) are equivalent because of Lemma \ref{lemma: hausdorff measure comparison}, thus it also holds that \(\haus^{n-1}_g(S_u\setminus J_u)=0\). To prove the rest of the statement, Proposition 3.69 of \cite{ambrosiofuscopallara_BVfunctions_2000}, combined with the standard isometry \(\R^n \cong(\R^n)^*\), provides us with Borel functions
   \begin{align}
       ({u}^+,{u}^-,{\nu}) :J_u \to \R \times \R \times (\R^n)^*
    \end{align}
    such that \(({u}^+(x), {u}^-(x), {\nu}(x))\) is a jump triple for all \(x \in J_u\). Up to multiplying \(\nu\) with the Borel function \(\mathrm{sign}(u^+-u^-)\) and swapping \(u^+\) with \(u^-\) accordingly, we can assume that \(u^+ > u^-\). Theorem 3.78 of \cite{ambrosiofuscopallara_BVfunctions_2000} also shows that \({\nu}\) is an orientation for \(J_u\) with respect to \(\delta\) and 
    \begin{align}
        D^{\delta} u \resmes J_u 
        =
        {\nu}({u}^+-{u}^-)\haus^{n-1}_\delta\resmes J_u = \nu \abs{D^\delta u} \resmes J_u. 
    \end{align}
    Now, we can use Proposition \ref{proposition: representation for Du} to find a Borel \(1\)-form \(\overline\nu : U \to T^*M\)  with \(\abs{\overline\nu}_\delta =1\) at \(\abs{D^\delta u}\)-a.e. point in \(U\) which satisfies \(D^\delta u = \overline\nu \abs{D^\delta u}\). Then, we must have \(\overline\nu = \nu\) at \(\haus_g^{n-1}\)-a.e. point in \(J_u\). Since \(J_u\) is Borel, we can define a Borel extension of \(\nu\) to all of \(U\) by assigning 
    \begin{equation}
    \nu^\delta_u(x)= 
            \left\lbrace 
            \begin{aligned}
               \nu \quad &\text{if }x \in J_u,\\
                \overline{\nu} \quad &\text{if }x\in U \setminus J_u.\\
            \end{aligned}
            \right.   
    \end{equation}
    By construction \(\nu^\delta _u = \overline{\nu}\) at \(\haus^{n-1}_\delta\)-a.e. point in \(U\), so it holds that \(D^\delta u = \nu^\delta_u \abs{D^\delta u}\). Moreover, \(\nu_u^{\delta}\) is an orientation for \(J_u\),  \((u^+(x), u^-(x), \nu_u^{\delta}(x))\) is a jump triple with \(u^+ > u^-\) for all \(x \in J_u\) and
    \begin{align}
      D^{\delta} u \resmes J_u 
      =
      {\nu^{\delta}_u}\abs{u^+-u^-}\haus^{n-1}_\delta\resmes J_u. 
    \end{align}
    Put \(\nu^g_u = \nu^\delta_u/\abs{\nu^{\delta}_u}_g\), we can use \eqref{formula: comparison for total variation measures}, Lemma \ref{lemma: independence from the metric for orientations}, Proposition \ref{proposition: basic properties of approximate jump points} \((c)\) and \eqref{formula: change of variables for haus n-1} to see that \(D^g u = \nu^g_u\abs{D^gu}\), \(\nu_u^g\) is an orientation for \(J_u\), \((u^+(x), u^-(x), \nu^g_u(x))\) is a jump triple for all \(x \in J_u\) and 
    \begin{align}
      D^{g} u \resmes J_u 
      =
      {\nu^g_u}\abs{u^+-u^-}\haus^{n-1}_g\resmes J_u. 
    \end{align}
    This concludes the first step of the proof.\\
    
    Next, suppose that \(U\) is the domain of a biLipschitz chart \(\varphi:U \to V\) and \(u \in \BV(U, g)\). Then, the theorem follows from the combination of the first step with Lemma \ref{lemma: basic properties of BV functions} \((c)\) and \((d)\), Proposition \ref{proposition: basic properties of approximate limit points} \((c)\) and Proposition \ref{proposition: basic properties of approximate jump points} \((c)\).\\
    
        Lastly, to prove the general case it is sufficient to cover \(U\) with a countable and locally finite family \(\lbrace U_i\rbrace_{i\in \N}\) of open sets compactly contained inside \(U\) which are domains of biLipschitz charts \(\varphi_i:U_i\to V_i\) and use the second step. On the intersection of two such sets \(U_i \cap U_j\) with \(J_u\), the triples \((u^+_i, u^-_i, \nu^g_{u,i})\) and  \((u^+_j, u^-_j, \nu^g_{u,j})\) must coincide because at any point \(x \in J_u\) there are only two possible jump triples and our construction from the first step forces \(u_j^+ > u_j^-\) and \(u_i^+ > u_i^-\). However, outside of \(J_u\) we only know that two \(1\)-forms \(\nu^g_{u,i}\) and \(\nu^g_{u,j}\) coincide at \(\abs{D^g u}\)-a.e. point in \(U_i \cap U_j\). To resolve this, we can take a partition of unity \(\lbrace \eta_i\rbrace_{i \in \N}\) for \(U\) subordinated to the covering \(\lbrace U_i \rbrace_{i \in \N}\) and define the Borel \(1\)-form
        \begin{align}
            \nu^g_u = \sum_{i \in \N} \eta_i \nu_{u,i}^g.
        \end{align}
        By construction \(\nu^g_u = \nu^g_{u,i}\) at \(\abs{D^g u}\)-a.e. point in \(U_i\), so it holds that \(D^g u = \nu^g_u \abs{D^gu}\) on \(U_i\) for all \(i \in \N\), and thus on \(U\). Moreover, since \(\nu^g_u = \nu^g_{u,i}\) on \(J_u \cap U_i\) for all \(i \in\ \N\), the \(1\)-form \(\nu^g_u\) satisfies the requirements \((a)\), \((b)\) and \((c)\) because they are local properties and the \(\nu^g_{u,i}\) satisfy them. This concludes the proof.
\end{proof}

    We can partly recover Federer's structure theorem for sets of finite perimeter by combining Theorem \ref{theorem: federer vol'pert in manifolds} and Proposition \ref{proposition: jump points are points of density 1/2}.

   \begin{corollary}
       \label{corollary: Federer's structure Theorem}
       Let \(E\subset M\) be a set of locally finite perimeter, then \(\haus_g^{n-1}(\partial^*E \setminus E^{1/2}) = 0\).
   \end{corollary}

    Using the previous corollary, we can show that the approximately continuous representative of a function \(u\) of bounded variation has the expected behavior on the essential boundary of the regular level sets of \(u\).

    \begin{lemma}
        \label{lemma: u = s on level sets}
        Let \(u \in \BV_{\loc}(U)\), if \(\lbrace u >s\rbrace\) has locally finite perimeter then it holds that
        \begin{align}
        \label{formula: u = s on level sets}
            \overline{u}(x) = s \quad \text{for \(\haus^{n-1}_g\)-a.e. }x\in \left(\partial^*\lbrace u > s\rbrace \cap U\right) \setminus S_u.
        \end{align}
    \end{lemma}
    \begin{proof}
        Suppose that \(x \in \partial^*\lbrace u> s\rbrace \setminus S_u\) is a point of density \(1/2\) for \(\lbrace u > s\rbrace\). Using the definitions of approximate limit and density point, we obtain that
        \begin{align}
          \lim_{\rho \to 0^+}  \dashint_{B^g_{\rho}(x) \cap \lbrace u> s\rbrace} \abs{u - \overline{u}(x)}  d\mu_g
          \leq
          \lim_{\rho \to 0^+}\frac{\mu_g({B^g_\rho(x))}}{\mu_g(B^g_\rho(x) \cap \lbrace u > s\rbrace)}  \dashint_{B^g_{\rho}(x)} \abs{u - \overline{u}(x)}d\mu_g
          =0,
        \end{align}
        from which we can infer
        \begin{align}
            \overline{u}(x) =  \lim_{\rho \to 0^+}  \dashint_{B^g_{\rho}(x) \cap \lbrace u> s\rbrace} u d\mu_g \geq s.
        \end{align}
        Since \(x\) must also be a point of density \(1/2\) for \(U \setminus \lbrace u >s\rbrace = \lbrace u \leq s\rbrace\), we also have
        \begin{align}
            \overline{u}(x) =  \lim_{\rho \to 0^+}  \dashint_{B^g_{\rho}(x) \cap \lbrace u\leq  s\rbrace} u d\mu_g \leq s, 
        \end{align}
        and thus \(\overline{u}(x) = s\). By Corollary \ref{corollary: Federer's structure Theorem} we know that \(\haus_g^{n-1}\)-a.e.\,point in \(\partial^*\lbrace u >s\rbrace\) belongs to \(\lbrace u > s\rbrace^{{1}/{2}}\), hence \(\overline{u}(x) = s\) for \(\haus^{n-1}_g\)-a.e. \(x\in \partial^*\lbrace u  > s\rbrace \setminus S_u.\)
    \end{proof}

    Theorem \ref{theorem: federer vol'pert in manifolds} allows us to establish the behavior of a function of bounded variation on any oriented countably rectifiable set contained inside its domain, through its ``inner'' and ``outer'' traces and the restriction of the distributional differential.

\begin{proposition}
\label{proposition: traces on rectifiable sets}
        Let \(\Gamma \subset U\) be a countably rectifiable set and \(\nu: \Gamma \to T^*M\) an orientation. For any function \(u\in\BV_{\loc}(U)\), we define two functions \(u_{\Gamma}^+, u_{\Gamma}^-:\Gamma \to \R \) by assigning 
        \begin{align}
            (u^+_{\Gamma}(x), u^-_{\Gamma}(x)) = 
            \left\lbrace 
            \begin{aligned}
               ( \overline{u}(x), \overline{u}(x)) \quad &\text{if }x \in \Gamma \setminus S_u,\\
                (u^+(x), u^-(x)) \quad &\text{if }x\in \Gamma \cap J_u \text{ and }g(\nu^g_u(x), \nu(x))>0,\\
                (u^-(x),u^+(x)) \quad &\text{if }x\in \Gamma \cap J_u \text{ and }g(\nu^g_u(x), \nu(x))<0,\\
                (0,0) \quad &\text{otherwise.}
            \end{aligned}
            \right.
        \end{align}
        In the above, \(\nu^g_u, u^+,u^-\) are the \(1\)-form and the two functions given by Theorem \ref{theorem: federer vol'pert in manifolds}.\\
        Then, \(u^+_{\Gamma}, u^-_{\Gamma}\) are, respectively, the inner/outer trace of \(u\) on \((\Gamma, \nu)\) in the following sense: at \(\haus_g^{n-1}\)-a.e. point \(x \in \Gamma\) it holds that for any open set \(\Omega \subset U\) such that \(x \in \partial \Omega\), \(\partial \Omega\) is \(\CS^1\) around \(x\) and \(\nu(x)\) coincides with the inner normal form to \(\partial \Omega\) at \(x\) we have 
    \begin{align}
        \label{formula: traces on rectifiable sets}
        \lim_{\rho \rightarrow 0^+} \dashint_{B^g_{\rho}(x) \cap \Omega} \abs{u - u_{\Gamma}^+(x)} d\mu_g = 0
        \quad \text{and} \quad 
        \lim_{\rho \rightarrow 0^+} \dashint_{B^g_{\rho}(x) \setminus \Omega} \abs{u - u^-_{\Gamma}(x)} d\mu_g = 0.
    \end{align}
    Moreover, the restriction of the distributional differential of \(u\) to \(\Gamma\) satisfies
    \begin{align}
        \label{formula: trace of Du on rectifiable sets}
        {D^gu} \resmes \Gamma = \nu(u_{\Gamma}^+ - u_{\Gamma}^-) \haus_g^{n-1}{\resmes} \Gamma.
    \end{align}
    
\end{proposition}

\begin{remark}
    \label{remark: on the definition of traces}
    \hfill
    \begin{enumerate}
        \item Our notion of traces on an oriented countably rectifiable set, as in \eqref{formula: traces on rectifiable sets}, mirrors our definition of approximate jump values in \eqref{formula: approximate jump point}. The same parallel appears in the Euclidean setting: the definition of traces on a countably rectifiable set, as stated in Theorem 3.77 of \cite{ambrosiofuscopallara_BVfunctions_2000}, is based on “half balls”, in the same way as the Euclidean definition of approximate jump values does.
        \item By applying the same argument as in Remark \ref{remark: remark on the definition of jump points}, we conclude that, in Proposition \ref{proposition: traces on rectifiable sets}, it is equivalent to require that \eqref{formula: traces on rectifiable sets} holds at \(\haus^{n-1}_g\)-a.e. point \(x \in \Gamma\) for at least one set \(\Omega\) meeting those assumptions.
    \end{enumerate}
    
\end{remark}

\begin{proof}[Proof of Proposition \ref{proposition: traces on rectifiable sets}]
    Since \(S_u \setminus J_u\) has zero \(\haus_g^{n-1}\)-measure by Theorem \ref{theorem: federer vol'pert in manifolds}, the way \(u^+_\Gamma\) and \(u^-_\Gamma\) are defined in \(\Gamma \cap (S_u\setminus J_u)\) does not affect the validity of the inner/outer trace property. On \(\Gamma \setminus S_u\), the definition of approximate limit combined with Proposition \ref{proposition: jump points are points of density 1/2} \((a)\) gives \eqref{formula: traces on rectifiable sets} directly, while for \(\Gamma \cap J_u\) we can observe that both \(\nu_{\lvert \Gamma \cap J_u}\) and \(\nu^g_{u\lvert \Gamma \cap J_u}\) are orientations for this countably rectifiable set by Lemma \ref{lemma: locality of orientations}, so by Remark \ref{remark: uniqueness of orientation for rectifiable sets} the Borel function given by \(\sigma(x)= g(\nu(x), \nu^g_u(x))\) has values in \(\lbrace -1,1\rbrace\) for \(\haus^{n-1}_g\)-a.e. \(x \in J_u \cap \Gamma\) and satisfies 
    \begin{align}
        \nu(x) = \sigma(x)\nu^g_u(x) \quad  \text{for \(\haus_g^{n-1}\)-a.e. }x\in \Gamma \cap J_u.
    \end{align}
   Since \((u^+(x),u^-(x), \nu^g_u(x))\) is a jump triple at \(x\) for every \(x \in J_u\), it follows that for \(\haus^{n-1}_g\)-a.e. \(x \in \Gamma \cap J_u\) we have the implications
    \begin{align}
        \sigma(x) = \left\lbrace
            \begin{aligned}
                1 &\Rightarrow (u^+(x) ,u^-(x), \nu(x)) \text{ is a jump triple at }x,\\ 
                -1 &\Rightarrow (u^-(x) ,u^+(x), \nu(x)) \text{ is a jump triple at }x.\\ 
            \end{aligned}
        \right.
    \end{align} 
    Then, \eqref{formula: traces on rectifiable sets} is valid at \(\haus^{n-1}_g\)-a.e. \(x \in \Gamma\), just as we claimed. To study the trace of \(D^gu\), observe that by Theorem \ref{theorem: federer vol'pert in manifolds} \((c)\) and the definition of \(u^+, u^-\) we have that
    \begin{align}
        \nu(u^+_\Gamma - u^-_{\Gamma})\haus_g^{n-1} \resmes \Gamma 
        =
        \nu^g_u(u^+-u^-) \haus_g^{n-1} \resmes \Gamma \cap J_u
        = 
        {D^g u} \resmes \Gamma \cap J_u.
    \end{align}
    Since \(\Gamma\) is \(\sigma\)-finite with respect to \(\haus_g^{n-1}\), Lemma 3.76 of \cite{ambrosiofuscopallara_BVfunctions_2000} shows that
    \[
    \abs{D^g u}(\Gamma \setminus J_u) = \abs{D^gu}(\Gamma \setminus S_u) = 0, 
    \]
    which allows us to conclude that \eqref{formula: trace of Du on rectifiable sets} is valid. While it is true that Lemma 3.76 of \cite{ambrosiofuscopallara_BVfunctions_2000} is only stated for \((\R^n, \delta)\), its content remains valid in our setting as well. In fact, the proof of this lemma only relies on the coarea formula and Fubini's theorem, which are available to us.
\end{proof}

When considering the traces of a function of bounded variation on the essential boundary of a set of finite perimeter, we can check the validity of the condition \eqref{formula: traces on rectifiable sets} with the set itself in place of regular open sets.

\begin{corollary}
    \label{corollary: traces on boundaries}
    Let \(E \subset M\) be a set with finite perimeter in \(U\) and \(\nu^{g}_{\partial^*E}\) the orientation for \(\partial^*E\cap U\) given by Theorem \ref{theorem: De Giorgi theorem}. For any function \(u \in \BV_{\loc}(U)\), let \(u^+_{\partial^*E}, u^-_{\partial^*E}\) be 
    the inner/outer traces of \(u\) on \((\partial^*E\cap U,\nu^g_{\partial^*E})\) given by Proposition \ref{proposition: traces on rectifiable sets}.
    Then, it holds at \(\haus^{n-1}_g\)-a.e. point \(x \in \partial^*E \cap U\) that 
    \begin{align}
        \label{formula: traces on boundaries}
        \lim_{\rho \rightarrow 0^+} \dashint_{B^g_{\rho}(x) \cap E} \abs{u - u_{\partial^*E}^+(x)} d\mu_g = 0
        \quad \text{and} \quad 
        \lim_{\rho \rightarrow 0^+} \dashint_{B^g_{\rho}(x) \setminus E} \abs{u - u^-_{\partial^*E}(x)} d\mu_g = 0.
    \end{align}
     Conversely, if any two functions \(f^+, f^- : \partial^*E \cap U \to \R\) satisfy \eqref{formula: traces on boundaries} for \(\haus^{n-1}_g\)-a.e. point in \(\partial^*E \cap U\), then \(f^{\pm}(x) =u^\pm_{\partial^*E}(x) \) for \(\haus^{n-1}_g\)-a.e. \(x \in \partial^*E \cap U\).
\end{corollary}

\begin{proof}
    Put \(\Gamma = \partial^*E\cap U\) and \(\nu = \nu^g_{\partial^*E}\), \Cref{theorem: De Giorgi theorem} shows that \((\Gamma, \nu)\) is an oriented countably rectifiable set. Let \((\chi_E)^\pm_{\Gamma}\) be the traces of \(\chi_E\) on \((\Gamma, \nu)\), we claim that  \(((\chi_E)^+_{\Gamma}(x), (\chi_E)^-_{\Gamma}(x)) = (1,0)\) at \(\haus_g^{n-1}\)-a.e. \(x \in \Gamma\). In fact, we can combine \eqref{formula: De Giorgi theorem} and \eqref{formula: trace of Du on rectifiable sets} to see that
    \begin{align}
        D^g\chi_E \resmes U 
        =
        \nu^g_{\chi_E \lvert U} \haus^{n-1}_g \resmes \Gamma
        =
        D^g\chi_E \resmes \Gamma 
         =
        \nu^g_{\chi_E \lvert U} ((\chi_E)^+_{\Gamma} - (\chi_E)^-_{\Gamma}) \haus^{n-1}_g \resmes \Gamma,
    \end{align}
    which is only possible if \(((\chi_E)^+_{\Gamma}(x), (\chi_E)^-_{\Gamma}(x)) = (1,0)\) at \(\haus_g^{n-1}\)-a.e. \(x \in \Gamma\) since \(\abs{(\chi_E)^\pm_{\Gamma}}\leq 1\). As a consequence, we get that \(\haus^{n-1}_g\)-a.e. point \(x \in \Gamma\) is an approximate jump point for \(\chi_E\) with jump triple \((1,0, \nu(x))\), thus it is sufficient to prove that \eqref{formula: traces on boundaries} holds at all of these points for which also \eqref{formula: traces on rectifiable sets} holds. 
    Fix then a point \(x \in \Gamma\) which is an approximate jump point for \(\chi_E\) with jump triple \((1,0, \nu(x))\) and for which \eqref{formula: traces on rectifiable sets} holds. From Proposition \ref{proposition: jump points are points of density 1/2} \((b)\) we get that \(x \in E^{1/2}\) and from its proof we can also deduce that for any open set \(\Omega \subset U\) such that \(x \in \partial \Omega\), \(\partial \Omega\) is \(\CS^1\) around \(x\) and \(\nu(x)\) coincides with the inner normal form to \(\partial \Omega\) at \(x\), we have
    \begin{align}
    \label{proof: proof of boundary traces 1}
        \lim_{\rho \to 0^+} \frac{\mu_g({(B^g_{\rho}(x) \setminus \Omega) \cap E)}}{\mu_g(B^g_{\rho}(x) \cap \Omega)} =0,
        \quad
         \lim_{\rho \to 0^+} \frac{\mu_g((B^g_{\rho}(x) \cap \Omega)\setminus E)}{\mu_g(B^g_{\rho}(x) \cap \Omega)  }=0.
    \end{align}
    For any such \(\Omega\), we can write
    \begin{align}
        &\int_{B^g_{\rho}(x)\cap E} \abs{u -u_{\Gamma}^+(x)} d\mu_g
        =
        \int_{B^g_{\rho}(x)\cap \Omega \cap E} \abs{u -u_{\Gamma}^+(x)} d\mu_g
        +
        \int_{(B^g_{\rho}(x) \setminus \Omega) \cap E } \abs{u -u_{\Gamma}^+(x)} d\mu_g
        \\
        \leq &
        \int_{B^g_{\rho}(x)\cap \Omega} \abs{u -u_{\Gamma}^+(x)} d\mu_g 
        +
        \int_{B^g_{\rho}(x) \setminus \Omega} \abs{u -u_{\Gamma}^-(x)} d\mu_g
        + 
        \abs{u^+_\Gamma(x) - u^-_\Gamma(x)} \mu_g({(B^g_{\rho}(x) \setminus \Omega) \cap E }). \label{proof: proof of boundary traces 2}
    \end{align}
    Since \(x \in E^{1/2} \cap \Omega^{1/2}\), see \Cref{proposition: jump points are points of density 1/2} \((a)\), it holds that
    \begin{align}
        \lim_{\rho \to 0^+} \frac{\mu_g({B^g_{\rho}(x)\cap \Omega})}{\mu_g({B^g_{\rho}(x)\cap E})}
        =
        \lim_{\rho \to 0^+} \frac{\mu_g({B^g_{\rho}(x)\setminus \Omega)}}{\mu_g({B^g_{\rho}(x)\cap E})} 
        = 1,
    \end{align}
    so by combining \eqref{formula: traces on rectifiable sets} and \eqref{proof: proof of boundary traces 1} with \eqref{proof: proof of boundary traces 2} we obtain
    \begin{align}
        &\limsup_{\rho \to 0^+}\dashint_{B^g_{\rho}(x)\cap E} \abs{u -u_{\Gamma}^+(x)} d\mu_g
        \leq 
        \limsup_{\rho \to 0^+} \dashint_{B^g_{\rho}(x)\cap \Omega} \abs{u -u_{\Gamma}^+(x)} d\mu_g
        \\
        +&
        \limsup_{\rho \to 0^+} \dashint_{B^g_{\rho}(x) \setminus \Omega} \abs{u -u_{\Gamma}^-(x)} d\mu_g
        + 
        \abs{u^+_\Gamma(x) - u^-_\Gamma(x)}\limsup_{\rho \to 0^+} \frac{\mu_g({(B^g_{\rho}(x) \setminus \Omega) \cap E })}{\mu_g({B^g_\rho(x) \cap \Omega})}
        = 0.
    \end{align}
    An analogous computation can be carried out for the outer trace of \(u\) in \(x\) as well, which allows us to conclude that \eqref{formula: traces on boundaries} holds at \(x\). By inverting the roles of \(E\) and \(\Omega\), it also follows that \eqref{formula: traces on boundaries} implies \eqref{formula: traces on rectifiable sets} and thus \(f^{\pm}(x) =u^\pm_{\partial^*E}(x) \) for \(\haus^{n-1}_g\)-a.e. \(x \in \partial^*E \cap U\).
\end{proof}

    Another important consequence of Theorem \ref{theorem: federer vol'pert in manifolds} is that we can further refine the approximately continuous representative of a function of bounded variation in order to obtain another representative, known as the precise representative, which also captures the local behavior of \(u\) on (almost all of) the approximate discontinuity set \(S_u\).

\begin{definition}
\label{definition: precise representative}
    For any \(u \in \BV_{\loc}(U)\), the precise representative of \(u\) is the Borel function \(u^*\) defined on \(U \setminus (S_u \setminus J_u)\) by
   \begin{equation}
     u^*(x) =  \left\{
        \begin{aligned}
        &\overline{u}(x) \quad &\text{if }x\in U \setminus S_u, \\
        &\frac{u^+(x) + u^-(x)}{2} \quad &\text{if }x\in J_u.\\
        \end{aligned}
      \right.
    \end{equation}
In the above, the functions \(u^+, u^-\) are given by Theorem \ref{theorem: federer vol'pert in manifolds}. Note how Proposition \ref{proposition: basic properties of approximate limit points} \((c)\) and Proposition \ref{proposition: basic properties of approximate jump points} \((c)\) ensure that \(u^*\) does not depend on the metric used to define it.
\end{definition}

We can improve the approximation result of Proposition \ref{proposition: smooth approximation of BV functions} to obtain a sequence of smooth functions which, in addition to the already established properties, converges to the precise representative in its domain of definition.  

\begin{proposition}
    \label{proposition: precise smooth approximation of BV functions}
    Let \(U \subset M\) be an open set, for any function \(u \in \BV(U,g)\) there exists a sequence of functions \(\psi_k \in \CS^{\infty}(U)\) such that \(\psi_k \to u\) strictly in \(\BV(U,g)\) and \(\psi_k \to u^*\) pointwise in \(U \setminus (S_u\setminus J_u)\). Moreover, if \(u \in L^\infty(U)\), then \(\norm{\psi_k}_{L^{\infty}(U)} \leq 4\norm{u}_{L^{\infty}(U)}\) for all \(k \in \N\).
\end{proposition}
\begin{proof}
    We make a preliminary observation: if \(\eta \in \CS^1_c(U)\), then \(\eta u \in \BV(U,g)\) by Lemma \ref{lemma: basic properties of BV functions} \((b)\) and using the continuity of \(\eta\) it is straightforward to check that 
    \begin{align}
        U \setminus (S_u \setminus J_u ) \subset U \setminus (S_{\eta u} \setminus J_{\eta u} )
        \quad \text{and} \quad (\eta u)^*(x) = \eta(x) u^*(x) \quad \text{for all }x\in U \setminus(S_u \setminus J_u).
    \end{align}
    In order to prove our claim we need to reexamine the proof of Proposition \ref{proposition: smooth approximation of BV functions}, so let \(U \subset \R^n\) be an open set and \(g\) a continuous Riemannian metric on \(U\) that is \(\lambda\)-close to the Euclidean metric, for some \(\lambda >0\). In the proof of Proposition \ref{proposition: smooth approximation of BV functions}, we used Theorem 3.9 of \cite{ambrosiofuscopallara_BVfunctions_2000} to find a sequence of functions \(\psi_k \in \CS^{\infty}(U)\) converging strictly to \(u\) in \(\BV(U, \delta)\), then showed that \(\psi_k \to u\) strictly in \(\BV(U,g)\). To construct the functions \(\psi_k\), the authors take a family of smooth mollifiers \(\lbrace \rho_{\varepsilon} \rbrace_{\varepsilon >0}\) and a partition of unity \(\lbrace \eta_i\rbrace_{i \in \N}\) for \(U\) subordinated to a locally finite covering \(\lbrace U_i\rbrace_{i \in \N}\) of \(U\) in open sets \(U_i \subset \subset U\), such that any point in \(U\) belongs to at most \(4\)  sets. Then, for any fixed \(k\in \N\) they carefully choose a family of parameters \(\lbrace\varepsilon_{i,k}\rbrace_{i \in \N}\) with 
    \begin{align}
        \varepsilon_{i,k} \to 0^+ \quad \text{as }k\to \infty,
    \end{align}
    and define \(\psi_k\) as a sum of convolved functions
    \begin{align}
        \psi_k = \sum_{i = 1}^\infty (\eta_iu) *\rho_{\varepsilon_{i,k}}.
    \end{align}
    Now that we know the structure of the \(\psi_k\), we can prove that \(\psi_k \to u^*\) pointwise in \(U \setminus (S_u \setminus J_u)\). In fact, Corollary 3.80 of \cite{ambrosiofuscopallara_BVfunctions_2000} gives us that
    \begin{align}
        (\eta_iu) *\rho_{\varepsilon_{i,k}}(x) \xrightarrow[k \to \infty]{} (\eta_iu)^*(x) 
        \quad \text{for all }x\in U \setminus(S_{\eta_iu} \setminus J_{\eta_iu}),
    \end{align}
    so our preliminary observation yields 
    \begin{align}
        (\eta_iu) *\rho_{\varepsilon_{i,k}}(x) \xrightarrow[k \to \infty]{} \eta_i(x)u^*(x)  
        \quad \text{for all }x\in U \setminus(S_{u} \setminus J_{u}),
    \end{align}
    and we can conclude that
    \begin{align}
        \psi_k(x) = \sum_{i = 1}^\infty (\eta_iu) *\rho_{\varepsilon_{i,k}} (x)
        \xrightarrow[k \to \infty]{} \sum_{i =1}^{\infty} \eta_i(x)u^*(x)   = u^*(x) 
        \quad \text{for all }x \in  U \setminus(S_{u} \setminus J_{u}).
    \end{align}
    If \(u \in L^{\infty}(U)\), the combination of partition of unity and convolution used to construct the \(\psi_k\) ensures that \(\norm{\psi_k}_{L^{\infty}(U)} \leq 4\norm{u}_{L^{\infty}(U)}\) for all \(k \in \N\). This settles the case \(U \subset \R^n\).\\
    
    For the general case, in the proof of Proposition \ref{proposition: smooth approximation of BV functions} we use a partition of unity argument to construct the \(\psi_k\) from the local approximations of \(u\) that we can find by applying the first case. 
    Again, we can use the preliminary observation to see that if the local approximations for \(u\) converge pointwise to \(u^*\), then the partition of unity argument maintains such convergence. Through the same reasoning, we can also see that if \(u \in L^{\infty}(U)\), then \(\norm{\psi_k}_{L^{\infty}(U)} \leq 4\norm{u}_{L^{\infty}(U)}\) for all \(k \in \N\).
\end{proof}

When \(u = \chi_E\) for a set \(E\) of finite perimeter, we can completely characterize its precise representative through Proposition \ref{proposition: jump points are points of density 1/2}:
\begin{equation}
\label{formula: precise representative for sets of finite perimeter}
     \chi_E^*(x) =  \left\{
        \begin{aligned}
        1 \quad &\text{if }x\in E^1, \\
        \frac{1}{2} \quad &\text{if }x\in J_{\chi_E} \subset E^{1/2},\\
        0\quad &\text{if }x\in E^0.\\
        \end{aligned}
      \right.
\end{equation}
Combining Theorem \ref{theorem: De Giorgi theorem} and Theorem \ref{theorem: federer vol'pert in manifolds}, we can also see that in this case
\begin{align}
    \abs{D^g\chi_E} = \haus_g^{n-1} \resmes \partial^*E = \abs{D^g \chi_E} \resmes J_{\chi_E}.
\end{align}
For more general functions of bounded variation this relation fails. However it is still important to keep track of the restriction of the total variation to the jump set because it often behaves differently than the rest of the total variation. We will see an example of this in Theorem \ref{theorem: chainrule}. Below, we recall a standard decomposition of the total variation measure.

\begin{definition}
    \label{definition: decomposition of total variation measure}
    For any \(u \in \BV_{\loc}(U)\), the jump part of \(\abs{D^gu}\) is the positive Radon measure \(\abs{D^gu}^j\) defined by 
    \begin{align}
    \label{formula: jump part of Du}
        \abs{D^gu}^j 
        =
        \abs{D^gu}\resmes J_u 
        =
        \abs{u^+ - u^-} \haus^{n-1}_g \resmes J_u,
    \end{align}
    and the diffuse part of \(\abs{D^gu}\) is the positive Radon measure \(\abs{D^gu}^d\) defined by
    \begin{align}
    \label{formula: diffuse part of Du}
        \abs{D^g u}^d = \abs{D^g u} \resmes (U \setminus J_u) = \abs{D^g u} - \abs{D^g u}^j  .
    \end{align}
\end{definition}

We end this section with a fundamental tool in the theory of functions of bounded variation: the chain rule formula for Lipschitz functions.

\begin{theorem}
    \label{theorem: chainrule}
    For all functions \(u \in \BV_{\loc}(U)\) and \(f \in \Lip(\R)\), the composition \(f \circ u\) belongs to \(\BV_{\loc}(U)\) and for all \(X \in \Gamma^0_c(TU)\) it holds
    \begin{align}
        \label{formula: chain rule}
       \ip{D^g(f\circ u), X} 
       = 
       \int_U   \nu^g_u(X) f'(\overline{u})d\abs{D^gu}^d + \int_{U \cap J_u}   \nu_u^g(X) (f(u^+)-f(u^-)) d\haus^{n-1}_g.
    \end{align}
    Moreover, the total variation measure of \(f\circ u\) satisfies
    \begin{align}
        \label{formula: chain rule for the diffuse part}
        \abs{D^g (f \circ u)}^d &= \abs{f'(\overline{u})} \abs{D^gu}^d,\\
        \label{formula: chain rule for the jump part}     
        \abs{D^g (f \circ u)}^j &= \abs{f(u^+) - f(u^-)} \haus^{n-1}_g\resmes J_u,
    \end{align}
    and \(g(\nu^g_{f\circ u}(x), \nu^g_u(x)) \in \lbrace -1,1\rbrace \) for \(\abs{D^g (f\circ u)}\)-a.e. \(x \in U\).
\end{theorem}

\begin{remark}
    \label{remark: chain rule is well defined}
    For \(u \in \BV_{\loc}(U)\) and \(f \in \Lip(\R)\) the expression \(f'(\overline{u})\abs{D^gu}^d\) is well defined. In fact, if we call \(N_f \subset \R \) the set of points where \(f'(s)\) does not exist, we can use Theorem \ref{theorem: coarea formula}, Theorem \ref{theorem: De Giorgi theorem}, \(\haus^{n-1}_g(S_u \setminus J_u) = 0\), \eqref{formula: u = s on level sets} and \(\Leb^1(N_f)=0\) to show that for all \(W \subset \subset U\) we have
    \begin{align}
        \abs{D^gu}^d(\lbrace \overline{u} \in N_f\rbrace \cap W)
        &=
        \abs{D^gu}((\lbrace \overline{u} \in N_f\rbrace \cap W) \setminus J_u)
        \\
        &=
        \int_{\R} \Per_g(\lbrace u > t\rbrace,((\lbrace \overline{u} \in N_f\rbrace \cap W) \setminus J_u) )dt
        \\
        &=
        \int_{\R} \haus^{n-1}_g((\partial^*\lbrace u > t\rbrace \setminus S_u) \cap (\lbrace \overline{u} \in N_f\rbrace \cap W))dt
        \\
        &=
        \int_{N_f} \haus^{n-1}_g(\partial^*\lbrace u > t\rbrace \cap\lbrace \overline{u} = t \rbrace \cap W )dt = 0.
    \end{align}
    Then, \(\abs{D^gu}^d(\lbrace \overline{u} \in N_f\rbrace)=0\) and we can simply extend \(f'(\overline{u})\) arbitrarily to \(\lbrace \overline{u}\in N_f\rbrace\).
\end{remark}

\begin{proof}[Proof of Theorem \ref{theorem: chainrule}]
Put \(w = f \circ u\), clearly \(w \in L^1_{\loc}(U)\) and to check that \(w \in \BV(W,g)\) for any \(W \subset \subset U\) we can use Proposition \ref{proposition: smooth approximation of BV functions} to find a sequence of functions \(\psi_k \in \CS^{\infty}(W)\) which converge strictly to \(u\) in \(\BV(W,g)\). Then, compositions \(f \circ \psi_k \in \Lip_{\loc}(W)\) converge to \(w\) in \(L^1(W)\) and we can use \eqref{formula: total variation via relaxation is equal to distributional total variation} to see that \(w\in \BV(W,g)\):
\begin{align}
    \abs{D^gw}(W)
    \leq
    \liminf_{k \to \infty} \int_W \abs{d(f \circ \psi_k)}_gd\mu_g
    \leq
    \Lip(f) \lim_{k \to \infty} \int_W \abs{d\psi_k}_gd\mu_g 
    =
    \Lip(f)\abs{D^gu}(W).
\end{align}
Moreover, we also find that for all \(W \subset \subset U\) we have
\begin{align}
\label{proof: proof of chain rule step 0}
    \abs{D^g w}(W) \leq \Lip(f) \abs{D^gu}(W).
\end{align}
Since \eqref{formula: chain rule} can be reduced to a local identity via a partition of unity argument, it is enough to prove it when \(U \subset \R^n\) is a bounded set, \(g\) is a continuous Riemannian metric on \(U\) that is \(\lambda\)-close to the Euclidean metric, for some \(\lambda >0\), and \(u \in \BV(U,g)\). From Remark \ref{remark: independence of BV loc} we know that \(u \in \BV(U, \delta)\), so we can use Theorem 3.99 in \cite{ambrosiofuscopallara_BVfunctions_2000} to show that for all \(Y \in \Gamma^0_c(TU)\) 
\begin{align}
    \ip{D^\delta w, Y}
    = 
    \int_U   \nu^\delta_u(Y) f'(\overline{u})d\abs{D^\delta u}^d + \int_{U \cap J_u}   \nu_u^\delta(Y) (f(u^+)-f(u^-)) d\haus^{n-1}_\delta.
\end{align}
Recall that by Proposition \ref{proposition: basic properties of approximate limit points} \((c)\) and Proposition \ref{proposition: basic properties of approximate jump points} \((c)\) neither \(\overline{u}\), nor \(u^+, u^-\) or \(J_u\) depend on the metric that is used to compute them.
Then, put \(\theta = d\mu_g/d\mu_\delta\), by applying in this order \eqref{formula: change of variable for distributional differential 2}, 
\eqref{formula: comparison for total variation measures} and \eqref{formula: change of variables for haus n-1} we obtain that for all \(X \in \Gamma^0_c(TU)\) it holds
\begin{align}
    \ip{D^g w, X}
    &= 
    \ip{D^\delta w, \theta X}
    \\
    &=
    \int_U   \nu^\delta_u(\theta X) f'(\overline{u})d\abs{D^\delta u}^d + \int_{U \cap J_u}   \nu_u^\delta(\theta X) (f(u^+)-f(u^-)) d\haus^{n-1}_\delta
    \\
    &=
    \int_U   \nu^g_u(X) f'(\overline{u})d\abs{D^g u}^d + \int_{U \cap J_u}   \nu_u^g(X) (f(u^+)-f(u^-)) d\haus^{n-1}_g.
\end{align}
Having established \eqref{formula: chain rule}, we can use the uniqueness part of Theorem \ref{theorem: vector riesz theorem} to find that
\begin{align}
\label{proof: chain rule proof step 1}
    \abs{D^g w} = \abs{f'(\overline{u})} \abs{D^g u}^d + \abs{f(u^+)-f(u^-)} \haus^{n-1}_g \resmes J_u.
\end{align}
By combining Proposition \ref{proposition: basic properties of approximate limit points} \((b)\) and Theorem \ref{theorem: federer vol'pert in manifolds}, we get that 
\begin{align}
    \haus^{n-1}_g(J_w \setminus J_u) 
    \leq 
    \haus_g^{n-1}(S_w \setminus J_u) 
    \leq
    \haus^{n-1}_g(S_u \setminus J_u) = 0, 
\end{align}
so from Proposition \ref{proposition: basic properties of approximate jump points} \((b)\) we can deduce that 
\begin{align}
    \abs{D^gw}^j 
    =
    \abs{w^+ - w^-} \haus^{n-1}_g \resmes J_w \cap J_u
    = 
    \abs{f(u^+) - f(u^-)} \haus^{n-1}_g \resmes J_w \cap J_u.
\end{align}
Since \(f(u^+) = f(u^-)\) on \(J_u \setminus J_w\), this is equivalent to \eqref{formula: chain rule for the jump part} and thus \eqref{formula: chain rule for the diffuse part} follows from \eqref{proof: chain rule proof step 1}.  Lastly, the uniqueness part of Theorem \ref{theorem: vector riesz theorem} also gives us that
\begin{equation}
    \nu^g_w = 
    \left\lbrace
    \begin{aligned}
        \mathrm{sign}(f'(\overline{u}))\nu^g_u &\quad \text{\(\abs{D^g w}\)-a.e. in \(U \setminus J_u\)},\\
        \mathrm{sign}(f(u^+)- f(u^-)) \nu^g_u &\quad \text{\(\abs{D^g w}\)-a.e. in \(J_u\)}.
    \end{aligned}
    \right.
\end{equation}
so we have that \(g(\nu^g_{f\circ u}(x), \nu^g_u(x)) \in \lbrace -1,1\rbrace \) for \(\abs{D^g w}\)-a.e. \(x \in U\).
\end{proof}

We write \eqref{proof: proof of chain rule step 0} out explicitly, as it will be useful in the next section.

\begin{corollary}
    \label{corollary: total variation estimate for LIP circ BV}
    For all \(f \in \Lip(\R)\) and all \(u \in \BV_{\loc}(U)\) it holds
    \begin{align}
    \label{formula: total variation estimate for LIP circ BV}
        \abs{D^g(f\circ u)} \leq \Lip(f) \abs{D^gu} \quad \text{as measures on }U.
    \end{align}
\end{corollary}

%% file: AnzellottiPair.tex
\section{Anzellotti's pairing measure}

In this section we define Anzellotti's pairing measure and recover key results on  it from \cite{Crasta_DeCicco_Anzellotti_pairing_theory_and_Gauss_Green}: the coarea formula, the chain rule and the Gauss-Green theorem.

\begin{definition}
\label{definition: Anzellotti pairing}
    Let \(U \subset M\) be an open set. Anzellotti's pairing measure of a vector field \(X \in \dml(U,g)\) and a function \(u \in \BV_{\loc}(U)\) with \(u^* \in L^1_{\loc}(U, \div_g X)\) is the linear operator \((X,D^gu): \CS^1_c(U) \to \R\) defined for any \(\psi \in \CS^1_c(U)\) by
    \begin{align}
        \label{equation: Anzellotti pairing definition}
        \ip{(X, D^gu), \, \psi} = - \int_U u^* \psi d(\div_g X) - \int_U u d\psi(X) d\mu_g. 
    \end{align}
\end{definition}

Anzellotti's pairing measure is a generalization for functions of bounded variation of the measure given by the pairing between the differential of a function and a vector field. In fact, for any vector field \(X \in \dml(U,g)\) and any function \(f \in \CS^1_c(U)\) we can use the definition of distributional divergence to see that for all \(\psi \in \CS^1_c(U)\) it holds
\begin{align}
\label{formula: Anzellotti pairing for regular functions}
    \ip{(X, D^gf), \psi} 
    =
    - \int_U f \psi d(\div_g X) - \int_U  \left(d(f\psi) -\psi df\right)(X) d\mu_g 
    = \int_U \psi df(X) d\mu_g.
\end{align}
On the other hand, if \(X \in \T(U,g)\) any function \(u \in \BV_{\loc}(U)\) satisfies \(u^* \in L^1_{\loc}(U, \div_gX)\) since \(\abs{\div_gX}\ll\mu_g\), and we can use \eqref{formula: Leibniz for Lip + test fields}, the definition of distributional differential, and \eqref{formula: representation for Du} to see that for all \(\psi \in \CS^1_c(U)\) it holds 
\begin{align}
\label{formula: Anzellotti pairing for regular vector fields}
    \ip{(X, D^g u), \psi} 
    = 
    -\int_U u \div_g(\psi X) d\mu_g 
    =
    \ip{D^gu, \psi X} 
    =
    \int_U \psi\nu_u^g(X) d\abs{D^gu}.
\end{align}

In both of these cases Anzellotti's pairing measure can be extended via Lemma \ref{lemma: extension lemma for linear operators} to a continuous linear operator on \(\CS^0_c(U)\), so it can be identified with a Radon measure on \(U\) by Theorem \ref{theorem: standard riesz theorem}, hence justifying the name. This remains true even without the additional regularity assumptions on \(u\) or \(X\), as we will see in Lemma \ref{lemma: Anzellotti pairing is a measure}.

\begin{remark}
    \label{remark: easier definition of Anzellotti pairing}
    Other definitions of Anzellotti's pairing measure present in the literature, see Anzellotti's original article \cite{Anzellotti_pairing_between_measures_and_bounded_functions} and \cite{dm_conservation_laws_chen_frid}, require that \(u\in\BV_{\loc}(U) \cap L^{\infty}_{\loc}(U)\). These definitions are included in the one we follow, which is based on \cite{Crasta_DeCicco_Anzellotti_pairing_theory_and_Gauss_Green}, because if \(u\in\BV_{\loc}(U)\) satisfies \(\norm{u}_{L^{\infty}(W)} \leq C\) on an open set \(W \subset \subset U\), then by definition its precise representative also satisfies
    \begin{align}
        \abs{u^*} \leq C \quad \text{on }W \setminus(S_u \setminus J_u).
    \end{align}
    By Theorem \ref{theorem: federer vol'pert in manifolds}, \(u^*\) is bounded at \(\haus^{n-1}_g\)-a.e.\,point in \(W\). Hence, for every \(X\in \dml(U,g)\) we have \(u^*\in L^{\infty}(W,\div_g X)\), because Proposition \ref{proposition: structure of div measure} implies that \(|\div_g X| \ll \haus^{n-1}_g\).
\end{remark}

For most of our results involving Anzellotti's pairing measure, their proof involves two steps: first, we prove the result for \(X \in \dml(U,g)\) and \(u \in \BV_{\loc}(U)\cap L^{\infty}_{\loc}(U)\), then extend it to all \(u \in \BV_{\loc}(U)\) with \(u^* \in L^1_{\loc}(U, \div_gX)\) by approximating \(u\) with its truncated functions \(T_k(u)\). The truncation functions \(T_k: \R \to \R\) are defined for all \(k \in \N\) by assigning  
\begin{equation}
           T_k(s) = \left \lbrace
           \begin{aligned}
                k \quad &\text{if }s\geq k,\\
                s \quad &\text{if } -k \leq s \leq k,\\
                -k \quad &\text{if }s\leq -k.\\
           \end{aligned}
           \right.
\end{equation}
They are bounded and nondecreasing \(1\)-Lipschitz functions, so \(T_k(u) \in \BV_{\loc}(U) \cap L^{\infty}(U)\) by Theorem \ref{theorem: chainrule} and by Remark \ref{remark: easier definition of Anzellotti pairing} the pairing \((X, D^g T_k (u))\) is well defined for any vector field \(X \in \dml(U,g)\). In the lemma below we collect the properties of this approximation.

\begin{lemma}
    \label{lemma: truncation functions}
    Let \(U \subset M\) be an open set, \(X \in \dml(U,g)\) a vector field and \(u \in \BV_{\loc}(U)\) a function with \(u^*\in L^1_{\loc}(U, \div_gX)\). Then \(T_k(u) \in \BV_{\loc}(U) \cap L^{\infty}(U)\) for all \(k \in \N\), their precise representatives \(T_k(u)^*\) converge pointwise to the precise representative \(u^*\) on \(U \setminus (S_u\setminus J_u)\) and for all \(\psi \in \CS^1_c(U)\) we have that 
    \begin{align}
    \label{formula: convergence of truncated anzellotti pairings}
       \lim_{k \to \infty} \ip{(X, D^g T_k(u)), \psi}  
       = 
       \ip{(X, D^gu), \psi}.
    \end{align}
    Moreover, the following estimate on the total variation measures of the \(T_k(u)\) holds for all \(k \in \N\)
    \begin{align}
        \abs{D^gT_k(u)} \leq \abs{D^gu} \quad \text{as measures on } U.
    \end{align}
\end{lemma}

\begin{proof}
    The \(T_k\) are all nondecreasing \(1\)-Lipschitz functions, so for all \(k \in \N\) we use Theorem \ref{theorem: chainrule} to see that \(T_k(u) \in \BV_{\loc}(U) \cap L^{\infty}(U)\) and Corollary \ref{corollary: total variation estimate for LIP circ BV} to get
     \begin{align}
         \abs{D^g T_k(u)} \leq \abs{D^g u} \quad \text{as measures on }U.
     \end{align}
    For \(x \in U \setminus S_u\), we can apply Proposition \ref{proposition: basic properties of approximate limit points} \((b)\) to find that \(x \in U \setminus S_{T_k(u)}\) and
    \begin{align}
        T_k(u)^*(x) = T_k(\overline{u}(x)), 
    \end{align}
    which implies 
    \begin{align}
        \abs{T_k(u)^*(x)}\leq \abs{u^*(x)}
        \quad \text{and} \quad
        T_k (u)^*(x) \to \overline{u}(x) = u^*(x).
    \end{align}
    Moreover, for \(x \in J_u\) we can apply Proposition \ref{proposition: basic properties of approximate jump points} \((b)\) to find that \(x \in U \setminus (S_{T_k(u)} \setminus J_{T_k(u)})  \) and
    \begin{align}
        T_k(u)^*(x) = \frac{T_k(u^+(x))+T_k(u^-(x))}{2},
    \end{align}
    which implies
    \begin{align}
        T_k(u)^*(x) \to \frac{u^+(x) + u^-(x)}{2} = u^*(x).
    \end{align}
    We have shown that \(\abs{T_k(u)^*} \leq \abs{u^*}\) and \(T_k(u)^* \to u^*\) pointwise on \(U\setminus (S_u \setminus J_u)\), hence \(\haus_g^{n-1}\)-a.e. on \(U\) by Theorem \ref{theorem: federer vol'pert in manifolds}. Since \(u^*\in L^1_{\loc}(U, \div_gX)\), for any \(\psi \in \CS^1_c(U)\) we can use the dominated convergence theorem to obtain 
    \begin{align}
        \lim_{k \to \infty} \int_U T_k(u)^* \psi d(\div_g X)  
        =
         \int_U u^* \psi d(\div_g X).
    \end{align}
    Since \(T_k(u)\to u\) in \(L^1_{\loc}(U)\), we can conclude that for any function \(\psi \in \CS^1_c(U)\) we have
     \begin{align}
        \lim_{k \to \infty} {\ip{(X, D^gT_k(u)), \, \psi}} 
        =
       {\ip{(X, D^gu), \, \psi}}.
    \end{align}
\end{proof}

 We now have the tools to show that Anzellotti’s pairing measure is indeed a Radon measure. 
 
\begin{lemma}
\label{lemma: Anzellotti pairing is a measure}
    Let \(U \subset M\) be an open set,  \(X \in \dml(U,g)\) a vector field and \(u \in \BV_{\loc}(U)\) a function with \(u^* \in L^1_{\loc}(U, \div_g X)\). For all functions \(\psi \in \CS^1_c(U)\) we have 
    \begin{align}
    \label{formula: estimate for anzellotti pairing operator}
        \abs{\ip{(X, D^gu), \, \psi}} \leq \norm{\psi}_{L^{\infty}(W)} \norm{X}_{L^{\infty}(TW, g)}  \abs{D^gu}(W),
    \end{align}
    for all \(W \subset \subset U\) such that \(\supp \psi \subset W\).
    In particular, \((X, D^gu)\) extends to a continuous linear operator on \(\CS^0_c(U)\) and its associated Radon measure, still denoted by \((X, D^gu)\), is absolutely continuous with respect to \(\abs{D^g u}\) and for all open sets \(W \subset \subset U\) it satisfies 
    \begin{align}
    \label{formula: estimate for anzellotti pairing measure}
        \abs{(X, D^gu)} \leq \norm{X}_{L^{\infty}(TW, g)} \abs{D^gu} \quad \text{as measures on \(W\)}.
    \end{align}
\end{lemma}

\begin{proof}
    First, we prove the lemma in the case that \(u \in \BV_{\loc}(U) \cap L^{\infty}_{\loc}(U)\), then extend it to functions \(u \in \BV_{\loc}(U)\) with \(u^* \in L^1_{\loc}(U, \div_g X)\) by approximation.\\
    Suppose then that \(u \in \BV_{\loc}(U) \cap L^{\infty}_{\loc}(U)\) and fix a function \(\psi \in \CS^1_c(U)\) and an open set \(W \subset \subset U\) such that \(\supp \psi \subset W\). We can use Proposition \ref{proposition: precise smooth approximation of BV functions} to find a sequence of functions \(f_k \in \CS^\infty(W)\) that converge strictly to \(u\) in \(\BV(W,g)\) and satisfy
    \begin{align}
            f_k \to u^* \quad \haus_g^{n-1}\text{-a.e. in }W
            \quad 
            \text{and}
            \quad
            \norm{f_k}_{L^{\infty}(W)} \leq 4\norm{u}_{L^{\infty}(W)}.
    \end{align}
    From \eqref{formula: Anzellotti pairing for regular functions}, we know that the Anzellotti pairings of \(X\) and the \(f_k\) satisfy
    \begin{align}
        \ip{(X, D^g f_k), \psi} 
        =
        \int_W \psi df_k(X)d\mu_g,
    \end{align}
    which we can combine with the strict convergence of \(f_k \to u\) to derive that
    \begin{align}
        \limsup_{k \to \infty} \abs{\ip{(X, D^gf_k), \psi}} 
        \leq
         \norm{\psi X}_{L^\infty(TW,g)} \lim_{k \to \infty} \abs{D^gf_k}(W) 
        \leq
        \norm{\psi}_{L^\infty(W)} \norm{X}_{L^\infty(TW,g)} \abs{D^g u}(W).
    \end{align}
    To proceed, we show that the two integrals which appear in the definition of the pairings \((X, D^gf_k)\) converge to those of \((X, D^gu)\). By Proposition \ref{proposition: structure of div measure} we know that \(\abs{\div_g X} \ll \haus_g^{n-1}\), so the \(f_k\) converge pointwise to \(u^*\) at \(\abs{\div_gX}\)-a.e. point in \(W\) and, since they are continuous functions,  it trivially holds
    \begin{align}
        \norm{f_k}_{L^{\infty}(W, \div_gX)}
        \leq
        \norm{f_k}_{L^{\infty}(W)}
        \leq
        4\norm{u}_{L^{\infty}(W)}.
    \end{align}
    Then, we can use the dominated convergence theorem twice to see that
    \begin{align}
        \lim_{k \to \infty} \int_W f_k \psi d(\div_gX) = \int_W u^*\psi d(\div_g X),
        \quad \text{and} \quad
        \lim_{k \to \infty} \int_W f_k d\psi(X) d\mu_g = \int_W ud\psi(X)d\mu_g,
    \end{align}
    and we can conclude that 
    \begin{align}
        \abs{\ip{(X, D^gu), \, \psi}}
        = 
        \lim_{k \to \infty} \abs{\ip{(X, D^gf_k), \, \psi}} 
        \leq 
        \norm{\psi}_{L^\infty(W)} \norm{X}_{L^\infty(TW,g)} \abs{D^g u}(W).
    \end{align}
    Suppose now that \(u \in \BV_{\loc}(U)\) with \(u^* \in L^1_{\loc}( U, \div_g X)\) and let \(T_k(u) \in \BV_{\loc}(U) \cap L^{\infty}_{\loc}(U)\) be the truncated functions of \(u\) as in Lemma \ref{lemma: truncation functions}. From the lemma we know that
     \begin{align}
         \abs{D^g T_k(u)} \leq \abs{ D^g u} \quad \text{as measures on }U,
     \end{align}
    so we can combine this inequality with the first part of this proof to see that for any test function \(\psi \in \CS^1_c(U)\) and any open set \(W \subset \subset U\) such that \(\supp \psi \subset W\) we have
    \begin{align}
        \abs{\ip{(X, D^gT_k(u)), \, \psi}}
        \leq 
        \norm{\psi}_{L^\infty(W)} \norm{X}_{L^\infty(TW,g)} \abs{D^g u}(W).
    \end{align}
    Through \eqref{formula: convergence of truncated anzellotti pairings}, we can then conclude that for any test function \(\psi \in \CS^1_c(U)\) and any open set \(W \subset \subset U\) such that \(\supp \psi \subset W\) we have
     \begin{align}
        \abs{\ip{(X, D^g u), \, \psi}}
        = 
        \lim_{k \to \infty} \abs{\ip{(X, D^gT_k(u)), \, \psi}} 
        \leq 
        \norm{\psi}_{L^\infty(W)} \norm{X}_{L^\infty(TW,g)} \abs{D^g u}(W).
    \end{align}
\end{proof}

\begin{corollary}
    \label{corollary: truncation converge as measures} 
    Let \(U \subset M\) be an open set, \(X \in \dml(U,g)\) a vector field and \(u \in \BV_{\loc}(U)\) a function with \(u^*\in L^1_{\loc}(U, \div_gX)\). For all \(\psi \in \CS^0_c(U)\) we have that 
    \begin{align}
    \label{formula: improved convergence of truncated anzellotti pairings}
       \lim_{k \to \infty} \ip{(X, D^g T_k(u)), \psi}  
       = 
       \ip{(X, D^gu), \psi}.
    \end{align}
\end{corollary}
\begin{proof}
    It follows from Lemma \ref{lemma: Anzellotti pairing is a measure} that \((X, D^gu)\) is a Radon measure on \(U\) satisfying for all open sets \(W \subset \subset U\)
    \begin{align}
        \abs{(X, D^g T_k(u))}(W) 
        \leq 
        \norm{X}_{L^{\infty}(TW,g)}\abs{D^g T_k(u)}(W) 
        \leq 
        \norm{X}_{L^{\infty}(TW,g)}\abs{D^g u}(W),
    \end{align}
    so we can apply Proposition \ref{proposition: compactness for continuous linear functionals} to find a subsequence \((X, D^g T_{k_l}(u))\) which converges in duality with \(\CS^0_c(U)\) to some continuous linear functional \(T:\CS^0_c(U) \to \R\). Because of \eqref{formula: convergence of truncated anzellotti pairings}, we have \(T=(X, D^g u)\) and, since this procedure can be done for any subsequence of \((X, D^gT_k(u))\), we must also have that the full sequence converges to \((X, D^g u)\).
\end{proof}

Another immediate consequence of Lemma \ref{lemma: Anzellotti pairing is a measure} is a Leibniz-type identity for the divergence of the product of a bounded function of bounded variation with a divergence-measure field.

\begin{corollary}
    \label{corollary: BV times DM is DM}
    Let \(U \subset M\) be an open set. For all vector fields \(X \in \dml(U,g)\) and functions \(u \in \BV_{\loc}(U)\cap L^{\infty}_{\loc}(U)\) the product vector field \(uX\) belongs to \(\dml(U,g)\) and
    \begin{align}
    \label{formula: Leibniz formula for BV times DM}
        \div_g(uX) = u^*\div_g X + (X, D^gu) \quad \text{as measures on }U.
    \end{align}
\end{corollary}

Now we know that the product of a bounded function of bounded variation with a divergence-measure field is a divergence-measure field, so it is natural to ask how the weak normal trace of this product relates to the traces of its factors.

\begin{proposition}
    \label{proposition: trace of BV times DM}
    Let \(U \subset M\) be an open set, \(\Gamma \subset U\) a countably rectifiable set and \(\nu\) an orientation for \(\Gamma\). For all \(X \in \dml(U,g)\) and \(u \in \BV_{\loc}(U)\cap L^{\infty}_{\loc}(U)\), the weak normal traces of the vector field \(uX\in \dml(U,g)\) on \((\Gamma, \nu)\) satisfy
    \begin{align}
    \label{formula: trace of BV times DM}
        [uX, \nu]^\pm_g = u_{\Gamma}^{\pm}[X, \nu]_g^{\pm} 
        \quad \haus_g^{n-1}\text{-a.e. on }\Gamma.
    \end{align}
\end{proposition}
\begin{proof}
    Because of the construction in Remark \ref{remark: extending weak normal trace on countably rectifiable sets}, it is enough to prove \eqref{formula: trace of BV times DM} when \(\Gamma \subset \subset U\). Fix \(X\in \dml(U,g)\) and \(u\in\BV_{\loc}(U)\cap L^{\infty}_{\loc}(U)\), by Corollary \ref{corollary: BV times DM is DM}, it follows that \(uX \in \dml(U,g)\). The argument is organized into three steps which mirror those behind the construction of weak normal traces on countably rectifiable sets. \\

    As a first step, let \(\Omega \subset \subset U\) be an open set with \(\CS^1\)-boundary that is oriented by its inner normal form \(\nu_{\partial \Omega}\). We aim to show that
    \begin{align}
    \label{proof: trace of BV times DM 1}
        [uX, \nu_{\partial \Omega}]_g = u^+_{\partial \Omega} [X, \nu_{\partial \Omega}]_g \quad \haus^{n-1}_g\text{-a.e. on }\partial \Omega.
    \end{align}
    Suppose at first that \(U \subset \R^n\) and \(g\) is a continuous Riemannian metric on \(U\). As we observed in Remark \ref{remark: remark on the definition of jump points}, the standard definition of approximate jump set in \((\R^n, \delta)\) is equivalent to the one of Definition \ref{definition: approximate jump points}, hence the standard definition of \(u^+_{\partial \Omega}\) in \((\R^n, \delta)\) and ours are equivalent. Then, we can apply Proposition 3.1 of \cite{Crasta_DeCicco_Anzellotti_pairing_theory_and_Gauss_Green} to see that for any \(Y \in \dml(U, \delta)\) and any \(v\in \BV_{\loc}(U)\cap L^{\infty}_{\loc}(U)\) we have
    \begin{align}
    \label{proof: trace of BV times DM 1.1}
        [v Y, \nu_{\partial \Omega}]_\delta = v^+_{\partial \Omega} [Y, \nu_{\partial \Omega}]_\delta \quad \haus^{n-1}_\delta\text{-a.e. on }\partial \Omega.
    \end{align}
    Put \(\theta = d\mu_g/d\mu_\delta\), the vector field \(Y = \theta X\) belongs to \(\dml(U, \delta)\) by Lemma \ref{lemma: comparison of divergence measures for different metrics} and the function
    \(u\) to \(\BV_{\loc}(U) \cap L^{\infty}_{\loc}(U)\) by Lemma \ref{lemma: basic properties of BV functions} \((c)\). 
    Using \eqref{proof: existence of trace, change of variable formula} and Proposition \ref{proposition: basic properties of approximate jump points} \((c)\), we can deduce from \eqref{proof: trace of BV times DM 1.1} that 
    \begin{align}
    \label{proof: trace of BV times DM 1.2}
        [u X, \nu_{\partial \Omega}]_g = u^+_{\partial \Omega} [X, \nu_{\partial \Omega}]_g \quad \haus^{n-1}_g\text{-a.e. on }\partial \Omega.
    \end{align}
    In the general case \(U \subset M\), the identity \eqref{proof: trace of BV times DM 1} follows from \eqref{proof: trace of BV times DM 1.2} by inspecting the construction of \([X, \nu_{\partial \Omega}]_g\) done in the proof of Proposition \ref{proposition: existence of weak normal trace}.\\

    For the second step of this proof, let \(\Sigma \subset \subset U\) be an embedded \(\CS^1\)-hypersurface that is orientable and \(\nu\) a continuous orientation for \(\Sigma\). We aim to show that 
    \begin{align}
    \label{proof: trace of BV times DM 2}
        [uX, \nu]_g^\pm = u^{\pm}_\Sigma [X, \nu]^\pm_g \quad \haus^{n-1}_g\text{-a.e. on }\Sigma.
    \end{align}
    Let \(\lbrace \Omega_i^+\rbrace_{i \in \N}\) and \(\lbrace \Omega_i^-\rbrace_{i \in \N}\) be two families of open sets as in Definition \ref{definition: weak normal trace on hypersurfaces}, whose boundaries are oriented by their inner normal forms \(\nu_{\partial \Omega_i^+}, \nu_{\partial \Omega_i^-}\). It follows from the definition of \(u^\pm_{\Sigma}\) that
    \begin{align}
        u^+_\Sigma = u^+_{\partial \Omega_i^+} \quad  \haus^{n-1}_g\text{-a.e. on }\partial \Omega_i^+ \cap \Sigma
        \quad \text{and} \quad 
        u^-_\Sigma = u^+_{\partial \Omega_i^-} \quad  \haus^{n-1}_g\text{-a.e. on }\partial \Omega_i^- \cap \Sigma, 
    \end{align}
    so we can use the first step of this proof to obtain 
    \begin{align}
        &[uX, \nu]_g^+
        = 
        [uX, \nu_{\partial \Omega_i^+}]_g 
        =
        u^+_{\partial \Omega^+_i}[X, \nu_{\partial \Omega_i^+}]_g
        =
        u^+_{\Sigma}[X, \nu]^+_g \quad \haus^{n-1}_g\text{-a.e. on }\partial \Omega_i^+ \cap \Sigma, \\
        &[uX, \nu]_g^-
        = 
        -[uX, \nu_{\partial \Omega_i^-}]_g 
        =
        -u^+_{\partial \Omega^-_i}[X, \nu_{\partial \Omega_i^-}]_g
        =
        u^-_{\Sigma}[X, \nu]^-_g \quad \haus^{n-1}_g\text{-a.e. on }\partial \Omega_i^- \cap \Sigma,
    \end{align}
    and thus conclude that \eqref{proof: trace of BV times DM 2} is valid.\\

    In the third and last step of the proof, let \(\Gamma \subset \subset U\) be a countably rectifiable set and \(\nu\) an orientation for \(\Gamma\). We aim to show that 
    \begin{align}
    \label{proof: trace of BV times DM 3}
        [uX, \nu]_g^\pm = u^{\pm}_\Gamma [X, \nu]^\pm_g \quad \haus^{n-1}_g\text{-a.e. on }\Gamma.
    \end{align}
    If \(\Sigma\) is an embedded \(\CS^1\)-hypersurface that is orientable and \(\nu_{\Sigma}\) a continuous orientation for \(\Sigma\), Proposition \ref{proposition: traces on rectifiable sets} tells us that
    \begin{align}
        u^\pm_\Gamma = u^\pm_\Sigma \quad \text{on }\Gamma \cap \Sigma \cap \lbrace \nu = \nu_{\Sigma}\rbrace 
        \quad \text{and} \quad
        u^\pm_\Gamma = u^\mp_\Sigma \quad \text{on }\Gamma \cap \Sigma \cap \lbrace \nu = -\nu_{\Sigma}\rbrace,
    \end{align}
    so it follows immediately from the second step and Definition \ref{definition: weak normal trace on countably rectifiable sets} that \eqref{proof: trace of BV times DM 3} holds true.
\end{proof}

With the previous proposition, we can describe explicitly the trace on any countably rectifiable set of Anzellotti's pairing measure \((X,D^gu)\) when \(u\) is locally bounded.

\begin{proposition}
\label{proposition: restriction of Anzellotti pairing to countably rectifiable sets}
     Let \(U \subset M\) be an open set, \(\Gamma \subset U\) a countably rectifiable set and \(\nu\) an orientation for \(\Gamma\). For all vector fields \(X \in \dml(U,g)\) and functions \(u \in \BV_{\loc}(U) \cap L^{\infty}_{\loc}(U)\) the restriction of Anzellotti's pairing measure \((X, D^gu)\) to \(\Gamma\) satisfies
   \begin{align}
        \label{formula: restriction of Anzellotti pairing to countably rectifiable sets}
        (X, D^gu) \resmes \Gamma 
        =
        \frac{(u_{\Gamma}^+ -u_{\Gamma}^-)}{2} \left([X, \nu]_g^+ + [X, \nu]_g^-\right)\haus^{n-1}_g \resmes \Gamma.
   \end{align}
\end{proposition} 

\begin{proof}
   From Corollary \ref{corollary: BV times DM is DM} we know that \(uX \in \dml(U,g)\) and 
   \begin{align}
       (X, D^gu) = \div_g(uX) -u^*\div_gX \quad \text{as measures on }U.
   \end{align}
   By definition, the precise representative of \(u\) satisfies 
   \begin{align}
       u^* = \frac{u^+_\Gamma + u^-_\Gamma}{2} \quad \text{\(\haus_g^{n-1}\)-a.e. on }\Gamma, 
   \end{align}
   so we can combine Corollary \ref{corollary: decomposition of divergence across rectifiable set} and Proposition \ref{proposition: trace of BV times DM} to conclude that
   \begin{align}
       (X, D^gu) \resmes \Gamma 
        & =
       \div_g(uX)\resmes \Gamma  - u^*\div_gX\resmes \Gamma  \\
        & = 
       \left(u^+_\Gamma[X, \nu]^+_g-u^-_\Gamma [X, \nu]_g^-\right) \haus_g^{n-1} \resmes \Gamma 
       -
        \frac{(u^+_\Gamma + u^-_\Gamma)}{2}\left([X, \nu]^+_g - [X, \nu]_g^-\right) \haus^{n-1}_g \resmes \Gamma\\
        & = \frac{(u^+_\Gamma - u^-_\Gamma)}{2} \left([X, \nu]^+_g + [X, \nu]_g^-\right) \haus^{n-1}_g \resmes \Gamma.
   \end{align}
\end{proof}

 \begin{remark}
 \label{remark: decomposition of anzellotti pairing is well defined}
     The formula \eqref{formula: restriction of Anzellotti pairing to countably rectifiable sets} does not depend on the chosen orientation \(\nu\) because any two orientations \(\nu, \nu'\) for \(\Gamma\) can only differ in sign at \(\haus^{n-1}_g\)-a.e. point in \(\Gamma\), and if we were to invert the orientation at a point \(x \in \Gamma\), then both \([X, \nu]_g^-(x) + [X, \nu]_g^+(x)\) and \((u_ {\Gamma}^+(x) - u_ {\Gamma}^-(x))\)  would change sign.
 \end{remark}

By retracing the steps of its proof, we can extend to our setting the coarea formula for Anzellotti's pairing measure given in Theorem 4.2 of \cite{Crasta_DeCicco_Anzellotti_pairing_theory_and_Gauss_Green}.

\begin{proposition}
\label{proposition: coarea formula for Anzellotti pairing}
     Let \(U \subset M\) be an open set, \(X \in \dml(U,g)\) a vector field and \(u \in \BV_{\loc}(U)\) a function with \(u^* \in L^1_{\loc}(U, \div_gX)\). For any function \(\psi \in \CS^0_c(U)\) we have
     \begin{align}
     \label{formula: basic coarea formula for Anzellotti pairing}
         \ip{(X, D^gu), \psi} = \int_{\R} \ip{(X, D^g\chi_{\lbrace u >t\rbrace}), \psi} dt.
     \end{align}
     In particular, for any Borel set \(B \subset \subset U\) and any function \(f\in L^1_{\loc}(U, \abs{D^gu})\) it holds
     \begin{align}
     \label{formula: general coarea formula for Anzellotti pairing}
         \int_B fd(X, D^gu) 
         =
         \int_\R \int_B  f d(X, D^g\chi_{\lbrace u >t\rbrace})dt.
     \end{align}
\end{proposition}

Before investigating the chain rule properties of Anzellotti's pairing measure, we verify that the pairing \((X,D^g(f\circ u))\) is well defined whenever \((X,D^gu)\) is well defined and \(f\) is Lipschitz.

\begin{lemma}
    \label{lemma: Lip circ BV è Anzellotti}
    Let \(U \subset M\) be an open set, \(X \in \dml(U,g)\) a vector field and \(u \in \BV_{\loc}(U)\) a function with \(u^* \in L^1_{\loc}(U, \div_g X)\). For all Lipschitz functions \(f: \R \to \R\) Anzellotti's pairing measure \((X, D^g(f\circ u))\) is well defined.
\end{lemma}
\begin{proof}
     We know from Theorem \ref{theorem: chainrule} that \(f(u) \in \BV_{\loc}(U)\), so we only need to prove that \(f(u)^* \in L^1_{\loc}(U, \div_g X)\). By applying Proposition \ref{proposition: basic properties of approximate limit points} \((b)\) and Proposition \ref{proposition: basic properties of approximate jump points} \((b)\) we can see that 
    \begin{align}
      f(u)^*(x) = 
      \left\lbrace 
      \begin{aligned}
          &f(\overline{u}(x)) \quad &\text{if }x \in U \setminus S_u,\\
          &\frac{f(u^+(x)) + f(u^-(x)) }{2} \quad &\text{if }x \in J_u.
      \end{aligned}
      \right.
    \end{align}
  Then, for all \(x \in U \setminus S_u\) we can estimate 
    \begin{align}
      \abs{f(u)^*(x)} 
      =
      \abs{f(u^*(x))}
      \leq
      \abs{f(0)}  + \abs{f({u^*}(x)) -f(0)}
      \leq
      \abs{f(0)} + \Lip(f) \abs{{u^*}(x)},
  \end{align}
  while for all \(x \in J_u\) we can estimate 
    \begin{align}
       &\abs{{f(u)^*(x)}} 
       =
       \abs{\frac{f(u^+(x)) + f(u^-(x)) }{2}}
      \leq 
      \abs{f(0)} + \Lip(f)\frac{\abs{u^+(x)} +\abs{u^-(x)}}{2}
      \\
      &\leq 
      \abs{f(0)} +\Lip(f) \max\lbrace {\abs{u^+(x)},\abs{u^-(x)}}\rbrace
      \leq 
      \abs{f(0)} +\Lip(f) \left(\abs{u^*(x)} + \frac{\abs{u^+(x) - u^-(x)}}{2}\right).
    \end{align}
    In the above, the last inequality follows from
    \begin{align}
        \abs{u^{\pm}(x)} 
        =
        \abs{\frac{u^+(x) + u^-(x)}{2} \pm \frac{u^+(x)-u^-(x)}{2}}
        \leq
        \abs{u^*(x)} + \frac{\abs{u^+(x) - u^-(x)}}{2}.
    \end{align}
    Combining the two pointwise estimates with the fact that \(\abs{\div_g X}(S_u \setminus J_u) =0\), we can see that for any open set \(W \subset \subset U\) we have
    \begin{align}
        \int_W \abs{f(u)^*} d\abs{\div_g X} 
        \leq
        \abs{f(0)}\abs{\div_g X}(W) + \Lip(f)\left(\int_{W} \abs{u^*} + \chi_{J_u}\frac{\abs{u^+ - u^-}}{2} d\abs{\div_g X} \right).
    \end{align}
    We already know from our hypotheses that 
    \begin{align}
        \abs{f(0)}\abs{\div_gX}(W) + \Lip(f)\int_{W} \abs{u^*} d\abs{\div_g X} < +\infty, 
    \end{align}
    and to see that the integral on the jump set is finite we can apply, in this order, Corollary \ref{corollary: decomposition of divergence across rectifiable set}, Theorem \ref{theorem: federer vol'pert in manifolds} \((c)\) and \eqref{formula: L infinity estimate for the weak normal trace on rectifiable sets} on an open set \(W'\) such that \(W \subset \subset W' \subset \subset U\):
    \begin{align}
        &\int_{W \cap J_u} \frac{\abs{u^+ - u^-}}{2} d\abs{\div_g X}
        = 
        \int_{W \cap J_u} \frac{\abs{u^+ - u^-}}{2} \abs{[X,\nu^g_u]^+_g - [X,\nu^g_u]^-_g}d\haus_g^{n-1}\\
        =&
        \frac{1}{2}\int_{W \cap J_u}\abs{[X,\nu^g_u]^+_g - [X,\nu^g_u]^-_g} d\abs{D^gu} 
        \leq \norm{X}_{L^{\infty}(TW',g)} \abs{D^gu}(W \cap J_u) <+\infty.
    \end{align}
    We can then conclude that \(f(u)^* \in L^1_{\loc}(U, \div_g X)\).
\end{proof}

 Whenever the pairing measure \((X, D^gu)\) is well defined, we know from Lemma \ref{lemma: Anzellotti pairing is a measure} that it is absolutely continuous with respect to the total variation of \(u\), so it makes sense to consider a decomposition for \((X,D^gu)\) which mirrors that of \(\abs{D^gu}\) given in Definition \ref{definition: decomposition of total variation measure}.

 \begin{definition}
     \label{definition: decomposition of anzellotti pairing measure}
     Let \(U\subset M\) be an open set, \(X \in \dml(U,g)\) a vector field and \(u \in \BV_{\loc}(U)\) a function with \(u^*\in L^1_{\loc}(U, \div_gX)\). The jump part of \((X, D^gu)\) is the Radon measure \((X, D^gu)^j\) defined by
     \begin{align}
         \label{formula: jump part of (X,Du)}
         (X, D^gu)^j = (X, D^gu) \resmes J_u, 
     \end{align}
     and the diffuse part of \((X,D^g u)\) is the Radon measure \((X,D^gu)^d\) defined by
     \begin{align}
        \label{formula: diffuse part of (X,Du)}
         (X,D^g u)^d = (X,D^gu) \resmes(U \setminus J_u) = (X,D^gu) - (X,D^gu)^j.
     \end{align}
 \end{definition}

If \(u\in \BV_{\loc}(U) \cap L^{\infty}_{\loc}(U)\), we can apply Proposition \ref{proposition: restriction of Anzellotti pairing to countably rectifiable sets} and Theorem \ref{theorem: federer vol'pert in manifolds} to see that 
\begin{align}
    (X, D^gu)^j = \frac{(u^+-u^-)}{2}([X, \nu^g_u]_g^+ + [X,\nu^g_u]_g^-) \haus^{n-1}_g \resmes J_u.
\end{align}
The chain rule for Anzellotti's pairing measure, which we state and prove in the next proposition, will allow us to extend this identity to all \(u \in \BV_{\loc}(U)\) with \(u^* \in L^1_{\loc}(U, \div_gX)\).

\begin{proposition}
    \label{proposition: chain rule for anzellotti pairing}
    Let \(U \subset M\) be an open set, \(X \in \dml(U,g)\) a vector field and \(u \in \BV_{\loc}(U)\) a function with \(u^* \in L^1_{\loc}(U, \div_g X)\). For all Lipschitz functions \(f: \R \to \R\) we have that the pairing \((X, D^g(f\circ u))\) satisfies 
    \begin{align}
        \label{formula: Anzellotti chain rule for the diffuse part}
        (X, D^g(f\circ u))^d &= f'(\overline{u}) (X, D^gu)^d,\\
        \label{formula: Anzellotti chain rule for the jump part}  
        (X, D^g(f\circ u))^j &= \frac{(f(u^+)-f(u^-))}{2} ([X, \nu^g_u]_g^+ + [X, \nu^g_u]_g^-) \haus^{n-1}_g \resmes J_u.
    \end{align}
    In the above \([X, \nu^g_u]_g^\pm\) are the weak normal traces of \(X\) on \((J_u, \nu^g_u)\), where \(\nu^g_u\) is the orientation for \(J_u\) given by Theorem \ref{theorem: federer vol'pert in manifolds}. 
\end{proposition}
\begin{proof}
    We start by proving \eqref{formula: Anzellotti chain rule for the diffuse part}. First we will obtain it under the additional assumption that \(f\) is strictly increasing, then extend it to any Lipschitz function.
    Suppose then that \(f \in \Lip(\R)\) is a strictly increasing function and put \(w = f(u)\), to show that \eqref{formula: Anzellotti chain rule for the diffuse part} is valid we have to prove that for any Borel set \(B \subset \subset U\) we have 
    \begin{align}
        (X, D^g(f\circ u))^d(B) = \int_B f'(\overline{u}) d(X, D^gu)^d.
    \end{align}
     Assume for now that \(B\) is a Borel set satisfying \(B \cap J_w = \emptyset\), through \eqref{formula: general coarea formula for Anzellotti pairing} we can write
    \begin{align}
        (X, D^gw)^d(B)
        = 
        (X, D^gw)(B)
        = 
        \int_{-\infty}^{+\infty} (X, D^g\chi_{\lbrace w > t\rbrace}) (B)dt.
    \end{align}
    Put \(l_{\pm}= \lim_{s\to \pm \infty}f(s)\), the fact that \(\abs{(X, D^g\chi_{\lbrace w > t\rbrace})}\ll \abs{D^g\chi_{\lbrace w > t\rbrace}}\) for a.e. \(t \in \R\) shows that \((X, D^g\chi_{\lbrace w > t\rbrace}) (B) = 0\) for a.e. \(t \notin (l_-,l_+)\). We can combine this with the fact that \(f\) is increasing to obtain 
    \begin{align}
        (X, D^gw)^d(B)
        = 
        \int_{l_-}^{l_+} (X, D^g\chi_{\lbrace w > t\rbrace}) (B)dt
        =
        \int_{l_-}^{l_+} (X, D^g\chi_{\lbrace u > f^{-1}(t)\rbrace}) (B)dt.
    \end{align}
    Since \(f\) is Lipschitz and strictly increasing, we can change variables with \(s = f^{-1}(t)\) and get
    \begin{align}
    \label{proof of chain rule: intermediate step for the diffusion part}
        (X, D^gw)^d(B)
        =
        \int_{-\infty}^{+\infty} (X, D^g\chi_{\lbrace u > s\rbrace}) (B) f'(s)ds.
    \end{align}
    In order to proceed, we need to write the right hand side integral in a more convenient way. We can use that \(\abs{(X, D^g\chi_{\lbrace u > s\rbrace})}\ll \abs{D^g\chi_{\lbrace u > s\rbrace}} = \haus^{n-1}_g \resmes \partial^*\lbrace u > s\rbrace\) for a.e. \(s \in \R\), which follows from a combination of Theorem \ref{theorem: coarea formula}, Theorem \ref{theorem: De Giorgi theorem} and Lemma \ref{lemma: Anzellotti pairing is a measure}, which allows us to apply Lemma \ref{lemma: u = s on level sets} and find that
    \begin{align}
        \overline{u}(x) = s \quad \text{for \((X, D^g\chi_{\lbrace u > s\rbrace})\)-a.e. }x \in U \setminus S_u, \text{ for a.e. }s\in \R.
    \end{align}
    We can use once again that \(f\) is strictly increasing to see that Proposition \ref{proposition: basic properties of approximate jump points} \((b)\) forces \(J_u \subset J_w\), so we have \(B \cap J_u = \emptyset\). We can combine this with \(\haus_g^{n-1}(S_u \setminus J_u) = 0\) to see that
    \begin{align}
         \overline{u}(x) = s \quad \text{for \((X, D^g\chi_{\lbrace u > s\rbrace})\)-a.e. }x \in U \cap B, \text{ for a.e. }s\in \R,
    \end{align}
    then use the coarea formula \eqref{formula: general coarea formula for Anzellotti pairing} for the pairing \((X, D^gu)\) and \(B \cap J_u = \emptyset\) to conclude 
    \begin{align}
        (X, D^gw)^d(B)
        =
        \int_{-\infty}^{+\infty} \int_B f'(\overline{u})d (X, D^g\chi_{\lbrace u > s\rbrace})ds
        = 
        \int_B f'(\overline{u})d(X, D^gu)
        =
        \int_B f'(\overline{u})d(X, D^gu)^d. 
    \end{align}
    We can use \eqref{formula: general coarea formula for Anzellotti pairing} because \(f'(\overline{u}) \chi_{U \setminus S_u}\) is in \(L^1_{\loc}(U, \abs{D^g u})\) as a consequence of Theorem \ref{theorem: chainrule}.
    For a generic Borel set \(B \subset \subset U\), the set \(B \setminus J_w\) is still Borel because \(J_w\) is a Borel set by Proposition \ref{proposition: basic properties of approximate jump points} \((a)\), so we can use the definition of \((X, D^gw)^d\) and the previous case to find
    \begin{align}
        (X, D^gw)^d(B) 
        = \
        (X, D^g w)(B \setminus J_w)
        = 
        \int_{B \setminus J_w} f'(\overline{u}) d(X, D^gu). 
    \end{align}
    Combining Proposition \ref{proposition: basic properties of approximate limit points} \((b)\) and again Theorem \ref{theorem: federer vol'pert in manifolds}, we get that 
    \begin{align}
        \haus_g^{n-1}(J_w \setminus J_u) \leq \haus_g^{n-1}(S_w \setminus J_u) \leq \haus_g^{n-1}(S_u \setminus J_u) = 0, 
    \end{align}
    then, since \(J_u \subset J_w\), we can conclude that 
    \begin{align}
        \int_{B} f'(\overline{u})  d(X, D^gu)^d
        = 
        \int_{B \setminus J_u} f'(\overline{u}) d(X, D^gu)
        = 
        \int_{B \setminus J_w} f'(\overline{u}) d(X, D^gu)
        =
        (X, D^gw)^d(B) .
    \end{align}
    This establishes \eqref{formula: Anzellotti chain rule for the diffuse part} for strictly increasing Lipschitz functions.\\

    Now let \(f \in \Lip(\R)\) with Lipschitz constant \(L \geq 0\), consider \(f_L(t) = f(t) + (L+1)t\) and define \(w_L = f_L(u)\). Clearly \(f_L \in \Lip(\R)\) and is strictly increasing, so we can use the previous step to see that for any Borel set \(B \subset \subset U\) it holds
     \begin{align}
     \label{proof: Anzellotti chain rule step 2}
     (X, D^gw_L)^d(B) 
     = 
     \int_B f'_L(\overline{u}) d (X, D^gu)^d
     = 
     \int_{B} f'(\overline{u})d(X, D^g u)^d + (L+1)(X, D^gu)^d(B).
    \end{align}
    As in Lemma \ref{lemma: Lip circ BV è Anzellotti}, we can check that 
    \begin{align}
      w_L^*(x) = 
      \left\lbrace 
      \begin{aligned}
          &f_L(\overline{u}(x)) \quad &\text{if }x \in U \setminus S_u,\\
          &\frac{f_L(u^+(x)) + f_L(u^-(x)) }{2} \quad &\text{if }x \in J_u,
      \end{aligned}
      \right.
    \end{align}
    and thus \(w_L^* = w^* + (L+1)u^*\) at \(\haus^{n-1}_g\)-a.e. point in \(U\). Then, for any \(\psi \in \CS^1_c(U)\) it holds
    \begin{align}
        \ip{(X, D^g w_L), \psi} 
        =
        \ip{(X, D^gw), \psi} + (L+1)  \ip{(X, D^gu), \psi} 
    \end{align}
    and thus by the uniqueness part of Theorem \ref{theorem: standard riesz theorem} we have that
    \begin{align}
    \label{proof: anzellotti diffuse chain rule 1}
        (X, D^g w_L) = (X, D^g w) + (L+1)(X, D^g u) \quad \text{as measures on }U.
    \end{align}
    For any Borel set \(B \subset \subset U\), we have the decomposition
     \begin{align}
        (X, D^g w) (B\setminus J_{w}) 
        =
        (X, D^g w)(B\setminus J_{w_L})
        +
        (X, D^g w)(B\cap (J_{w_L} \setminus J_w))
        -
        (X, D^g w)(B\cap (J_{w} \setminus J_{w_L})),
    \end{align}
    we want to show that the two rightmost terms in the above are null. Since \(f_L\) is strictly increasing, Proposition \ref{proposition: basic properties of approximate jump points} \((b)\) tells us that \(J_u \subset J_{w_L}\) and we can use this in combination with \eqref{formula: estimate for anzellotti pairing measure}, Proposition \ref{proposition: basic properties of approximate limit points} \((b)\), Theorem \ref{theorem: federer vol'pert in manifolds} and Corollary \ref{corollary: total variation << haus n-1} to find that
    \begin{align}
    \label{proof: anzellotti chain rule diffuse 3}
        \abs{(X, D^g w)(B \cap (J_{w} \setminus J_{w_L}))}
        \lesssim
        \abs{D^g w}(J_{w} \setminus J_{w_L})
        \leq
        \abs{D^g w}(J_{w} \setminus J_u)
        \leq
        \abs{D^g w}(S_u \setminus J_u)
        =0.
    \end{align}
    On the other hand, we can also combine \eqref{formula: estimate for anzellotti pairing measure}, \(\haus^{n-1}_g(S_w \setminus J_w) = 0\) and Lemma 3.76 of \cite{ambrosiofuscopallara_BVfunctions_2000}, justified as in the proof of Proposition \ref{proposition: traces on rectifiable sets}, to show that
    \begin{align}
        \abs{(X, D^gw)(B\cap (J_{w_L} \setminus J_w))}
        \lesssim
        \abs{D^g w}(J_{w_L} \setminus J_w ) 
        =
        \abs{D^g w}(J_{w_L} \setminus S_w) 
        = 0.
    \end{align}
    Then, we have shown that 
    \begin{align}
        (X, D^g w) (B\setminus J_{w}) 
        =
        (X, D^g w)(B\setminus J_{w_L}),
    \end{align}
    and we can use \eqref{proof: anzellotti diffuse chain rule 1} and \eqref{proof: Anzellotti chain rule step 2} to find
    \begin{align}
        (X, D^g w)^d(B)
        &= 
        (X, D^g w)(B \setminus J_{w_L})
        =
        (X, D^g w_L)^d(B) - (L+1)(X,D^gu)(B\setminus J_{w_L})
        \\
        &=
        \int_{B} f'(\overline{u})d(X, D^g u)^d + (L+1)(X, D^gu)(B \cap (J_{w_L} \setminus J_u)).
    \end{align}
    We can reason as in \eqref{proof: anzellotti chain rule diffuse 3} to see that \((X, D^gu)(B \cap (J_{w_L} \setminus J_u)) = 0\), and thus obtain \eqref{formula: Anzellotti chain rule for the diffuse part}.\\

    Now we move on to proving \eqref{formula: Anzellotti chain rule for the jump part}. Let \(f \in \Lip(\R)\), put \(w = f(u)\) and suppose that we have \(w \in \BV_{\loc}(U) \cap L^{\infty}_{\loc}(U)\). Since \(\abs{(X, D^gw)^j}\ll\haus^{n-1}_g\), we can use that \(\haus_g^{n-1}(J_w \setminus J_u) = 0\) and apply Proposition \ref{proposition: restriction of Anzellotti pairing to countably rectifiable sets} on \(( J_w \cap J_u, \nu^g_u)\) to see that
    \begin{align}
        (X, D^g w)^j = \frac{(w^+_{J_u} - w^-_{J_u})}{2} ([X, \nu^g_u]_g^+ + [X, \nu^g_u]_g^-) \haus^{n-1}_g \resmes J_w \cap J_u.
    \end{align}
    Observe that Proposition \ref{proposition: basic properties of approximate jump points} \((b)\) gives us that \(w^{\pm}_{J_u}= f(u^{\pm})\) on \(J_w \cap J_u\) and \(f(u^+) = f(u^-)\) on \(J_u \setminus J_w\), so we can conclude that 
    \begin{align}
    \label{proof: Anzellotti jump chain rule 1}
        (X, D^g w)^j = \frac{(f(u^+)-f(u^-))}{2} ([X, \nu^g_u]_g^+ + [X, \nu^g_u]_g^-) \haus^{n-1}_g \resmes J_u.
    \end{align}
    In general \(w\) might not be locally bounded, however for all \(k \in \N\) we can take the truncation functions \(T_k\) of Lemma \ref{lemma: truncation functions} and consider \(T_k(w) \in \BV_{\loc}(U) \cap L^{\infty}(U)\). Recall that Corollary \ref{corollary: truncation converge as measures} tells us that for all \(\psi \in \CS^0_c(U)\) it holds 
    \begin{align}
        \lim_{k \to \infty} \ip{(X,D^g T_k(w)), \psi} =  \ip{(X,D^g w), \psi}.
    \end{align}
    Because of the first part of this proof, we can apply \eqref{formula: Anzellotti chain rule for the diffuse part} to the composition \(T_k (w)\) and find
    \begin{align}
        (X,D^g T_k(w))^d 
        =
        T_k'(\overline{w}) (X, D^g w)^d 
        =
        \chi_{\lbrace \abs{\overline{w}}\leq k\rbrace}(X, D^g w)^d.
    \end{align}
    Then, for all \(\psi \in \CS^0_c(U)\) we can apply the dominated convergence theorem and obtain 
    \begin{align}
        \lim_{k \to \infty}\int_U \psi d(X, D^g T_k(w))^d
        = 
        \lim_{k \to \infty}
        \int_U \psi \chi_{\lbrace \abs{\overline{w}}\leq k\rbrace} d(X, D^g w)^d
        =
        \int_U \psi d(X, D^g w)^d.
    \end{align}
    On the other hand, by treating \(T_k(w)\) as \((T_k \circ f)(u)\), we can use \eqref{proof: Anzellotti jump chain rule 1} to obtain that  
    \begin{align}
        (X, D^g T_k(w))^j 
        =
        \frac{(T_k(f(u^+))-T_k(f(u^-)))}{2} ([X, \nu^g_u]_g^+ + [X, \nu^g_u]_g^-) \haus^{n-1}_g \resmes J_u.
    \end{align}
    Fix now \(\psi \in \CS^0_c(U)\) and take an open set \(W \subset \subset U\) such that \(\supp \psi \subset W\), using \eqref{formula: L infinity estimate for the weak normal trace on rectifiable sets} and Theorem \ref{theorem: federer vol'pert in manifolds} we can estimate that
    \begin{align}
        &\abs{\int_U \psi d(X, D^g T_k(w))^j} 
        = 
        \abs{\int_{W\cap J_u} \psi \frac{(T_k(f(u^+))-T_k(f(u^-)))}{2} ([X, \nu^g_u]_g^+ + [X, \nu^g_u]_g^-) d\haus^{n-1}_g}
        \\
        &\leq
        \Lip(f) \norm{X}_{L^{\infty}(TW,g)} {\int_{W\cap J_u} \abs{\psi} \abs{u^+ - u^-}d\haus^{n-1}_g}
        \leq \Lip(f) \norm{X}_{L^{\infty}(TW,g)} \int_{W\cap J_u} \abs{\psi} d\abs{D^gu} < +\infty.
    \end{align}
    Then, since we have the pointwise convergence of \(T_k(f(u^\pm))\) to \(f(u^\pm)\) on \(J_u\), for all \(\psi \in \CS^0_c(U)\) we can apply the dominated convergence theorem to obtain
    \begin{align}
    \label{proof: jump chain rule 2}
        \lim_{k \to \infty}\int_U \psi d(X, D^gT_k(w))^j 
        = 
        \int_{U\cap J_u} \psi \frac{(f(u^+)-f(u^-))}{2} ([X, \nu^g_u]_g^+ + [X, \nu^g_u]_g^-) d\haus^{n-1}_g.
    \end{align}
    Finally, we can combine all our findings to show that for all \(\psi \in \CS^0_c(U)\) we have
    \begin{align}
        \int_U \psi d(X, D^g w)^j
        &=
        \int_U \psi d(X, D^g w) - \int_U \psi d(X, D^g w)^d
        \\
        &=
        \lim_{k \to \infty} \int_U \psi d(X, D^g T_k(w)) - \int_U \psi d(X, D^g w)^d
        =
        \lim_{k \to \infty}\int_U \psi d(X, D^gT_k(w))^j
        \\
        &= \int_{U\cap J_u} \psi \frac{(f(u^+)-f(u^-))}{2} ([X, \nu^g_u]_g^+ + [X, \nu^g_u]_g^-) d\haus^{n-1}_g.
    \end{align}
    This establishes \eqref{formula: Anzellotti chain rule for the jump part} and thus concludes the proof.
\end{proof}

As an easy application of the chain rule, we are able to characterize the trace of the Anzellotti pairing measure on countably rectifiable sets whenever the pairing is well defined.

\begin{corollary}
    \label{corollary: full restriction of Anzellotti pairing to countably rectifiable sets}
    The statement of Proposition \ref{proposition: restriction of Anzellotti pairing to countably rectifiable sets} extends to all pairings \((X, D^gu)\) given by vector fields \(X \in \dml(U,g)\) and functions \(u \in \BV_{\loc}(U)\) with \(u^* \in L^1_{\loc}(U, \div_g X)\).
\end{corollary}

We conclude this section by proving a generalized Gauss-Green formula for divergence-measure vector fields and functions of bounded variation, first proven for \(\R^n\) in Theorem 5.1 of \cite{Crasta_DeCicco_Anzellotti_pairing_theory_and_Gauss_Green}.

\begin{theorem}
\label{Theorem: Gauss-Green}
    Let \(U \subset M\) be an open set, \(E \subset \subset U\) a set of finite perimeter and \(\nu^g_{\partial^*E}\) the orientation for \(\partial^*E\) given by Theorem \ref{theorem: De Giorgi theorem}.  For all vector fields \(X \in \dml(U,g)\) and functions \(u \in \BV_{\loc}(U)\) with \(u^* \in L^1_{\loc}(U, \div_g X)\) and \(u^{\pm}_{\partial^*E} \in L^1(\partial^*E, \haus^{n-1}_g)\) the following Gauss-Green formulas hold
    \begin{align}
    \label{formula: Gauss-Green interior trace}
        \int_{E^1} u^* d(\div_g X) + \int_{E^1} d(X, D^gu) &=-  \int_{\partial^*E} u_{\partial^*E}^+[X, \nu^g_{\partial^*E}]_g^+ d\haus_g^{n-1},\\
    \label{formula: Gauss-Green exterior trace}
         \int_{E^1 \cup \partial^*E} u^* d(\div_g X) + \int _{E^1 \cup \partial^*E} d(X,D^gu) &= -\int_{\partial^*E} u^-_{\partial^*E} [X, \nu^g_{\partial^*E}]_g^- d\haus_g^{n-1}.
    \end{align}
\end{theorem}

\begin{proof}
    The proof is analogous to the one of Theorem 5.1 from \cite{Crasta_DeCicco_Anzellotti_pairing_theory_and_Gauss_Green}: first we will prove \eqref{formula: Gauss-Green interior trace} and \eqref{formula: Gauss-Green exterior trace} when \(u \in \BV_{\loc}(U)\cap L^{\infty}_{\loc}(U)\), then extend it to the general case by approximating \(u\) with the truncated functions \(T_k(u)\) of Lemma \ref{lemma: truncation functions}.
    Suppose then that \(u \in \BV_{\loc}(U) \cap L^{\infty}_{\loc}(U)\) and consider the vector field \(Y = \chi_E uX \in L^{\infty}(TU)\), by Corollary \ref{corollary: BV times DM is DM} both \(uX\) and \(Y\) are elements of \(\dml(U,g)\). Furthermore, since \(E \subset\subset U\), it follows that
    \begin{align}
        \div_g Y (U) = 0.
    \end{align}
    Then, we obtain from \eqref{formula: Leibniz formula for BV times DM} that
    \begin{align}
       \int_U \chi_E^* d(\div_g (uX)) =- (uX, D^g \chi_E)(U).
    \end{align}
    We will derive \eqref{formula: Gauss-Green interior trace} from the equality above by developing its two sides. For the left-hand side, we have already established in \eqref{formula: precise representative for sets of finite perimeter} that
    \begin{align}
        \chi_E^* = \chi_{E^1} + \frac{1}{2} \chi_{\partial^* E} \quad \haus^{n-1}_g\text{-a.e. in }U,
    \end{align}
    so we have 
    \begin{align}
         \int_U \chi_E^*d(\div_g (uX)) 
        =
         \int_{E^1} d (\div_g (uX)) + \frac{1}{2}
        \int_{\partial^*E} d(\div_g(uX)),
    \end{align}
    and we can employ Corollary \ref{corollary: decomposition of divergence across rectifiable set} and Proposition \ref{proposition: trace of BV times DM} to conclude that 
    \begin{align}
    \label{proof: Gauss Green 1}
        \int_U \chi_E^*d(\div_g (uX)) 
        =
        \int_{E^1} d (\div_g (uX)) + \frac{1}{2}
        \int_{\partial^*E} \left( u^+_{\partial^*E}[X,\nu^g_{\partial ^*E}]^+_g - u^-_{\partial^*E}[X,\nu^g_{\partial^*E}]^-_g\right) d\haus^{n-1}_g.
    \end{align}
    To treat the term on the right-hand side, we observe that the measure \((uX, D^g \chi_E)\) is concentrated in \(\partial^*E\) since by Lemma \ref{lemma: Anzellotti pairing is a measure} it is absolutely continuous with respect to \(\abs{D^g\chi_{E}} =  \haus^{n-1}_g \resmes \partial^*E\). Then, after combining \eqref{formula: restriction of Anzellotti pairing to countably rectifiable sets} and \eqref{formula: trace of BV times DM} we reach
    \begin{align}
    \label{proof: Gauss Green 2}
        (uX, D^g\chi_E)(U) 
        =
        (uX, D^g \chi_E)(\partial^*E) 
        =
        \frac{1}{2}\int_{\partial^*E}  \left(u_{\partial^*E}^+[X, \nu^g_{\partial^*E}]_g^+ + u^-_{\partial^*E}[X, \nu^g_{\partial^*E}]^-_g\right) d\haus_g^{n-1}.
    \end{align}
    Now, we can combine \eqref{formula: Leibniz formula for BV times DM}, \eqref{proof: Gauss Green 1} and \eqref{proof: Gauss Green 2} to obtain \eqref{formula: Gauss-Green interior trace} 
    \begin{align}
       \int_{E^1} u^*d(\div_g X) + \int_{E^1} d(X,D^gu) = \int _{E^1} d(\div_g(uX)) = - \int_{\partial^*E} u^+_{\partial^*E} [X,\nu^g_{\partial^*E}]^+_g d\haus^{n-1}_g.
    \end{align}
    At this point, formula \eqref{formula: Gauss-Green exterior trace} follows from \eqref{formula: Gauss-Green interior trace} by applying once more \eqref{formula: Leibniz formula for BV times DM}, \eqref{formula: decomposition of divergence across rectifiable set} and \eqref{formula: trace of BV times DM}:
    \begin{align}
        &\int_{E^1 \cup \partial^*E} u^* d(\div_g X) + \int _{E^1 \cup \partial^*E} d(X,D^gu)
         =
         -\int_{\partial^*E} u^+_{\partial^*E}[X, \nu^g_{\partial^*E}]_g^+ d\haus_g^{n-1} + \int_{ \partial^*E} d(\div_g(uX)) 
         \\
        &= - 
        \int_{\partial^*E}  u^+_{\partial^*E}[X, \nu^g_{\partial^*E}]_g^+ d\haus^{n-1}_g 
        +
        \int_{ \partial^*E} \left( u^+_{\partial^*E}[X, \nu^g_{\partial^*E}]^+_g -u^-_{\partial^*E}[X, \nu^g_{\partial^*E}]_g^-\right) d\haus^{n-1}_g
        \\
        &= - 
       \int_{ \partial^*E} u^-_{\partial^*E}[X, \nu^g_{\partial^*E}]_g^- d\haus^{n-1}_g.
    \end{align}

    In the general case, for all \(k \in \N\) let \(T_k\) be the truncation functions of Lemma \ref{lemma: truncation functions}. From the combination of Lemma \ref{lemma: truncation functions} and the fact that \(\abs{\div_g X}\ll \haus^{n-1}_g\), we obtain directly
    \begin{align}
    \label{proof: gauss green limit 1}
        \lim_{k \to \infty} \int_{E^1} T_k(u)^* d(\div_g X)
        = 
        \int_{E^1} u^* d(\div_g X).
    \end{align}
    Moreover, we can use the chain rules \eqref{formula: Anzellotti chain rule for the diffuse part} and \eqref{formula: Anzellotti chain rule for the jump part} to see that
    \begin{align}
         \int_{E^1} d(X, D^g T_k(u)) 
         =
         &\int_{E^1 \setminus J_u}
        \chi_{\lbrace \abs{\overline{u}} \leq k \rbrace} d(X, D^gu)^d
        \\
        &+ \int_{E^1 \cap J_u} \frac{(T_k(u^+)-T_k(u^-))}{2} ([X, \nu^g_u]_g^+ +[X, \nu^g_u]_g^-) d\haus^{n-1}_g,
    \end{align}
    then apply once more the dominated convergence theorem, as we did for \eqref{proof: jump chain rule 2}, to show that
    \begin{align}
    \label{proof: gauss green limit 2}
        \lim_{k \to \infty} \int_{E^1} d(X, D^g T_k(u))
        =
        \int_{E^1} d(X, D^gu).
    \end{align}
    The combination of Proposition \ref{proposition: basic properties of approximate limit points} \((b)\), Proposition \ref{proposition: basic properties of approximate jump points} \((b)\) and Theorem \ref{theorem: federer vol'pert in manifolds} yields
    \[
    T_k(u)^\pm_{\partial^*E}= T_k(u^\pm_{\partial^*E}) \quad \text{at \(\haus^{n-1}_g\)-a.e. point in }\partial^*E,
    \]
    so we can use \(u^{+}_{\partial^*E} \in L^1(\partial^*E, \haus^{n-1}_g)\) to apply the dominated convergence theorem and find
    \begin{align}
        \lim_{k \to \infty} {\int_{\partial^*E} T_k(u)^+_{\partial^*E} [X,\nu^g_{\partial^*E}]^+_g d\haus^{n-1}_g} 
        = 
        {\int_{\partial^*E} u^+_{\partial^*E} [X,\nu^g_{\partial^*E}]^+_g d\haus^{n-1}_g}.
    \end{align}
    This concludes the proof of \eqref{formula: Gauss-Green interior trace}. Following the same strategy, one can prove \eqref{formula: Gauss-Green exterior trace} as well.
\end{proof}